\documentclass[preprint,10pt,authoryear,letterpaper]{elsarticle}
\usepackage{newtxtext,newtxmath}

\usepackage[sans]{dsfont}
\usepackage{amsthm,mathtools}
\usepackage{graphicx,placeins,needspace,booktabs,array,calc,adjustbox,pdflscape}
\usepackage{etoolbox,capt-of}
\usepackage{xurl}
\usepackage[hidelinks,hypertexnames=false]{hyperref}
\usepackage[margin=1in]{geometry}
\AtBeginEnvironment{thebibliography}{\footnotesize\linespread{0.86}\selectfont\interlinepenalty=10000}
\hypersetup{pdftitle={A compressible hyper-Hooke extension of the Carroll energy: retention of the near-perfect Treloar fit and physically realistic extrapolation to extremely large stretches},pdfauthor={Dongxin Bai; Kai Zhang; Afshin Anssari-Benam; Patrizio Neff}}

\newcommand{\reportmath}[2]{#2}
\newcommand{\cellmath}[1]{$\displaystyle #1$}
\newlength{\reportslopelhs}
\newcommand{\slopecell}[2]{\cellmath{\makebox[\reportslopelhs][r]{$\displaystyle #1$}=#2}}
\newcolumntype{P}[1]{>{\raggedright\arraybackslash}p{#1}}
\hypersetup{pdfsubject={Manuscript version v16.16}}
\makeatletter
\def\ps@pprintTitle{%
  \let\@oddhead\@empty
  \let\@evenhead\@empty
  \def\@oddfoot{\reset@font\hfil\thepage\hfil}%
  \let\@evenfoot\@oddfoot}
\makeatother
\begin{document}
\begin{frontmatter}
\title{A compressible hyper-Hooke extension of the Carroll energy: retention of the\\
near-perfect Treloar fit and physically realistic extrapolation to\\
extremely large stretches\texorpdfstring{\protect\\[10pt] \normalfont\small In memory of Michael M. Carroll (1936-2016)}{}}
\author[tj]{Dongxin Bai}
\ead{2512255@tongji.edu.cn}
\author[tj]{Kai Zhang\corref{cor1}}
\ead{kaizhang@tongji.edu.cn}
\author[portsmouth]{Afshin Anssari-Benam}
\ead{Afshin.Anssari-Benam@port.ac.uk}
\appto{\elsauthors}{\def\authorsep{\unskip,\space and\space}}
\author[ude]{Patrizio Neff\corref{cor1}}
\ead{patrizio.neff@uni-due.de}
\address[tj]{School of Aerospace Engineering and Applied Mechanics, Tongji University, Shanghai 200092, China}
\address[portsmouth]{School of Electrical and Mechanical Engineering, University of Portsmouth, Portsmouth, United Kingdom}
\address[ude]{Chair of Nonlinear Analysis and Modelling, University of Duisburg-Essen, Thea-Leymann-Stra{\ss}e 9, 45127 Essen, Germany}
\cortext[cor1]{Corresponding authors}
\date{}
\begin{abstract}
Following recent advances in the constitutive modelling of isotropic
nonlinear elasticity, we construct two compressible hyper-Hooke models (polyconvexity and true-stress-true-strain monotonicity)
from Carroll's famous three-parameter energy and examine retention of
the Treloar fit and large-stretch extrapolation. Two compressible
extensions preserve the original energy at unit volume ratio. The first
adds volumetric corrections outside the fourth power of the first
invariant. The second modifies the first invariant by a volumetric term
before taking its fourth power. Both compressible energies
are nonnegative and polyconvex, have a
stress-free natural state, and satisfy strict Hill monotonicity.
Exponentiating the first compressible energy gives strict Cauchy
true-stress-true-strain monotonicity under an explicit parameter
condition, but produces substantial additional strain stiffening at
large stretches. For the second compressible energy, the volumetric
contribution to the logarithmic-strain Hessian grows with distortion and
supports exponential weighting of the energy derivative with a more
slowly growing multiplier. Both resulting energies have globally
bijective Cauchy stress responses. With the original three parameters
fixed and the same bulk modulus from independent compression
measurements, both retain fitting errors close to the original Carroll
model in uniaxial, equibiaxial and planar tension. At a stretch of
\(\lambda=30\), the derivative-weighted stresses exceed the original
Carroll values by approximately 5.5\%-11.4\% across the three tensile
modes. Under pure volumetric deformation, the models share the reference
bulk modulus but predict different finite-volume hydrostatic responses.
Independent fits to four spherical-balloon datasets give normalized root-mean-square errors (NRMSE) in pressure of 1.66\%-7.77\% for all three models under an incompressible membrane approximation. Three-dimensional finite element examples on a perforated five-hole cut plate validate both hyper-Hooke energies against a silicone-rubber digital image correlation and photograph dataset, where derivative-weighted hyper-Hooke matches the \(20\ \mathrm{N}\) deformed height within \(0.14\ \mathrm{mm}\) (\(0.24\%\)) with lower outer-outline error than a six-parameter Ogden fit. Under extreme biaxial stretch-shear across two bulk-modulus tiers, it is the only tested energy maintaining near-incompressible curved ligaments and a positive definite material tangent through \(\Lambda=8.0\) and under uncapped continuation to \(\Lambda=14.10\) and \(25.24\). Together, these results show that the three-parameter derivative-weighted hyper-Hooke model resolves the traditional trade-off between multi-parameter fitting accuracy and global constitutive stability, combining parsimonious calibration with robust finite element performance up to extreme stretches.

\end{abstract}
\end{frontmatter}
\section{Introduction}\label{introduction}

Hyperelasticity is the fundamental continuum mechanics framework for
modeling soft materials undergoing large, reversible deformations. It
captures both material and geometric nonlinearities by utilizing a
scalar strain energy density function, whose specific mathematical form
is chosen based on the targeted material class and physical constraints.
To ensure physically realistic behavior, the formulation must respect
constitutive conditions, such as a monotonic increase of stress with
increasing strain (the exact measures of stress and strain proposed here will be
specified in the sequel), alongside mathematical requirements like
polyconvexity. Together with suitable coercivity conditions,
polyconvexity supports existence results for global energy minimizers in
finite elasticity \citep{Ball1976,SchroderNeff2010}. While this mathematical framework
serves as an indispensable tool, it remains an idealization; no
real-world engineering material is perfectly isotropic or completely
hyperelastic-reversible without experiencing underlying dissipative
effects like viscoelasticity, hysteresis, or minor permanent damage.
This versatile framework can, nevertheless, accurately describe complex
structural behaviors, ranging from the highly non-linear stress-strain
paths of vulcanized rubber to the extreme multi-axial stretching of soft
biological tissues. Beyond theoretical characterization, a suitably
chosen elastic energy density is also a prerequisite to guarantee robust
algorithmic stability and convergence in non-linear Finite Element
Method (FEM) simulations under extreme structural loads. Notably, the
fundamental question of which exact physical conditions must be enforced
beyond trivial constraints like material objectivity remains largely
unresolved and actively debated.

A central task in the finite deformation of soft solids remains the
finding of a constitutive law that describes the measured response over
the relevant loading modes and strain ranges, be it for the deformation
of rubbers and elastomers or soft biological tissues. In
hyperelasticity, the strain-energy density \(W(F)\) determines the
stress response to the deformation gradient \(F=\mathrm D\varphi\). The
choice of strain energy poses two challenges. The model should give
physically admissible predictions throughout the deformation domain, and
fit the available data with few parameters. A good fit alone may leave
the parameter values undetermined.
\citet{OgdenSaccomandiSgura2004Fitting} showed that different parameter
sets fitted to the same rubber data can give markedly different
solutions of a rectilinear-shear boundary-value problem. For models
developed under incompressibility, the extension to the compressible
domain must also consistently describe the response to changes in
volume. An incompressible strain-energy function is traditionally extended to compressibility in one of two ways: by retaining the original invariants or by replacing them with their isochoric counterparts. Both approaches add a volumetric term \citep{HorganSaccomandi2004Compressible,AnssariBenamSaccomandi2025Compressible,KorobeynikovLarichkinNeff2026}. Here, we adopt the recently introduced hyper-Hooke elasticity framework, which is defined as a class of elastic energies combining a polyconvex stored energy with global Cauchy true-stress-true-strain monotonicity (TSTS-M\(^{++}\)) \citep{Neff2024,Bai2026HyperHooke,Xie2026Compressible}. At every deformation, the latter condition requires the corresponding Cauchy stress increment and each nonzero infinitesimal logarithmic-strain increment to have a strictly positive inner product.

With regard to fitting the data well, we take Carroll's three-parameter incompressible strain
energy \citep{Carroll2011,Carroll2019Molecular} as our starting point because it provides a
compact explicit description of vulcanized rubber under different
loading modes. Carroll's three-parameter construction is an effective
phenomenological model for Treloar's classical experiments
\citep{Treloar1944}, which still serve as a benchmark for modern,
physically constrained neural network constitutive models
\citep{Linden2023,Holthusen2026Treloar}. \citet{Steinmann2012} (p.~1204)
report an almost perfect simultaneous fit of Carroll's model to all
three Treloar datasets. Among the models compared, only Swanson's
eight-parameter model performs slightly better \citep{Steinmann2012}. \citet{Melly2021Review}
also note the close fit of Carroll's three-parameter model to Treloar's
data. \citet{Dal2021Review} compare 44 isotropic hyperelastic models,
including Carroll's model, against the Treloar and Kawabata datasets.
\citet{Pelliciari2023Compressible} compare six incompressible energies,
including Carroll's model, against uniaxial data for four rubbers.
\citet{Destrade2017} assess fits across loading modes and strain ranges.
While the Carroll model may not provide an accurate fit with the
deformation dataset of filled rubbers (e.g., see Anssari-Benam and
Horgan \citep{AnssariBenamHorgan2022}), these studies re-affirm the
suitability of this model for capturing the deformation of natural
rubber vulcanizates, as exemplified by the canonical Treloar dataset.

Ricker and Wriggers \citep{RickerWriggers2023Fitting} systematically
compared hyperelastic models for nine rubber compounds. Their study of
Treloar's data shows that the balance between first- and
second-invariant contributions affects fitting across loading modes.
Kumar and Brassart \citep{KumarBrassart2023Tube} relate the fitting
performance of rubber tube models across loading modes to their
sensitivity to the second invariant \(I_2\). Their comparisons associate
stronger \(I_2\) sensitivity with improved fits to the experimental data
considered. \citet{Dammass2025Invariants} compared
incompressible neural network models using \(I_1\), \(I_2\) or both.
Their two-invariant models gave more accurate fits to the rubber
datasets considered. Calibration using only uniaxial tension led to
excessively stiff predictions in equibiaxial and planar tension when
\(I_2\) was included. Hartmann \citep{Hartmann2001Constraints} used
non-negative coefficients to constrain parameter identification and
extrapolated responses of incompressible polynomial energies. From this
perspective, too, the Carroll model, which embeds both the \(I_1\) and
\(I_2\) invariants, presents itself as an attractive option.

On noting the foregoing advantages of the Carroll model, we proceed to
address the recited challenges by constructing compressible hyper-Hooke
models with the original Carroll strain energy, while endowing the
ensuing models with additional constitutive properties. We first extend
the incompressible energy to compressible deformations while recovering
it at unit volume ratio. We consider two such extensions, which differ
in where the volumetric correction enters Carroll's fourth-power term:
outside the term proportional to \(I_1^4\), or inside it through
\(I_1+h(J)\), where \(J=\det F\) is the volume ratio and \(h\) is a
volumetric correction. We then transform each extension so that the
resulting energy is polyconvex and its Cauchy stress satisfies the
true-stress-true-strain monotonicity condition (TSTS-M\(^{++}\))
throughout the deformation domain under the stated sufficient
conditions. The outside extension is transformed by direct
exponentiation, so that the entire energy, including its fourth-power
term, enters the exponent. The inside extension supplies volumetric
curvature that grows with distortion. This permits a more slowly
growing, derivative-weighted transformation and controls the potentially
excessive strain stiffening caused by exponential transformation.

While important, the accuracy of fits to a dataset is not the only
requirement of modelling. Treloar's data provide a common experimental
reference for assessing retention of Carroll's fit and for evaluating
other constitutive models. Accurate fits to the classical Treloar data
have already been reported in the literature for a variety of models and
approaches, including the two-parameter generalised neo-Hookean model
\citep{AnssariBenamBucchi2021} and neural network models
\citep{Linden2023,Holthusen2026Treloar,WollnerKlein2026Concurrent}.
\citet{Dal2023DataDriven} developed B-spline representations of
strain-energy derivatives, with polyconvexity constraints, and fitted
them to the Treloar and Kawabata datasets. \citet{Acan2026Foams} extended this B-spline framework to compressible polymeric foams. \citet{Flaschel2021Discovery}
identify interpretable isotropic hyperelastic laws from displacement
fields and global reaction forces by combining equilibrium constraints
with sparse regression. Abdusalamov and Itskov
\citep{AbdusalamovItskov2026Symbolic} used deep symbolic regression to
identify a four-parameter strain energy in \(I_1\) and \(I_2\) that
fitted Treloar's uniaxial, planar and equibiaxial tension data \citep[see also][]{BahmaniSun2024Symbolic}.
\citet{Wang2026PINN} fitted a physics-informed hyperelastic model to
experimental data and compared its prediction for a perforated
silicone-rubber specimen with the measured deformed shape. Recently,
constitutive modelling has experienced a profound resurgence driven by
the advent of physics-informed and constitutive artificial neural
networks designed to embed polyconvexity and monotonicity constraints
directly into data-driven material laws. To validate these machine
learning architectures against finite strain responses, the classic
multiaxial experimental data of Treloar (1944) remains the definitive
gold-standard benchmark. Constitutive neural networks can incorporate
objectivity, material symmetry and polyconvexity into their architecture
\citep{ChenGuilleminot2022Rectification,Geuken2025UniversalApproximation,KleinHossain2026Monotonic,Regazzoni2026HyperelasticDiscovery,KleinRoth2023ParametrizedPolyconvex}.
Linka and Kuhl \citep{LinkaKuhl2023CANN} use these constraints in a
network for automated constitutive model discovery. \citet{BuganzaTepole2025PrincipalStretches} construct polyconvex
networks in principal stretches, while
\citet{Geuken2026PolyconvexNetworks} examine how different polyconvexity
criteria affect the energy functions that a network can represent.
\citet{WollnerKlein2026Concurrent} found pronounced differences in the
extrapolated responses of neural networks with similar fitting accuracy
and the same imposed constitutive constraints. \citet{Tac2024Benchmarking} found that polyconvex neural models with
similar stress fits can predict substantially different second
derivatives of the energy with respect to the invariants.
\citet{MorenoMateos2027Splines} found similar identification ambiguities
for spline-based energies fitted to highly compressible foams.

However, the important aspect of modelling is a physically admissible
response throughout the deformation domain, including outside the fitted
range. Material stability\footnote{Rivlin
  \citep{Rivlin1982MaterialStability}, p.~105: ``The main difficulty
  which arises in discussing material stability is any clear concept in
  physical terms of what the term implies. We have only the vague notion
  that some restrictions should be placed on constitutive equations,
  other than those which result from invariance under superposed rigid
  motions and material symmetry, to ensure that the material modelled is
  well-behaved physically. However, the precise sense in which the
  material is to be well-behaved is not entirely clear.''} imposes
physical restrictions on the strain-energy function beyond the mere
quality of fits, material objectivity and symmetry, as discussed by
Rivlin \citep{Rivlin1982MaterialStability}. Polyconvexity alone does not
ensure Cauchy true-stress-true-strain monotonicity (TSTS-M\(^{++}\)).
Indeed, polyconvex energies can give nonmonotone Cauchy stress in
uniaxial tension in both compressible \citep{Wollner2026} and
three-dimensional incompressible
\citep{KleinWollnerNeff2026Incompressible} elasticity. Conversely,
Cauchy TSTS-M\(^{++}\) does not imply Legendre-Hadamard (LH) ellipticity and does not
guarantee a monotone Cauchy shear-stress response in simple shear
\citep{Wollner2026}. Polyconvexity and Cauchy TSTS therefore impose
complementary constitutive requirements, which we aim to combine in the
present hyper-Hooke construction. Imposed throughout the admissible
deformation domain, polyconvexity and quasiconvexity constrain the
energy at arbitrarily large stretches. Strict LH-ellipticity and
positive definiteness of the Cauchy-stress tangent with respect to
logarithmic strain at the reference state persist in a sufficiently
small neighbourhood by continuity. Extending these properties to large
strains requires additional constitutive restrictions. For
twice-differentiable energies, the non-strict LH-condition is weaker
than polyconvexity. Its direct verification involves every rank-one
direction, whereas an explicit convex representative in the minors
supplies a sufficient construction for polyconvexity \citep{Ball1976}.
Kochmann and Bertoldi \citep{KochmannBertoldi2017Instabilities} review
how material and structural instabilities can be exploited to design
functional materials. Here, by contrast, we require the constitutive
model to retain global stability while fully allowing geometrical or structural
instabilities. The influence of strain stiffening on structural
instability depends on geometry and loading
\citep{GorielyDestradeBenAmar2006Instabilities}. We therefore need to compare
Cauchy-stress monotonicity and stress growth beyond the fitted range for
the two Carroll models.

Figure 1 summarises the relations between material stability and
Cauchy-stress constitutive stability in Neff's overview
\citep{Neff2024}. Logarithmic strain provides the variable for Hill's
Kirchhoff-stress condition and Cauchy TSTS
\citep{Hill1968,Hill1970,Graban2019Richter,NeffGrabanSchweickertMartin2020Richter}.
At the finite element level, \citet{Poya2025Tangent} developed
analytical tangent stabilisation, including for polyconvex energies
whose geometric stiffness can remain indefinite.

Our Carroll extensions are designed to satisfy the requirements in Neff
and collaborators' formulation of Truesdell's constitutive selection
problem \citep{Neff2024}. This formulation seeks globally defined,
isotropic energies combining polyconvexity, Cauchy
true-stress-true-strain monotonicity (TSTS), stress bijectivity and
prescribed positive reference shear and bulk moduli. Together with
suitable coercivity and boundary assumptions, polyconvexity supports
existence proofs for global energy minimizers \citep{Ball1976}. Cauchy
TSTS constrains the incremental stress response to logarithmic strain
\citep{Wollner2026}. The Cauchy-stress criterion underlying
TSTS-M\(^{++}\) was first introduced in rate form by \citet{Leblond1992}. The logarithmic-strain criterion was independently
used by \citet{JogPatil2013}. \citet{Jog2015NonlinearElasticity} further discusses its impact on
elastic and material stability. In particular, any isotropic hyper-Hooke solid guarantees strict positivity of all eight homogeneous incremental Cauchy stress moduli---Young's, area, planar tension, plane strain, simple shear (where the principal axes rotate), pure shear, planar shear and bulk moduli---summarized with their loading protocols and explicit definitions in Figure~\ref{fig:intro-8-moduli} \citep{Neff2024,Neff2025CSP}. By contrast, polyconvexity (and rank-one convexity) alone does not ensure positivity of these incremental Cauchy moduli apart from \(\mu_{\mathrm{simple\text{-}shear}}^{\mathrm{incr}}>0\) \citep{Wollner2026}; it does not ensure a stable linearized response at the stress-free reference configuration, and does not imply invertibility of the Cauchy stress map \(V\mapsto\sigma(V)\).

For a rate-form description of this incremental response, suitable
corotational rates can be selected using the positivity criterion of
\citet{Neff2025PositiveRates}. This criterion is satisfied, among
others, by the Zaremba-Jaumann, Green-Naghdi and logarithmic rates.
\citet{Sauty2026Hypoelastic} implemented the exponentiated Hencky model
(satisfying TSTS-M\(^{++}\)) with the corotational logarithmic rate. Rate-form equilibrium
\citep{LiangZhang1994RateType} offers a route towards local existence
analysis without a polyconvex stored energy. For an explicit isotropic
Cauchy-elastic law, \citet{Neff2026RateFormEquilibrium} establish
existence and uniqueness of a velocity subproblem with prescribed stress
and spin histories. The argument combines the positivity of the
Zaremba-Jaumann stiffness guaranteed by Cauchy TSTS-M\(^{++}\) with a
uniform lower bound for this law and Korn's inequality \citep{Neff2002Korn}.

Recent strain-energy functions obtained by exponentiating specific
combinations of distortional and volumetric strain measures, proposed by
\citet{Bai2026HyperHooke} and \citet{Xie2026Compressible}, provide, to
our knowledge, the first explicit compressible isotropic energies that
are smooth and finite on all of \(\mathrm{GL}^+(3)\) and combine
polyconvexity with global Cauchy TSTS-M\(^{++}\), thus showing that the hyper-Hooke class is non-empty. Earlier exponentiated
Hencky energies use exponential functions of logarithmic strain
invariants to improve constitutive properties
\citep{NeffGhibaLankeit2015ExpHencky,Neff2015HenckyII} and include models satisfying TSTS-M\(^{++}\). However, in three dimensions, no strictly monotone function of $\lVert\log V\rVert^2$ becomes rank-one convex through the addition of a decoupled volumetric term \citep{MartinGhibaNeff2018Nonellipticity}.
\citet{MontellaGovindjeeNeff2016Tire} used a modified exponentiated
Hencky energy for the equilibrium response of tire-derived materials and
incorporated it into a finite-strain viscoelastic model. The volumetric
and distortional logarithmic strains also admit a purely
differential-geometric interpretation
\citep{NeffEidelMartin2016Geometry}. From the statistical physics and thermodynamics of polymer networks, \citet{WangXiaoZhan2026EulerianPolymer} likewise highlight the special role of Eulerian logarithmic stretch in entropic elasticity. Here we seek a hyper-Hooke
extension of Carroll's energy, combining polyconvexity and global Cauchy
TSTS-M\(^{++}\), that retains its three coefficients and fitting
accuracy while controlling the potentially excessive strain stiffening
caused by exponential transformation. Exponential constructions also
appear in the models of \citet{Bai2026HyperHooke} and
\citet{Xie2026Compressible} discussed above.

The first step is to extend Carroll's incompressible energy to
deformations with volume change. Accurate numerical modelling of
rubber-like materials requires accounting for volume changes even when
these are small, as emphasized by Kossa and co-workers \citep{Kossa2023NeoHookean,FodorKossa2024MooneyRivlin,Kossa2026OgdenStability}.
Horgan and Murphy \citep{HorganMurphy2009Compression} constructed
slightly compressible energies from pressure-volume relations observed
in compression tests. \citet{Melly2021Carroll} proposed a compressible
extension of Carroll's energy and implemented it in finite elements. \citet{Yang2026Silicone} combined a Carroll-type isochoric energy with an additive volumetric term to model silicone rubber under uniaxial, planar and equibiaxial tension and in finite element simulations.
Using ordinary invariants, we consider, under the conditions in Section
2, two nonnegative, polyconvex compressible energies that recover
Carroll's stored energy at every \(J=1\) state. One adds the volumetric
correction outside the term proportional to \(I_1^4\), where \(I_1\) is
the first invariant. The other replaces \(I_1\) by \(I_1+h(J)\) before
taking the fourth power, with \(h(J)\) a function of the volume ratio.
Both have a stress-free natural state and satisfy strict Hill
monotonicity, with different volumetric contributions to the
logarithmic-strain Hessian.

We then apply an increasing convex function \(\Phi\) to each
compressible energy \(Q\), giving \(W=\Phi(Q)\). Direct exponentiation
uses \(\Phi(Q)=\frac1k(e^{k\,Q}-1)\), where \(k>0\) has reciprocal
energy-density units. The entire energy, including its fourth-power
term, enters the exponent. The inside-power extension supplies
volumetric curvature that grows with distortion and permits a more
slowly growing multiplier, obtained by exponentially weighting the
energy derivative.

Figure 2 shows positive definiteness, strict stress-strain monotonicity
and strong ellipticity in isotropic linear elasticity. Figure 3 gives
the corresponding constitutive conditions for the compressible
hyper-Hooke setting. Both Carroll models satisfy polyconvexity and
global Cauchy TSTS. The conditions in Sections 2 and 3 also give strict
Legendre-Hadamard ellipticity (LH-ellipticity), Hill monotonicity and
global stress bijectivity. Figure 4 outlines both constructions.

Historically, constitutive modelling of rubber-like materials has forced a compromise between mathematical simplicity and experimental accuracy: simple, first-principles models like neo-Hookean elasticity ensure stability only within the idealized incompressible response and fail at large strains, whereas heavily parameterized phenomenological formulations---such as multi-term Ogden models---achieve better curve-fitting at the cost of over-parameterization and potential material instabilities. In this work, we overcome this trade-off through the derivative-weighted hyper-Hooke model. Although rooted in a clean theoretical idealization, this principled simplicity proves to be a decisive advantage rather than a limitation: the hyper-Hooke framework captures the large-deformation response of diverse rubber specimens with near-exact fidelity while rigorously guaranteeing polyconvexity, Legendre--Hadamard ellipticity, and true-stress--true-strain monotonicity even beyond the incompressible limit, far into the compressible regime.

Sections 2 and 3 establish the compressible extensions, their
transformations, sufficient conditions and stress bijectivity. The
appendices give convex representatives and growth estimates.
\citet{MihaiGoriely2017Characterize} compare
deformation-dependent elastic moduli and show that models with the same
infinitesimal shear modulus can have different finite-strain responses.
To compare finite-strain responses at fixed reference moduli, Section 4
examines the two models with Carroll's coefficients fixed and the
reference bulk modulus taken from Copeland's independent compression
measurement \citep{Copeland1948}. The comparisons cover the Treloar
range, large stretches, simple shear, an equibiaxially loaded square
membrane and pure volume changes. Section 5 compares independent fits to
all four rubber-balloon datasets tabulated by
\citet{AnssariBenam2022Inflation}. The inflation curves contain pressure
maxima, descending branches and subsequent stiffening. Section 6 evaluates the two compressible hyper-Hooke energies alongside the untransformed compressible Carroll energy and four classical compressible models on strongly inhomogeneous three-dimensional finite element boundary-value problems, covering silicone-rubber digital image correlation (DIC) and photograph validation as well as extreme biaxial stretch-shear across two bulk-modulus tiers.

\begin{figure}[!ht]\centering
\includegraphics[width=\linewidth,height=.54\textheight,keepaspectratio,clip]{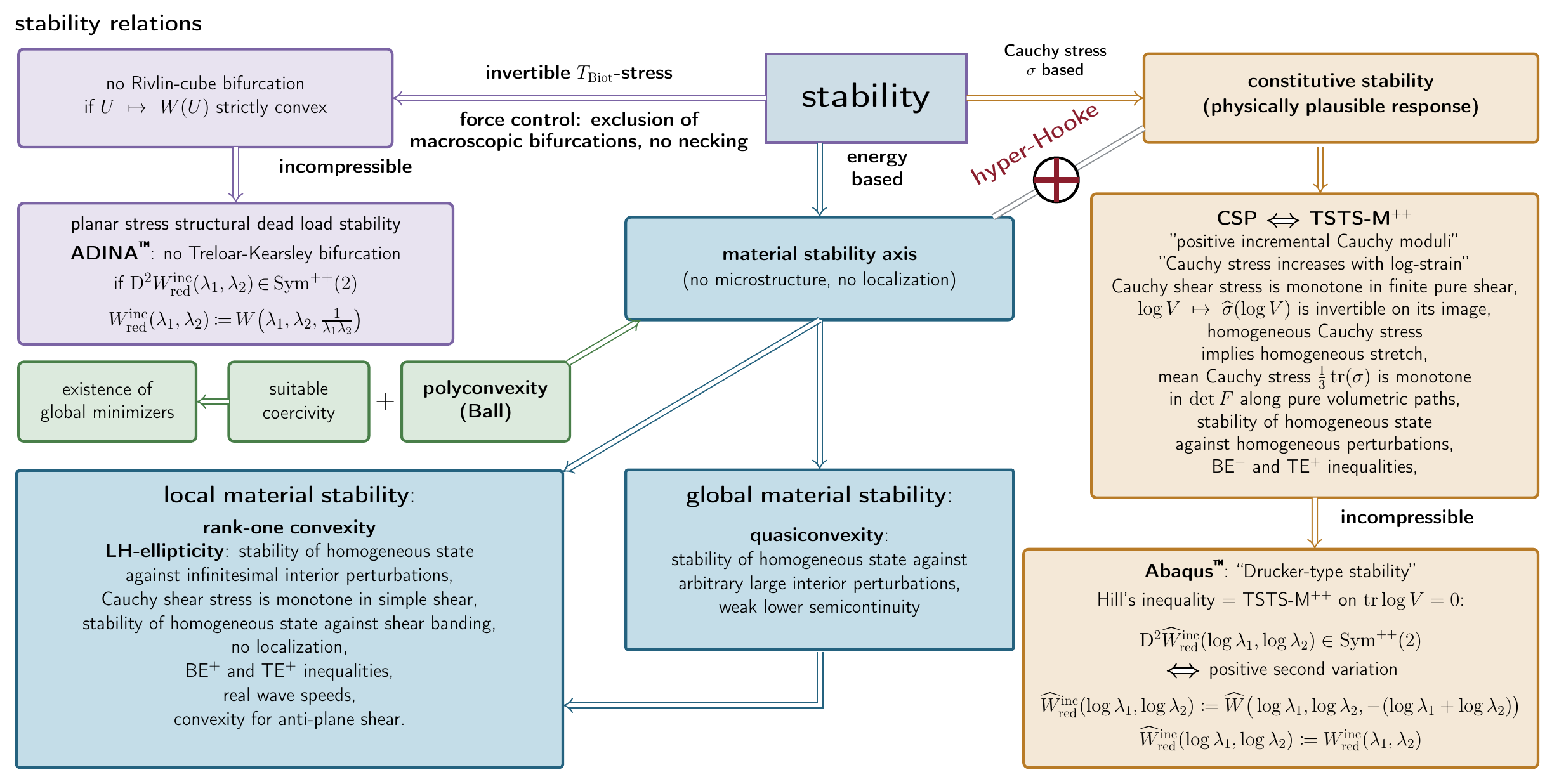}
\caption{Material and Cauchy-stress constitutive stability, with the
incompressible reductions written explicitly. Adapted from Neff's
constitutive overview \citep{Neff2024}. Positive definiteness of the
reduced logarithmic-strain Hessian is equivalent to positive second
variation for every nonzero reduced increment under the
incompressibility constraint. For a homogeneous material, injectivity of
the Cauchy stress-stretch relation gives homogeneous stretch under
homogeneous Cauchy stress \citep{MihaiNeff2017Homogeneous}. Whether the planar-stress structural dead-load stability condition should be satisfied for a material is independent of the hyper-Hooke requirements and is a choice of the modeller. CSP denotes the corotational stability postulate. BE and TE denote the Baker-Ericksen and tension-extension inequalities, respectively.}
\end{figure}

\begin{figure}[p]\centering
\includegraphics[width=\linewidth,height=.66\textheight,keepaspectratio,clip]{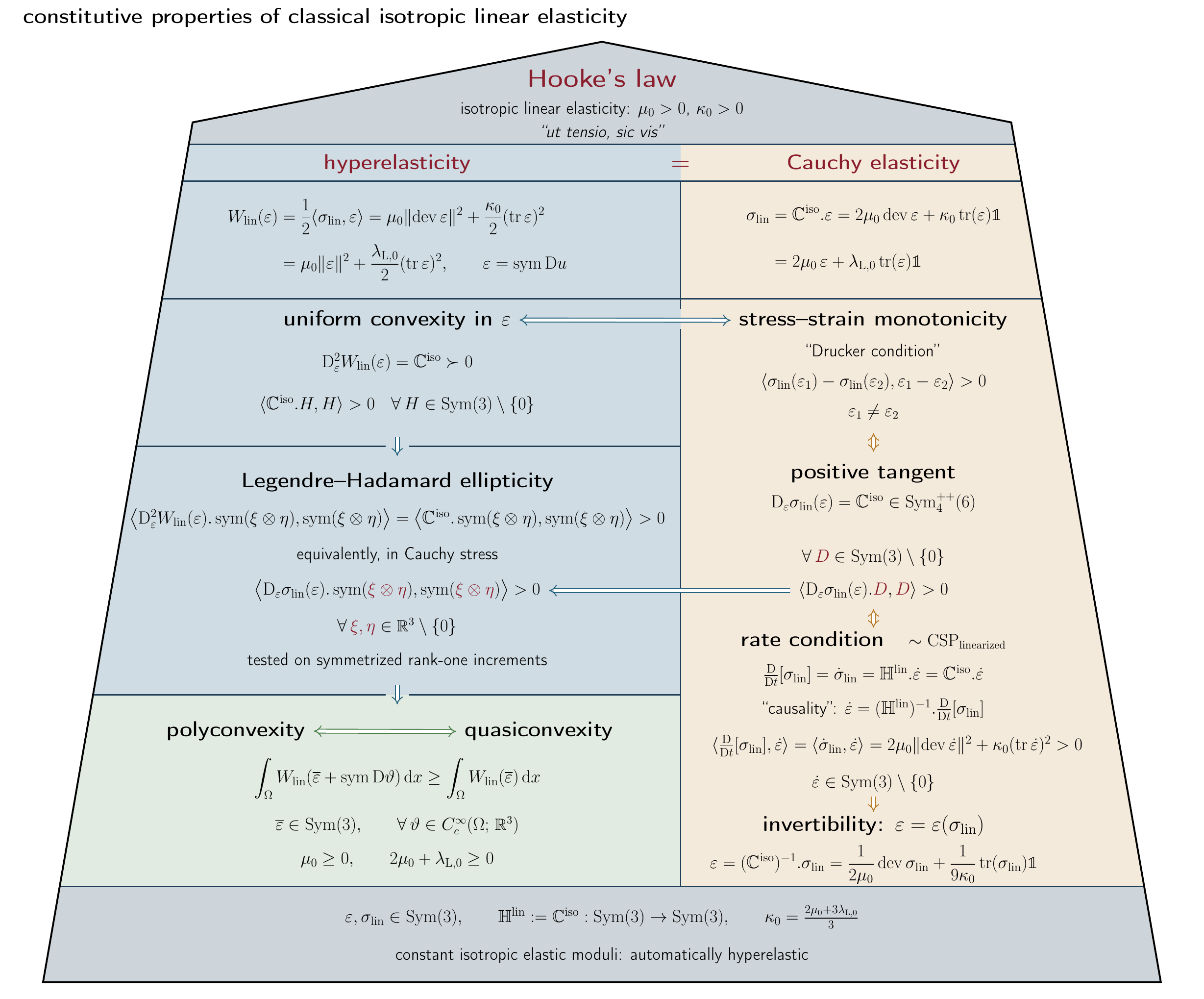}
\caption{Energy and stress conditions for isotropic linear elasticity, in which hyperelasticity coincides with Cauchy elasticity.\textsuperscript{a}
Adapted from Neff's comparison of Hooke and hyper-Hooke elasticity
\citep{Neff2024}. The constant shear and bulk moduli satisfy $\mu_0>0$
and $\kappa_0>0$ throughout the diagram. Here $u$ is the
displacement, $\varepsilon=\operatorname{sym}\mathrm Du$ is the
infinitesimal strain, $\lambda_{\mathrm L,0}=\kappa_0-\frac23\mu_0$ is
the first Lamé coefficient, and the shear modulus $\mu_0$ is the
second Lamé coefficient. Uniform convexity is stated in the strain,
whereas polyconvexity and quasiconvexity refer to the displacement
gradient through $W_{\mathrm{lin}}(\operatorname{sym}\mathrm Du)$. In
the quasiconvexity inequality, $\Omega$ is a bounded domain,
$\overline\varepsilon\in\operatorname{Sym}(3)$ is constant, and
$\vartheta\in C_c^\infty(\Omega;\mathbb R^3)$. The inverse rate
relation gives the unique strain rate $\dot\varepsilon$ for a
prescribed stress rate (causality). The Drucker condition is only well-defined in infinitesimal strain elasticity due to the ambiguity of stress and strain measures in nonlinear elasticity.}

\par\vspace{6pt}\begingroup\small\raggedright
\noindent\rule{.3\linewidth}{.4pt}\par\vspace{3pt}
\noindent\textsuperscript{a}For an idealized, perfectly elastic material, it is physically plausible to require local invertibility of the Cauchy stress $V \mapsto \sigma(V)$. It is equally physically plausible to require extreme Cauchy stresses for extreme strains. Together this implies that Cauchy stress must be bijective, which is indeed used as a defining condition for a perfectly elastic material by Hans W. \citet{Richter1948}: ``\textit{In Verallgemeinerung des Hookeschen Gesetzes nennt man ein Material rein elastisch, wenn die [Cauchy] Spannungen [$\sigma$] in umkehrbar eindeutiger Weise von den Dehnungen abh\"angen}'', translated to English by \citet{Graban2019Richter}: ``\textit{In generalization of Hooke's law, a material is called purely elastic, if the [Cauchy] stresses [$\sigma$] depend in a uniquely reversible way on the stretches.}''\par
\endgroup
\end{figure}

\begin{figure}[p]\centering
\includegraphics[width=\linewidth,height=.53\textheight,keepaspectratio,clip]{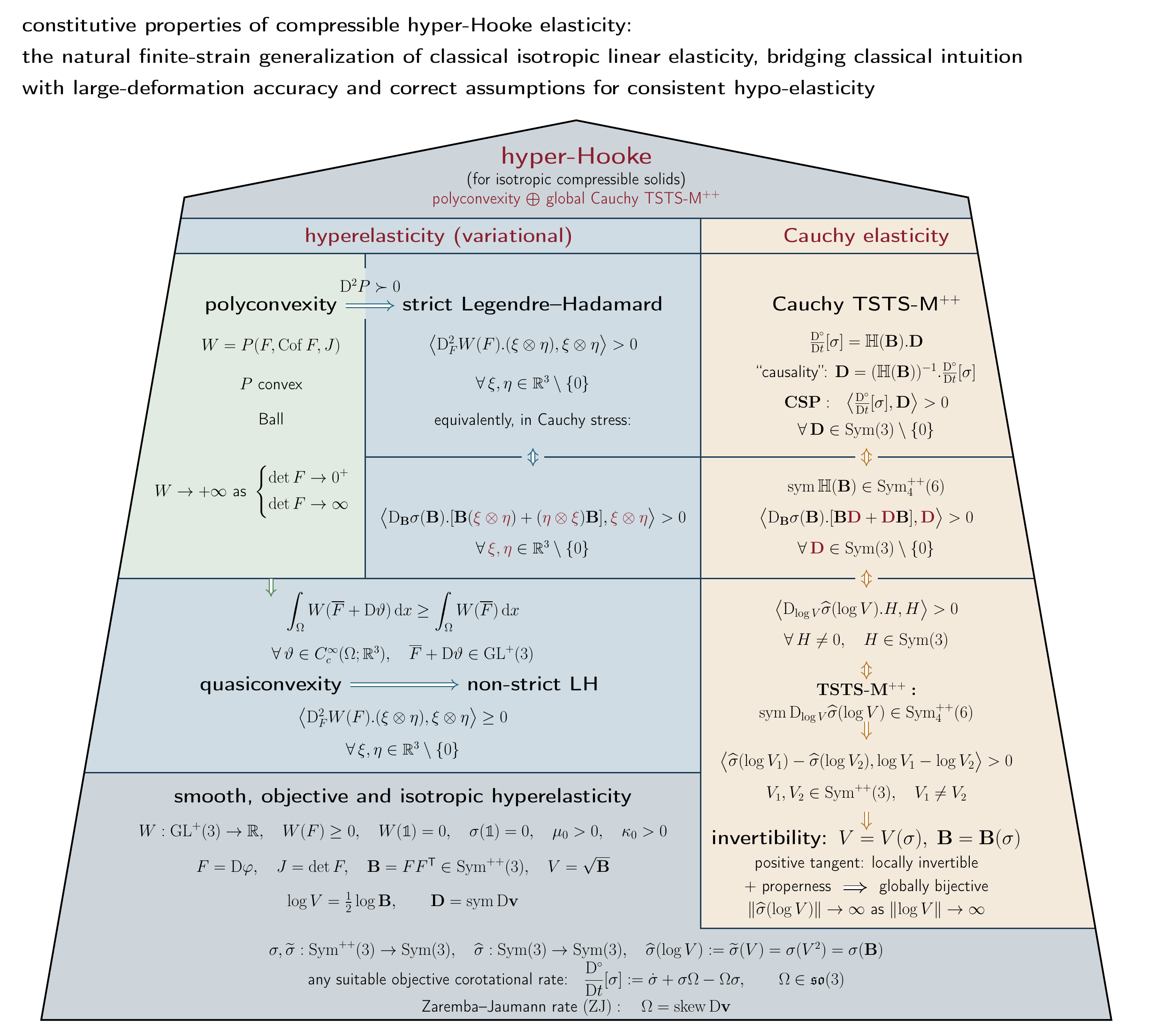}

\caption{Constitutive conditions for compressible isotropic hyper-Hooke
elasticity.\textsuperscript{a} Adapted from Neff's constitutive
overview \citep{Neff2024}. The symbol $\textcolor{red}{\oplus}$
combines polyconvexity, which implies non-strict LH, and global Cauchy
TSTS-M$^{++}$. Here
$\widehat\sigma(\log V)=\widetilde\sigma(V)=\sigma(\mathbf B)$ with
$\mathbf B=V^2$. Stress growth (properness), strict monotonicity and
local invertibility give global stress bijectivity. The rate definition
applies to any suitable objective corotational rate with spin
$\Omega$. The rate tangent stiffness $\mathbb H(\mathbf B)$
corresponds to the chosen corotational rate. At fixed $\mathbf B$ its
inverse gives the deformation rate from the stress rate (``causality'').
A singular rate tangent stiffness gives zero stress rate for some
nonzero $\mathbf D$. A smooth inverse for
$V\mapsto\widetilde\sigma(V)$ ensures rate tangent stiffness
invertibility \citep{Neff2025Hypoelasticity}. The corotational stability
postulate (CSP) requires
$\langle\frac{\mathrm D^{\circ}}{\mathrm Dt}[\sigma],\mathbf D\rangle=\langle\mathbb H(\mathbf B).\mathbf D,\mathbf D\rangle>0$
for every nonzero $\mathbf D\in\operatorname{Sym}(3)$ and for all
suitable corotational rates \citep{Neff2025PositiveRates}. For isotropic
Cauchy elasticity, CSP is equivalent to Cauchy TSTS-M$^{++}$
\citep{Neff2025Hypoelasticity}. The quasiconvexity test uses smooth
compactly supported variations on a bounded $\Omega$ with
$\overline F+\mathrm D\vartheta\in\mathrm{GL}^+(3)$ for fixed
$\overline F\in\mathrm{GL}^+(3)$. The notation
$\operatorname{Sym}^{++}_4(6)$ denotes positive-definite self-adjoint
operators on $\operatorname{Sym}(3)$ with its Frobenius inner product.
The arrow to strict LH assumes $\mathrm D^2P\succ0$ for the polyconvex
representative $P$. Appendix A.3 gives the separate proof for the
Carroll models. Volumetric growth is a separate material requirement on
the stored energy, preventing self-interpenetration of matter and
cavitation.}

\par\vspace{6pt}\begingroup\small\raggedright
\noindent\rule{.3\linewidth}{.4pt}\par\vspace{3pt}
\noindent\textsuperscript{a}Hooke's law can also be extended to finite strains
  by prescribing an isotropic linear relation between work-conjugate
  stress and strain measures. For example, the Hencky law gives
  $\tau=2\mu_0\log V+\lambda_{\mathrm L,0}\operatorname{tr}(\log V)\mathds{1}$
  for the Kirchhoff stress $\tau=J\sigma$. With $\mu_0,\kappa_0>0$,
  every Kirchhoff stress $\tau\in\operatorname{Sym}(3)$ determines a
  unique stretch $V\in\operatorname{Sym}^{++}(3)$. In the same spirit,
  \citet{Korobeynikov2023HookeRates} derived rate
  formulations for a family of isotropic Hooke-like hyperelastic models
  that includes the Hencky law. The Hencky energy nevertheless loses
  LH-ellipticity globally. \citet{Bertram2007PhysicalLinearity}
  establish this loss of global rank-one convexity for physically linear
  laws based on the Seth strain family, which includes the Hencky law.
  The associated Cauchy stress map fails global TSTS-M$^{++}$ and is
  not bijective. The logarithmic law written directly in Cauchy stress
  \citep{Hencky1928Elastizitaetsgesetz,YavariGoriely2025Cauchy} reads
  $\sigma=2\mu_0\log V+\lambda_{\mathrm L,0}\operatorname{tr}(\log V)\mathds{1}$.
  With the same positive moduli, its stress map is globally bijective
  and satisfies global Cauchy TSTS-M$^{++}$ and the Zaremba-Jaumann
  CSP. However, this Cauchy-elastic law admits no stored energy and
  fails the global LH-condition.\par
\endgroup
\end{figure}

\begin{figure}[p]\centering
\includegraphics[width=\linewidth,height=.76\textheight,keepaspectratio,clip]{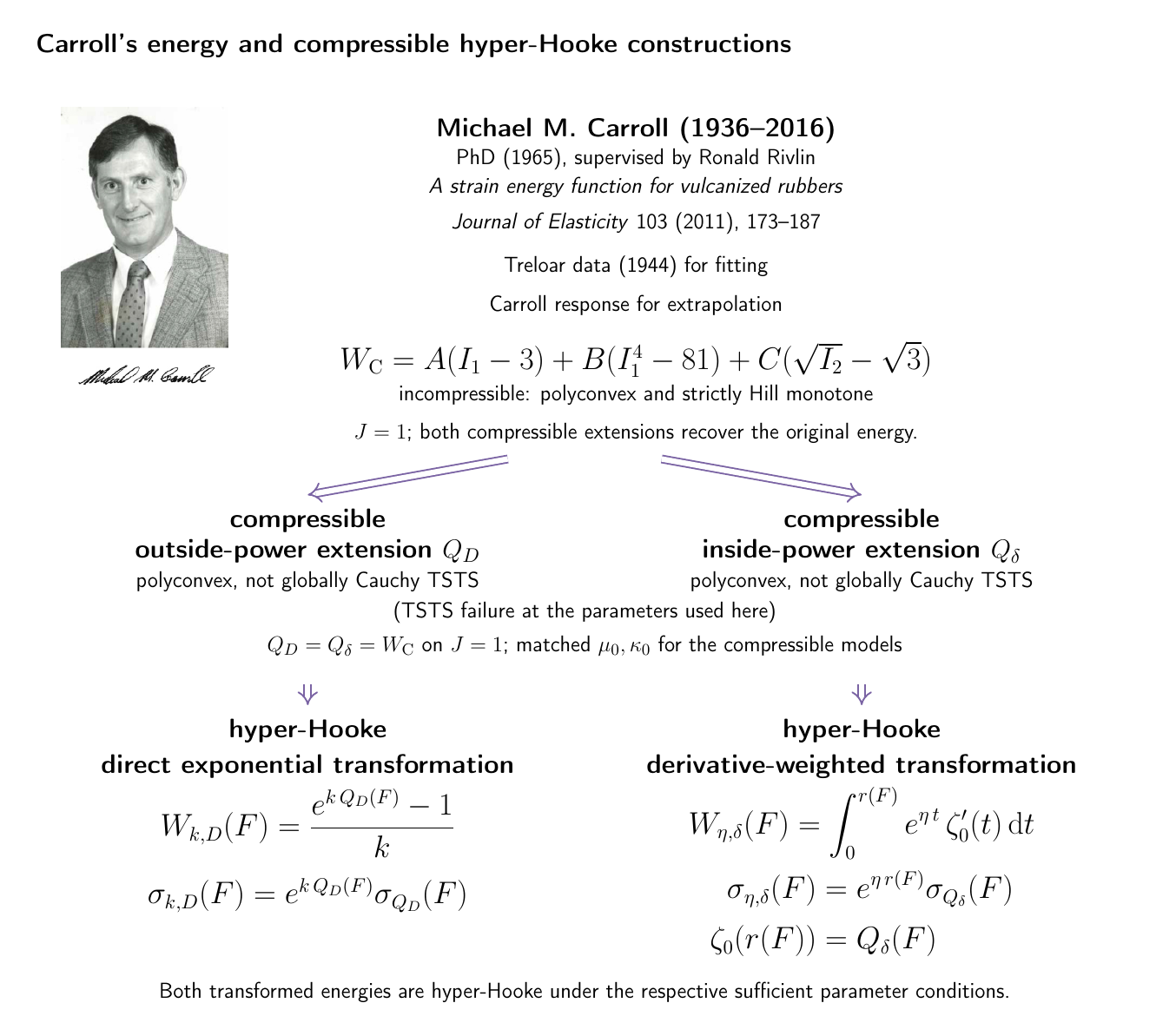}
\caption{Carroll's rubber energy and the two compressible hyper-Hooke
constructions. The two compressible energies recover the original energy
on $J=1$. The two transformations multiply the stresses of these
energies by the displayed positive factors. The untransformed
compressible energies fail global Cauchy TSTS at the parameters used
here, as shown in Sections 3.1 and 3.2. The sufficient conditions on the
outer function are given in those sections. Here $\zeta_0$ is the one-dimensional auxiliary profile of Section 3.2.1 defining $r(F)=\zeta_0^{-1}(Q_\delta(F))$.}
\end{figure}

\begin{figure}[htbp]\centering
\includegraphics[width=\linewidth]{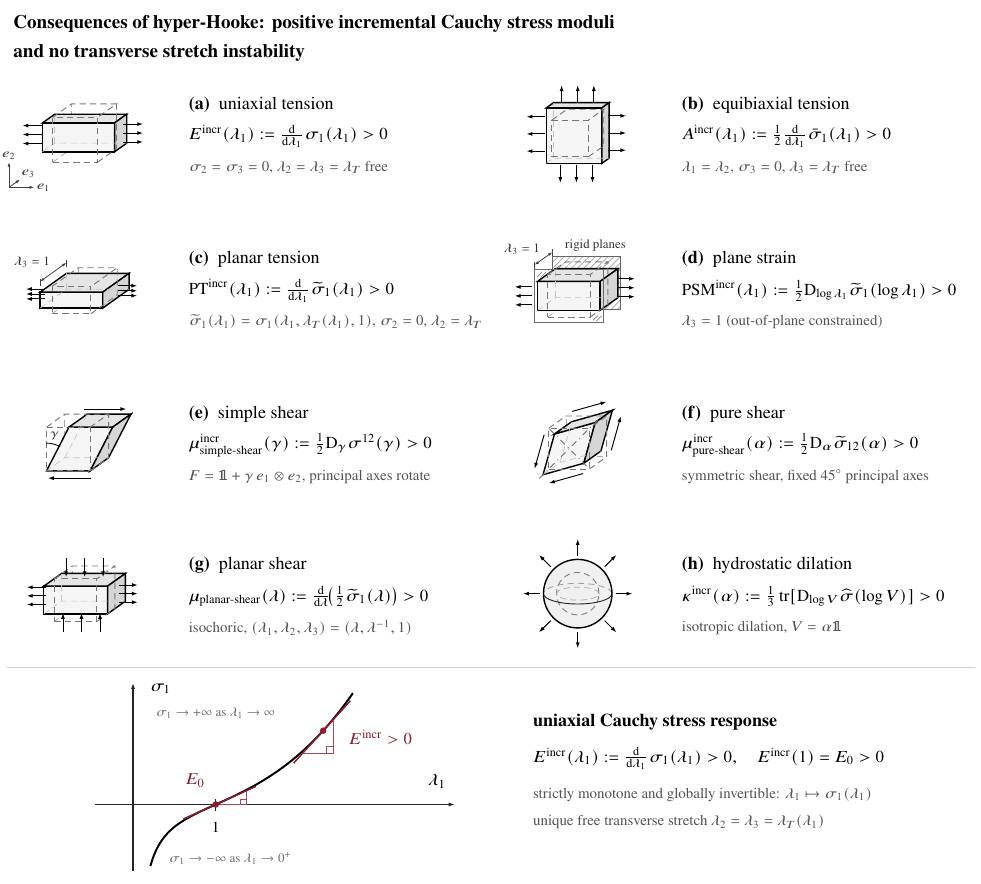}
\caption{Eight homogeneous loading protocols whose incremental Cauchy stress moduli are strictly positive for every isotropic hyper-Hooke solid as a direct consequence of global TSTS-M$^{++}$ and LH-ellipticity \citep{Neff2024,Neff2025CSP}: (a) uniaxial tension, (b) equibiaxial tension, (c) planar tension, (d) plane strain, (e) simple shear (where the principal axes rotate; TSTS-M$^{++}$ imposes no condition on simple shear, whose positivity follows from LH-ellipticity), (f) pure shear, (g) planar shear and (h) hydrostatic dilation. Polyconvexity alone does not imply positivity of these incremental Cauchy stress moduli apart from $\mu_{\mathrm{simple\text{-}shear}}^{\mathrm{incr}}>0$, nor invertibility of $V\mapsto\sigma(V)$. In the case of uniaxial tension, equibiaxial tension and planar tension, there is always a free transversal stretch parameter $\lambda_T$ that needs to be determined from homogeneous equilibrium in order to give the Cauchy stress response; TSTS-M$^{++}$ implies that the solution $\lambda_T=\lambda_T(\lambda_1)$ is unique, thereby excluding a priori the transverse-stretch stability problems investigated for standard compressible hyperelastic models \citep{Kossa2023NeoHookean,FodorKossa2024MooneyRivlin,Kossa2026OgdenStability}. Dashed wireframes denote the undeformed reference element, shaded solids the homogeneously deformed configuration, and parallel arrows the applied Cauchy tractions. The bottom inset illustrates the resulting strictly monotone and globally invertible uniaxial Cauchy stress response $\lambda_1\mapsto\sigma_1(\lambda_1)$ with reference Young's modulus $E_0$ at $\lambda_1=1$ and positive incremental modulus $E^{\mathrm{incr}}(\lambda_1)>0$ throughout.}
\label{fig:intro-8-moduli}
\end{figure}

\FloatBarrier

\section{Compressible extensions of the Carroll
energy}\label{compressible-extensions-of-the-carroll-energy}

The compressible extension requires a volumetric correction of Carroll's
constrained energy. Placing this correction outside or inside the fourth
power gives the compressible energies \(Q_{D}\) and \(Q_{\delta}\).
Both retain the Carroll energy at \(J=1\) and have a stress-free natural
state, polyconvexity and strict Hill monotonicity. Their different responses to
volume changes determine the outer functions used in Section 3.

\subsection{Original Carroll energy and reference-state
conditions}\label{original-carroll-energy-and-reference-state-conditions}

Let \(F\in\mathrm{GL}^+(3)\) denote the deformation gradient and
\(\mathds{1}\) the identity tensor. We use the standard invariants

\begin{equation}
I_1=\lVert F\rVert^2,\qquad I_2=\lVert\operatorname{Cof}F\rVert^2,\qquad J=\det F>0.
\label{eq:invariants}
\end{equation}

The original Carroll model is defined on \(J=1\) \citep{Carroll2011}.
After shifting the reference energy to zero, its energy reads

\begin{equation}
W_{\mathrm C}(F)=A(I_1-3)+B(I_1^4-81)+C(\sqrt{I_2}-\sqrt3).
\label{eq:carroll-energy}
\end{equation}

The compressible energy \(Q\) will satisfy \(Q(F)=W_{\mathrm C}(F)\) at
every state with \(J=1\), together with \(Q(\mathds{1})=0\) and
\(\mathrm D_FQ(\mathds{1})=0\). Equality of the constrained energies
preserves the corresponding incompressible stress differences. The final
transformation \(W=\Phi(Q)\) introduces a finite-strain stress
multiplier, and Section 4.3 evaluates its effect on the Treloar fitting
errors.

The volumetric correction must cancel the reference energy and stress of
the invariant terms while retaining their energy at \(J=1\). We
therefore calculate their reference values and slopes. For a general
deformation-gradient increment \(H\in\mathbb R^{3\times3}\),
\(\langle\mathrm D_FJ(\mathds{1}),H\rangle=\operatorname{tr}H\), and
\(\langle\mathrm D_FI_1(\mathds{1}),H\rangle=2\operatorname{tr}H\). The
remaining derivatives follow from the chain rule:

\begin{equation}
\langle\mathrm D_F(I_1^4)(\mathds{1}),H\rangle=216\operatorname{tr}H,\qquad \langle\mathrm D_F\sqrt{I_2}(\mathds{1}),H\rangle=\frac2{\sqrt3}\operatorname{tr}H.
\end{equation}

\subsection{Volumetric correction outside the fourth
power}\label{volumetric-correction-outside-the-fourth-power}

We add a volumetric function \(h_i(J)\) to each invariant term, as
listed in Table 1. Its reference value and slope cancel the original
term's energy and stress at the identity. These reference conditions fix
the value and first derivative at \(J=1\). We choose the remaining
nonlinear terms to obtain a nonnegative, polyconvex completed energy. We
use

\begin{equation}
h_i(J)=h_i(1)+h_i'(1)(J-1)+\gamma_i\,\phi(J),\qquad \phi(J)=J+\frac1J-2=\frac{(J-1)^2}{J},\qquad i=A,B,C.
\label{eq:completion-functions}
\end{equation}

The first two terms alone give negative A and C energies under uniform
volume changes. The nonnegative function \(\phi(J)\), with
\(\phi(1)=\phi'(1)=0\), supplies a correction without altering the
reference conditions. Requiring the common \(\frac{3}{J}+J\) form fixes
the ratio of its inverse and linear coefficients at 3 and gives

\begin{equation}
\gamma_i=-\frac32h_i'(1),\qquad h_i(J)=-\frac{h_i'(1)}2(\frac{3}{J}+J)+h_i(1)+2h_i'(1).
\end{equation}

Table 1 lists the reference values and completed terms. Nonnegativity is
verified below. Appendix A.1 gives the negative-energy example and
principal-stretch expressions.

\begin{table}[htbp]\centering
\caption{Reference conditions and volumetric corrections ($D\ge324B$).}
\vspace{2pt}
\begin{minipage}{\linewidth}\label{report-table-1-start}
\footnotesize\setlength{\tabcolsep}{2.5pt}\setlength{\extrarowheight}{0.5pt}\renewcommand{\arraystretch}{1.10}
\settowidth{\reportslopelhs}{$\displaystyle h_A^\prime(1)$}
\begin{tabular}{@{}P{(\linewidth-6\tabcolsep)*\real{0.25}}P{(\linewidth-6\tabcolsep)*\real{0.27}}P{(\linewidth-6\tabcolsep)*\real{0.18}}P{(\linewidth-6\tabcolsep)*\real{0.3}}@{}}
\toprule
{\bfseries\boldmath completed form} & {\bfseries\boldmath reference value and slope} & {\bfseries\boldmath correction coefficient} & {\bfseries\boldmath simplified complete term}\\
\midrule
\cellmath{A[I_1+h_A(J)]} & \slopecell{h_A(1)}{-3}\par\vspace{1pt}\slopecell{h_A'(1)}{-2} & \cellmath{\gamma_A=3} & \cellmath{A(I_1+\frac{3}{J}+J-7)}\\
\addlinespace[1pt]
\cellmath{B[I_1^4+h_B(J)]} & \slopecell{h_B(1)}{-81}\par\vspace{1pt}\slopecell{h_B'(1)}{-216} & \cellmath{\gamma_B=324} & \cellmath{B[I_1^4+108(\frac{3}{J}+J)-513]}\\
\addlinespace[1pt]
\cellmath{C[\sqrt{I_2}+h_C(J)]} & \slopecell{h_C(1)}{-\sqrt3}\par\vspace{1pt}\slopecell{h_C'(1)}{-\frac2{\sqrt3}} & \cellmath{\gamma_C=\sqrt3} & \cellmath{C\left[\sqrt{I_2}+\frac{1}{\sqrt3}\left(\frac{3}{J}+J-7\right)\right]}\\
\addlinespace[1pt]
\cellmath{(D-324B)\phi(J)} & \slopecell{\phi(1)}{\phi'(1)=0} & \cellmath{D-324B\ge0} & \cellmath{(D-324B)(J+\frac1J-2)}\\
\addlinespace[1pt]
\bottomrule\end{tabular}
\label{report-table-1-end}
\end{minipage}\end{table}

The B term is already nonnegative with \(h_B=135-216J\). The common form
instead gives \(h_B=108(\frac{3}{J}+J)-513=135-216J+324\,\phi(J)\). Its
added \(324B\,\phi(J)\) is offset by changing the independent
volumetric coefficient from \(D\) to \(D-324B\). The same complete energy therefore has the
two equivalent representations

\begin{equation}
\begin{aligned}
Q_{D}(F)&=A\left(I_1+\frac{3}{J}+J-7\right)+B\left[I_1^4+108\left(\frac{3}{J}+J\right)-513\right]
 +C\left[\sqrt{I_2}+\frac{1}{\sqrt3}\left(\frac{3}{J}+J-7\right)\right]+(D-324B)\phi(J)\\
&=A\left(I_1+\frac{3}{J}+J-7\right)+B(I_1^4-216J+135)
 +C\left[\sqrt{I_2}+\frac{1}{\sqrt3}\left(\frac{3}{J}+J-7\right)\right]+D\phi(J).
\end{aligned}
\label{eq:outside-core}
\end{equation}

Both reduce to
\(W_{\mathrm C}\) at \(J=1\). Subsequent calculations use the second
line of \eqref{eq:outside-core}. To verify nonnegativity, let
\(\lambda_i>0\) be the principal stretches and
\(J=\lambda_1\lambda_2\lambda_3\). The arithmetic-geometric mean
inequality gives

\begin{equation}
I_1\ge3J^{2/3},\qquad\sqrt{I_2}\ge\sqrt3J^{2/3},\qquad3J^{2/3}+\frac{3}{J}+J\ge7.\label{eq:invariant-lower-bounds}
\end{equation}

The first two bounds follow from the products
\(\lambda_1^2\lambda_2^2\lambda_3^2=J^2\) and
\((\lambda_1^2\lambda_2^2)(\lambda_2^2\lambda_3^2)(\lambda_3^2\lambda_1^2)=J^4\).
Equality requires equal principal stretches. For the last bound, three
copies of \(J^{2/3}\), three of \(\frac1J\) and one of \(J\) have
product 1. Equality requires \(J=1\). Substitution into the completed A
and C terms gives

\begin{equation}
\begin{aligned}
I_1+\frac3J+J-7&\ge3J^{2/3}+\frac3J+J-7\ge0,\\
\sqrt{I_2}+\frac1{\sqrt3}\left(\frac3J+J-7\right)&\ge\frac1{\sqrt3}\left(3J^{2/3}+\frac3J+J-7\right)\ge0.
\end{aligned}
\label{eq:completed-invariant-nonnegativity}
\end{equation}

Each expression vanishes precisely when \(J=1\) and the principal
stretches are equal, hence when \(\lambda_1=\lambda_2=\lambda_3=1\). For
the B term,

\begin{equation}
I_1^4-216J+135\ge81J^{8/3}-216J+135\ge0,\qquad (81J^{8/3})''=360J^{2/3}>0.
\label{eq:fourth-power-lower-bound}
\end{equation}

The tangent to \(81J^{8/3}\) at \(J=1\) is \(81+216(J-1)=216J-135\).
Strict convexity gives the second inequality, with equality only at
\(J=1\). Equality in the first inequality then requires all three
principal stretches to be 1. Adding the nonnegative \(324\phi(J)\) gives the common B form without changing its zero set.

The dimensionless expressions in
\eqref{eq:completed-invariant-nonnegativity} and the left-hand side of
\eqref{eq:fourth-power-lower-bound} depend only on the principal
stretches. They are objective and isotropic, nonnegative, and zero
exactly at rotations, so each is a scalar strain measure. The factor
\(\phi(J)\) measures volume change and vanishes at every isochoric
state. For \(A>0\), \(B,C\ge0\) and \(D\ge324B\), the positive A term
ensures that \(Q_{D}(F)=0\) holds exactly for \(F\in\mathrm{SO}(3)\),
even if either of the other invariant coefficients is zero. Every
rotation is an interior global minimizer of the differentiable energy
\(Q_{D}\). Thus \(\mathrm D_FQ_{D}(R)=0\) for every
\(R\in\mathrm{SO}(3)\), which gives the stress-free natural state.

For polyconvexity, collect the volumetric terms into $a_DJ^{-1}+b_DJ-c_D$, with
\begin{equation}
a_D=3A+\frac{3C}{\sqrt3}+D,\qquad b_D=A-216B+\frac C{\sqrt3}+D,\qquad c_D=7A-135B+\frac{7C}{\sqrt3}+2D.
\label{eq:volumetric-coefficients}
\end{equation}
On independent variables $Y,G\in\mathbb R^{3\times3}$ and $J>0$, take
\begin{equation}
\mathcal Q(Y,G,J)=A\|Y\|^2+B\|Y\|^8+C\|G\|+a_DJ^{-1}+b_DJ-c_D,\qquad Q_D(F)=\mathcal Q(F,\operatorname{Cof}F,\det F).
\label{eq:polyconvex-representative}
\end{equation}
The norm terms are convex, $a_D>0$ gives $(a_DJ^{-1})''=\frac{2a_D}{J^3}>0$, and $b_DJ-c_D$ is affine. Thus $\mathcal Q$ is jointly convex and $Q_D$ is polyconvex \citep{Ball1976,HartmannNeff2003}.

The original incompressible Carroll energy is likewise convex and
componentwise nondecreasing as a function of
\(K_1=\sqrt{I_1}=\lVert F\rVert\) and
\(K_2=\sqrt{I_2}=\lVert\operatorname{Cof}F\rVert\), satisfying the
corresponding incompressible sufficient condition
\citep{WollnerKlein2026Concurrent}.

\subsection{Volumetric correction inside the fourth
power}\label{volumetric-correction-inside-the-fourth-power}

The second extension places the volume correction inside the fourth
power. This makes the positive volumetric contribution of the B term
grow with distortion, which will support the slower weight in Section
3.2. Define the compressible energy by

\begin{equation}
\begin{aligned}
Q_{\delta}(F)&=A[I_1+h(J)]+B[(I_1+h(J)+3)^4-81]+C\left[\sqrt{I_2}+\frac{h(J)}{\sqrt3}\right],\\
h(J)&=\frac3J+J-7+\delta\,\phi(J),\qquad\phi(J)=J+\frac1J-2,\qquad\delta\ge0.
\end{aligned}
\label{eq:inside-core}
\end{equation}

Here \(h(J)=-3-2(J-1)+(3+\delta)\phi(J)\), so
\(h(1)=-3\) and \(h'(1)=-2\). The dimensionless
\(\delta\,\phi(J)\) adjusts bulk stiffness without changing reference
energy or stress. At \(J=1\), \(I_1+h+3=I_1\), and hence
\(Q_{\delta}=W_{\mathrm C}\). To track the completed first-invariant
and cofactor terms separately\footnote{An alternative construction is possible and places the volumetric correction associated with $I_2$ inside the square root.}, define

\begin{equation}
q_1=I_1+h(J),\qquad q_2=\sqrt3\sqrt{I_2}+h(J),\qquad Q_{\delta}=Aq_1+B[(q_1+3)^4-81]+\frac C{\sqrt3}q_2.
\label{eq:completed-invariants}
\end{equation}

The bounds \eqref{eq:invariant-lower-bounds} and
\(\delta\,\phi(J)\ge0\) give \(q_i\ge0\). Their reference values and
gradients follow from \(h(1)=-3\) and
\(h'(1)=-2\). For every \(R\in\mathrm{SO}(3)\) and
\(H\in\mathbb R^{3\times3}\),

\begin{equation}
q_i(R)=0,\qquad \langle\mathrm D_Fq_i(R),H\rangle=[2+h'(1)]\langle R,H\rangle=0,\qquad i=1,2.
\label{eq:core-reference-state}
\end{equation}

Both scalar strain measures vanish only at rotations. The compressible
energy is therefore nonnegative and has the same stress-free natural
state as $Q_D$. The functions $\lVert Y\rVert^2+h(J)$ and $\sqrt3\lVert G\rVert+h(J)$ are convex in the independent minors, and the scalar mapping $s\mapsto As+B[(s+3)^4-81]$ is increasing and convex for $s\ge0$. Appendix A.2 supplies the auxiliary extensions needed for a global convex representative. Thus the two extensions preserve the same isochoric energy and polyconvexity, while coupling volume and distortion differently.

\subsection{Hill monotonicity and the volumetric
contribution}\label{hill-monotonicity-and-the-volumetric-contribution}

The two compressible energies retain the same energy at \(J=1\), but
respond differently to increments that change volume. In \(Q_{D}\),
the volumetric correction is added independently of \(I_1^4\). In
\(Q_{\delta}\), differentiation of the fourth power acts on both
\(I_1\) and \(h(J)\), so the correction contributes a Hessian
term that grows with distortion. This difference determines the
subsequent conditions on the outer function. In the left polar
decomposition \(F=VR\) \citep{NeffLankeitMadeo2014Grioli}, let
\(V=\sqrt{FF^{\mathsf T}}\) be the positive-definite left stretch and
set \(X=\log V\in\operatorname{Sym}(3)\), so that \(V=e^X\) and
\(\log J=\operatorname{tr}X\). For an isotropic energy,
\(W(F)=W(V)=\widehat W(X)\), where \(\widehat W(X)=W(e^X)\). Kirchhoff
stress \(\tau\) and Cauchy stress \(\sigma\) satisfy Richter's relation
\citep{Richter1948,Graban2019Richter,NeffGrabanSchweickertMartin2020Richter,Neff2025Hypoelasticity}

\begin{equation}
\widehat\tau(X)=\mathrm D_X\widehat W(X)=e^{\operatorname{tr}X}\widehat\sigma(X),\qquad \widehat\sigma(X)=e^{-\operatorname{tr}X}\mathrm D_X\widehat W(X).
\label{eq:richter-relation}
\end{equation}

We use the Frobenius inner product to identify scalar differentials with
gradients, and a low dot for the action of a Hessian on an increment.
The pointwise strict Hill tangent condition requires
\(\langle\mathrm D_X\widehat\tau.H,H\rangle>0\) for every nonzero
\(H\in\operatorname{Sym}(3)\) \citep{Hill1968,Hill1970}. This tangent is
the energy Hessian \(\mathrm D_X^2\widehat W\) and is therefore
self-adjoint (major-symmetric). The strict Hill condition is
\(\mathrm D_{\log V}\widehat\tau(\log V)\in\operatorname{Sym}^{++}_4(6)\).
The estimates below verify it for both compressible energies. Increasing
convex transformations preserve this property.

At the symmetric stretch \(V=e^X\), the invariants and volume ratio are

\begin{equation}
\widehat I_1(X)=I_1(e^X)=\operatorname{tr}e^{2X},\qquad \widehat I_2(X)=I_2(e^X)=\operatorname{tr}e^{2[(\operatorname{tr}X)\mathds{1}-X]},\qquad J=e^{\operatorname{tr}X}.
\label{eq:logarithmic-invariants}
\end{equation}

The outside-power energy in logarithmic strain is
\begin{equation}
\widehat Q_D(X)=A\widehat I_1+B\widehat I_1^4+C\sqrt{\widehat I_2}+\frac{a_D}J+b_DJ-c_D.
\label{eq:outside-core-logarithmic}
\end{equation}
Here $a_D,b_D,c_D$ are the volumetric coefficients in \eqref{eq:volumetric-coefficients}, and hats denote evaluation at $V=e^X$. With respect to $X$, the Hessian of $A\widehat I_1$ is positive definite for $A>0$ on $\operatorname{Sym}(3)$, while $B\widehat I_1^4$ and $C\sqrt{\widehat I_2}$ are convex \citep{Voss2026Monotonicity,LewisSendov2001}. The second derivative of the volumetric term with respect to $\log J$ is $a_D/J+b_DJ$. Thus, for $a_D,b_D>0$,
\begin{equation}
\langle\mathrm D_X^2\widehat Q_D(X).H,H\rangle=\langle\mathrm D_X^2[A\widehat I_1+B\widehat I_1^4+C\sqrt{\widehat I_2}].H,H\rangle+\bigl(\frac{a_D}J+b_DJ\bigr)(\operatorname{tr}H)^2>0\qquad(H\ne0).
\label{eq:outside-core-log-hessian}
\end{equation}
By \eqref{eq:richter-relation}, this establishes the strict Hill condition for $Q_D$.

The volumetric correction inside the fourth power supplies volumetric curvature that grows with distortion. Expressing the completed quantities in terms of the standard invariants gives
\begin{equation}
\widehat q_1=\widehat I_1+h(J),\qquad\widehat q_2=\sqrt3\sqrt{\widehat I_2}+h(J),\qquad J=e^{\operatorname{tr}X}.
\label{eq:completed-logarithmic-invariants}
\end{equation}
The two terms share the same volumetric correction $h(J)$. Its second derivative with respect to $\log J$ is $J^2h''(J)+Jh'(J)=\frac{3+\delta}{J}+(1+\delta)J$. Differentiation of $\widehat Q_\delta=A\widehat q_1+B[(\widehat q_1+3)^4-81]+\frac C{\sqrt3}\widehat q_2$ twice along $H\in\operatorname{Sym}(3)$ gives
\begin{equation}
\begin{aligned}
\langle\mathrm D_X^2\widehat Q_\delta.H,H\rangle=12B(\widehat q_1&+3)^2\langle\mathrm D_X\widehat q_1,H\rangle^2\\
&+[A+4B(\widehat q_1+3)^3]\langle\mathrm D_X^2\widehat I_1.H,H\rangle+C\langle\mathrm D_X^2\sqrt{\widehat I_2}.H,H\rangle\\
&+\left[A+4B(\widehat q_1+3)^3+\frac C{\sqrt3}\right]\left[\frac{3+\delta}J+(1+\delta)J\right](\operatorname{tr}H)^2.
\end{aligned}\label{eq:inside-core-log-hessian}
\end{equation}
The first term is a nonnegative square. With respect to $X=\log V$, the Hessian of $\widehat I_1$ is positive definite and that of $\sqrt{\widehat I_2}$ is positive semidefinite on $\operatorname{Sym}(3)$ \citep{Voss2026Monotonicity,LewisSendov2001}. Dropping the first and third terms gives the estimate
\begin{equation}
\begin{aligned}
\langle\mathrm D_X^2\widehat Q_\delta.H,H\rangle\ge[A&+4B(\widehat q_1+3)^3]\langle\mathrm D_X^2\widehat I_1.H,H\rangle\\
&+\left[A+4B(\widehat q_1+3)^3+\frac C{\sqrt3}\right]\left[\frac{3+\delta}J+(1+\delta)J\right](\operatorname{tr}H)^2.
\end{aligned}\label{eq:inside-hessian-lower-bound}
\end{equation}
The first term is strictly positive for $H\ne0$, and the second is nonnegative, so $Q_\delta$ also satisfies strict Hill monotonicity. In \eqref{eq:outside-core-log-hessian}, the explicitly separated volumetric contribution depends only on $J$. In \eqref{eq:inside-hessian-lower-bound}, its coefficient also contains the cubic factor $4B(\widehat q_1+3)^3$. At fixed $J$, this contribution grows with distortion. Section 3 uses this bound to control the additional term arising when Kirchhoff stress is divided by $J$. The reference bulk moduli, which include all energy terms, are calculated in Section 4.

\section{Exponential and derivative-weighted
transformations}\label{exponential-and-derivative-weighted-transformations}

Both compressible energies satisfy the strict Hill condition. The transformed energies
must additionally ensure global Cauchy-stress monotonicity. Neff's
overview in Figure 1 distinguishes material stability from Cauchy-stress
constitutive stability, with its Hill branch restricted to \(J=1\) and
\(\operatorname{tr}H=0\). Section 2.4 has established the Hill condition
for the present compressible models. The local tests below distinguish
the increments used for ellipticity and Cauchy TSTS.

The hyper-Hooke construction combines ellipticity and Cauchy-stress
monotonicity. Following the Cauchy-stress formulation in Neff's slides
\citep{Neff2024}, write the isotropic Cauchy stress as a function
\(\sigma(\mathbf B)\) of the left Cauchy--Green tensor
\(\mathbf B=FF^{\mathsf T}\). With \(X=\log V\), this gives
\(\widehat\sigma(X)=\sigma(e^{2X})\). Bold \(\mathbf B\) distinguishes
the tensor from the Carroll coefficient \(B\). For nonzero
\(\xi,\eta\in\mathbb R^3\), the LH-condition can be rephrased in terms
of the Cauchy stress response\footnote{Cauchy elasticity specifies
  stress as a function of strain without assuming a stored-energy
  potential \citep{YavariGoriely2025Cauchy}. The present formula uses
  only the stress response and its tangent, and thus also applies in
  this setting. Polyconvexity and quasiconvexity, on the contrary, are
  conditions on a stored-energy function.} as

\begin{equation}
\left\langle\mathrm D_{\mathbf B}\sigma(\mathbf B).[\mathbf B(\xi\otimes\eta)+(\eta\otimes\xi)\mathbf B],\xi\otimes\eta\right\rangle>0.\label{eq:cauchy-lh}
\end{equation}

Let \(\mathbf D=\operatorname{sym}\mathrm D\mathbf v\) be the
rate-of-deformation tensor, with \(\mathbf v\) the spatial velocity. The
corotational stability postulate\footnote{The physical meaning of the corotational stability postulate (CSP): writing $\frac{\mathrm D^{\circ}}{\mathrm Dt}[\sigma]=\mathbb H^{\circ}.\mathbf D$, the rate condition $\langle\mathbf D,\mathbb H^{\circ}.\mathbf D\rangle=\langle\frac{\mathrm D^{\circ}}{\mathrm Dt}[\sigma],\mathbf D\rangle>0$ expresses true incremental stiffness in the current state. Here $\mathbf D$ is the actual physical stretching rate of the material in the current deformed configuration, and $\frac{\mathrm D^{\circ}}{\mathrm Dt}[\sigma]$ is an objective corotational rate of the true stress (force per current deformed area) perceived by a material observer rotating with the principal stretch axes. Requiring $\langle\frac{\mathrm D^{\circ}}{\mathrm Dt}[\sigma],\mathbf D\rangle>0$ for every nonzero $\mathbf D\in\operatorname{Sym}(3)$ means that, regardless of how much the material is already stretched or compressed, stretching it further in any direction must always increase the true stress projected onto that stretching direction. Conversely, if $\operatorname{sym}\mathbb H^{\circ}$ loses positive definiteness, a co-rotating observer can actively stretch the material while measuring a decreasing or stationary true stress ($\langle\frac{\mathrm D^{\circ}}{\mathrm Dt}[\sigma],\mathbf D\rangle\le 0$), indicating that the internal material resistance gives way to geometric cross-sectional thinning faster than true load-bearing resistance can build up.} \citep{Neff2025Hypoelasticity} reads,
for any suitable corotational rate \citep{Neff2025PositiveRates},

\begin{equation}
\bigl\langle\frac{\mathrm D^{\circ}}{\mathrm Dt}[\sigma],\mathbf D\bigr\rangle>0
\quad\text{for every }\mathbf D\in\operatorname{Sym}(3)\setminus\{0\}.
\label{eq:csp}
\end{equation}

For the Zaremba-Jaumann rate, in which
\(\frac{\mathrm D^{\circ}}{\mathrm Dt}[\sigma]=\frac{\mathrm D^{\mathrm{ZJ}}}{\mathrm Dt}[\sigma]=\dot\sigma+\sigma\Omega-\Omega\sigma\)
with \(\Omega=\operatorname{skew}\mathrm D\mathbf v\), and an isotropic
Cauchy-elastic relation \(\sigma=\sigma(\mathbf B)\), the postulate is
equivalent to

\begin{equation}
\left\langle\mathrm D_{\mathbf B}\sigma(\mathbf B).[\mathbf B\mathbf D+\mathbf D\mathbf B],\mathbf D\right\rangle>0.\label{eq:cauchy-csp}
\end{equation}

\citet{Leblond1992} studied this corotational Cauchy-stress
condition for isotropic hyperelasticity. For isotropic Cauchy
elasticity, \citet{Neff2025Hypoelasticity} establish the equivalence of
\eqref{eq:cauchy-csp} and TSTS-M\(^{++}\), namely
\(\langle\mathrm D_X\widehat\sigma(X).H,H\rangle>0\) for all nonzero
symmetric \(H\). The same equivalence holds for the logarithmic
corotational rate \citep{Neff2025Hypoelasticity}. Both rates belong to
the class of positive corotational rates characterised by
\citet{Neff2025PositiveRates}. This equivalence includes noncoaxial
increments. \(\mathbf B\) and \(\mathbf D\) need not commute.
\citet{DAgostino2025} (Appendices A.3-A.4) compare this condition with
the Jog-Patil criterion \citep{JogPatil2013} and with Kirchhoff-stress
monotonicity. The two tests share a common quadratic form but use
different increments: rank-one directions in \eqref{eq:cauchy-lh}, and
symmetric rates in \eqref{eq:cauchy-csp}. Our hyper-Hooke Carroll models
make both quadratic forms strictly positive under the sufficient
conditions below.

Cauchy stress is obtained by dividing Kirchhoff stress by the volume
ratio, so its tangent includes a contribution from changes in volume.
For either compressible energy \(Q\), write \(\widehat Q(X)=Q(e^X)\) and
take a twice continuously differentiable outer function \(\Phi\) with
\(\Phi'>0\). The energy \(W=\Phi(Q)\) gives
\(\widehat\sigma_W=\Phi'(\widehat Q)\widehat\sigma_Q=e^{-\operatorname{tr}X}\Phi'(\widehat Q)\mathrm D_X\widehat Q\).
Differentiation along \(X+tH\), with \(H\in\operatorname{Sym}(3)\),
yields

\begin{equation}
\frac{e^{\operatorname{tr}X}}{\Phi'(\widehat Q)}\langle\mathrm D_X\widehat\sigma_W(X).H,H\rangle ={}\langle\mathrm D_X^2\widehat Q(X).H,H\rangle+\frac{\Phi''(\widehat Q)}{\Phi'(\widehat Q)}\langle\mathrm D_X\widehat Q(X),H\rangle^2 -(\operatorname{tr}H)\langle\mathrm D_X\widehat Q(X),H\rangle.
\label{eq:outer-cauchy-tangent}
\end{equation}

The final mixed term comes from differentiating
\(e^{-\operatorname{tr}X}\) and can offset the positive contribution of
the Hessian of the compressible energy. A convex outer function adds a
nonnegative square with coefficient \(\frac{\Phi''}{\Phi'}\). The
condition on the outer function must therefore combine this term with
the Hessian of the compressible energy to control the mixed term at
every deformation. Equation \eqref{eq:outer-cauchy-tangent} holds for
every symmetric increment, including increments that do not commute with
\(X\). The estimates use the full tensor Hessian.

Both models also impose \(\Phi(0)=0\) and \(\Phi'(0)=1\) to preserve the
reference energy and moduli. Since \(Q(\mathds{1})=0\) and
\(\mathrm D_FQ(\mathds{1})=0\), the chain rule gives

\begin{equation}
\mathrm D_F^2(\Phi\circ Q)(\mathds{1}) =\Phi'(0)\mathrm D_F^2Q(\mathds{1}) +\Phi''(0)\mathrm D_FQ(\mathds{1})\otimes\mathrm D_FQ(\mathds{1}) =\mathrm D_F^2Q(\mathds{1}).
\label{eq:outer-reference-moduli}
\end{equation}

The outer transformation leaves the reference shear and bulk moduli unchanged. The added volumetric energy in Section 3.4 increases only the bulk modulus by $\kappa_{\mathrm{add}}$. Section 4 calibrates the volumetric parameters with this contribution included. At finite strain, \(\Phi'(Q)\) still changes the stress,
including at states with \(J=1\). An increasing convex outer function
also preserves the rotation zero set, stress-free natural state,
polyconvexity and strict Hill condition.

Both compressible energies satisfy
\(\langle\mathrm D_F^2Q(F).(\xi\otimes\eta),\xi\otimes\eta\rangle\ge2A\lVert\xi\otimes\eta\rVert^2\).
An increasing convex outer function therefore preserves strict
LH-ellipticity when \(A>0\). Appendix A.3 gives the proof and the
conversion to \eqref{eq:cauchy-lh}. Cauchy TSTS additionally requires
the conditions derived below. We first exponentiate \(Q_{D}\)
directly, then use the growing volumetric contribution of
\(Q_{\delta}\) to obtain slower stress amplification.

\subsection{Direct exponential transformation of the compressible
Carroll
energy}\label{direct-exponential-transformation-of-the-compressible-carroll-energy}

For the compressible energy \(Q_{D}\), first set \(\Phi(Q)=Q\) in
\eqref{eq:outer-cauchy-tangent} to examine the Cauchy-stress tangent
before transformation:

\begin{equation}
e^{\operatorname{tr}X}\langle\mathrm D_X\widehat\sigma_{Q_{D}}(X).H,H\rangle=\langle\mathrm D_X^2\widehat Q_{D}(X).H,H\rangle-(\operatorname{tr}H)\langle\mathrm D_X\widehat Q_{D}(X),H\rangle.
\label{eq:core-cauchy-tangent}
\end{equation}

For \(F=\operatorname{diag}(20,20^{-1/2},20^{-1/2})\) and
\(H=\frac{\operatorname{diag}(1,7,7)}{\sqrt{99}}\), use \(A,B,C,D\) from
Table 2. The right-hand side of \eqref{eq:core-cauchy-tangent} is
approximately \(-644.727\) MPa. This compressible energy satisfies
polyconvexity and the strict Hill condition and still fails global
Cauchy TSTS.

The direct exponential outer function has the constant ratio
\(\frac{\Phi''}{\Phi'}=k\), which supplies a nonnegative square in
\eqref{eq:outer-cauchy-tangent} to control the mixed term in
\eqref{eq:core-cauchy-tangent}. Denoting the stress generated by the
compressible energy as \(\sigma_{Q_{D}}\), define

\begin{equation}
W_{k,D}(F)=\frac{e^{k\,Q_{D}(F)}-1}{k},\qquad\quad \sigma_{k,D}(F)=e^{k\,Q_{D}(F)}\sigma_{Q_{D}}(F),\qquad k>0.
\label{eq:direct-energy}
\end{equation}

The invariants are dimensionless, whereas \(Q_{D}\) and the material
coefficients \(A,B,C,D\) have units of energy per reference volume,
expressed here in MPa. Both the transformed energy density and its
Cauchy stress in \eqref{eq:direct-energy} are also expressed in MPa.
Thus \(k\) has units MPa\(^{-1}\), the products \(kA,kB,kC,kD\) are
dimensionless, and \(\frac1k\) is an energy-density scale with units
MPa. This outer function satisfies the reference-state conditions in
\eqref{eq:outer-reference-moduli}, so the reference moduli equal those
of \(Q_{D}\).

Differentiating the stress in \eqref{eq:direct-energy}, substituting
\eqref{eq:outside-core-logarithmic} and completing the square gives the
following expression for the Cauchy-stress tangent:

\begin{equation}
\begin{aligned}[t]
e^{\operatorname{tr}X-k\widehat Q_{D}}\langle\mathrm D_X\widehat\sigma_{k,D}.H,H\rangle
&=\langle\mathrm D_X^2\widehat Q_{D}.H,H\rangle
 -(\operatorname{tr}H)\langle\mathrm D_X\widehat Q_{D},H\rangle
 +k\langle\mathrm D_X\widehat Q_{D},H\rangle^2\\
&=\langle\mathrm D_X^2[A\widehat I_1+B\widehat I_1^4+C\sqrt{\widehat I_2}].H,H\rangle\\
&\phantom{=\langle\mathrm D_X^2}{}+k\left(\langle\mathrm D_X\widehat Q_{D},H\rangle-\frac{\operatorname{tr}H}{2k}\right)^2
 +\left(\frac{a_D}J+b_DJ-\frac1{4k}\right)(\operatorname{tr}H)^2.
\end{aligned}
\label{eq:direct-cauchy-tangent}
\end{equation}

The first term is strictly positive for $H\ne0$, and the second is nonnegative. Since $a_D/J+b_DJ\ge2\sqrt{a_Db_D}$, a sufficient condition is
\begin{equation}
k\ge k_{\mathrm{suff}}(D):=\frac1{8\sqrt{[3(A+C/\sqrt3)+D][A+C/\sqrt3-216B+D]}},\quad A>0,\quad B,C\ge0,\quad a_D,b_D>0.
\label{eq:direct-bound}
\end{equation}
The assumption $D\ge324B$ used here ensures $a_D,b_D>0$. At equality in the threshold, the first term still supplies strictness. Modulus calibration and numerical parameter selection are given in Section 4.1.

The growth introduced by this transformation is apparent in the stress
multiplier \(e^{k\,Q_{D}}\): the compressible energy, including
Carroll's \(I_1^4\) term, enters the exponent and produces substantial
additional strain stiffening at large stretches. Derivative weighting
aims to reduce the growth of this multiplier while obtaining Cauchy
TSTS.

\paragraph{Closed-form direct-exponential hyper-Hooke energy}
Substituting \eqref{eq:outside-core} into \eqref{eq:direct-energy} gives the complete closed-form direct-exponential energy
\begin{equation}
\begin{aligned}
W_{k,D}(F)=\frac1k\Bigg\{\exp\!\Bigg(& (kA)\left(I_1+\frac3J+J-7\right)+(kB)(I_1^4-216J+135)\\
&+(kC)\left[\sqrt{I_2}+\frac1{\sqrt3}\left(\frac3J+J-7\right)\right]+(kD)\left(J+\frac1J-2\right)\Bigg)-1\Bigg\},
\end{aligned}
\label{eq:direct-energy-expanded}
\end{equation}
which defines a compressible hyper-Hooke model on $\mathrm{GL}^+(3)$ for $A>0$, $B,C\ge0$, $D\ge324B$ and $k\ge k_{\mathrm{suff}}(D)$ in \eqref{eq:direct-bound}. When independent adjustment of the initial bulk modulus is desired, Section~\ref{additional-volumetric-contribution} adds an optional purely volumetric potential $\psi(J;\kappa_{\mathrm{add}})$ to obtain $W_{k,D}^{\mathrm{compr}}$ in \eqref{eq:outside-volume-full-energies}.

\subsection{Derivative-weighted exponential
transformation}\label{derivative-weighted-exponential-transformation}

\subsubsection{Complete energy, stress and
growth}\label{complete-energy-stress-and-growth}

The untransformed compressible energy \(Q_{\delta}\) also fails global
Cauchy TSTS at the parameters in Table 2. For
\(X=\operatorname{diag}(6,-6,0)\) and
\(H=\operatorname{diag}(1,7,7)/\sqrt{99}\), the Cauchy tangent pairing
is approximately \(-2.25\times10^{13}\) MPa. Derivative weighting controls the growth of the transformed energy by
weighting the derivative of a scalar energy profile rather than
exponentiating the energy itself. Setting \(q_1=q_2=s\ge0\) in
\eqref{eq:completed-invariants}, we define the one-dimensional auxiliary
profile \(\zeta_0\) of the dimensionless variable \(s\ge0\) by

\begin{equation}
\zeta_0(s)=As+B[(s+3)^4-81]+\frac C{\sqrt3}s,\qquad \zeta_0'(s)=A+4B(s+3)^3+\frac C{\sqrt3}>0.\label{eq:scalar-base}
\end{equation}

Here \(\zeta_0(0)=0\) and primes denote derivatives with respect to \(s\).
Physically, the dimensionless variable \(s\ge0\) represents the common
value of the two shifted strain-invariant measures \(q_1=q_2=s\) in
\eqref{eq:completed-invariants} along the equal-invariant reference curve,
which is attained in pure volumetric deformation (\(q_1=q_2=q_v\)).
Applying the direct exponential transformation \eqref{eq:direct-energy}
to this one-dimensional profile gives
\(\zeta_{\mathrm{exp}}(s)=(e^{k\,\zeta_0(s)}-1)/k\), whose derivative is

\begin{equation}
\zeta_{\mathrm{exp}}'(s)=e^{k\,\zeta_0(s)}\zeta_0'(s).\label{eq:direct-scalar-derivative}
\end{equation}

In \eqref{eq:direct-scalar-derivative}, the full quartic profile
\(\zeta_0(s)\) sits inside the exponent, so the multiplier
\(e^{k\,\zeta_0(s)}\) grows as \(\exp(kBs^4)\) at large \(s\). This rapid
growth is the scalar origin of the super-exponential stiffening observed
for the direct exponential model in Section 4.4. To prevent the fourth
power from entering the exponent while keeping a smooth, strictly
increasing, convex outer transformation with \(\zeta_{\mathrm w}(0;\eta)=0\)
and \(\zeta_{\mathrm w}'(0;\eta)=\zeta_0'(0)\), our derivative-weighted
construction replaces \(e^{k\,\zeta_0(s)}\) by the slower factor
\(e^{\eta\, s}\) directly in front of \(\zeta_0'(s)\) and integrates afterwards in the following way:

\begin{equation}
\zeta_{\mathrm w}(s;\eta)=\int_0^s e^{\eta\, t}\,\zeta_0'(t)\,\mathrm dt,\qquad \zeta_{\mathrm w}'(s;\eta)=e^{\eta\, s}\,\zeta_0'(s),\qquad \eta>0.\label{eq:weighted-scalar-energy}
\end{equation}

Both \(s\) and \(\eta\) are dimensionless. For fixed positive
\(B,k,\eta\), the exponents of the two multipliers in
\eqref{eq:direct-scalar-derivative} and \eqref{eq:weighted-scalar-energy}
grow as \(kBs^4\) and \(\eta s\), respectively. Because \(\zeta_0\) is
strictly increasing from zero to infinity, the compressible energy
\(Q_{\delta}(F)\) uniquely determines the scalar argument for this
construction: the root \(r(F)=\zeta_0^{-1}(Q_{\delta}(F))\ge0\) is the
equivalent scalar strain intensity that maps any three-dimensional
deformation gradient \(F\) onto this one-dimensional reference curve at
the same core energy level, satisfying \(q_2(F)\le r(F)\le q_1(F)\).

The volumetric contribution in \eqref{eq:inside-hessian-lower-bound}
supports the slower stress multiplier under the sufficient TSTS
condition in Section 3.2.2. The weight uses the dimensionless scalar
\(r(F)=\zeta_0^{-1}(Q_{\delta}(F))\), which grows more slowly than the
compressible energy for \(B>0\). Equivalently, \(r=r(F)\ge0\) solves

\begin{equation}
\left(A+\frac C{\sqrt3}\right)r+B[(r+3)^4-81]=Q_{\delta}(F).
\label{eq:inverse-scalar-variable}
\end{equation}

Since the left-hand side increases from zero to infinity, the solution
\(r=r(F)\) is unique. Define the complete transformed energy by

\begin{equation}
W_{\eta,\delta}(F)=\int_0^{r(F)}e^{\eta\, t}\left[A+4B(t+3)^3+\frac C{\sqrt3}\right]\,\mathrm dt.
\label{eq:weighted-energy}
\end{equation}

The bracket is the complete derivative of the polynomial in
\eqref{eq:inverse-scalar-variable}: all A, B and C derivatives receive
the same weight. Integration gives zero reference energy.
Differentiating \eqref{eq:inverse-scalar-variable} and the upper limit
in \eqref{eq:weighted-energy} yields

\begin{equation}
\mathrm D_FW_{\eta,\delta}(F)=e^{\eta\, r(F)}\mathrm D_FQ_{\delta}(F),\qquad\sigma_{\eta,\delta}(F)=e^{\eta\, r(F)}\sigma_{Q_{\delta}}(F).\label{eq:weighted-stress}
\end{equation}

The same energy can be expressed as a function of the compressible
energy:

\begin{equation}
W_{\eta,\delta}(F)=\Phi(Q_{\delta}(F)),\qquad
\Phi(Q)=\int_0^Q e^{\eta\, \zeta_0^{-1}(q)}\,\mathrm dq.
\label{eq:weighted-outer-energy}
\end{equation}

This form connects derivative weighting to the general outer
transformation in \eqref{eq:outer-cauchy-tangent}.

Thus the full stress has one common multiplier, close to 1 when
\(\eta r\ll1\). Appendix A.2 gives the differentiation and integral
bounds. For fixed \(B>0\) on the three isochoric tensile paths,
\(Q_{\delta}\sim BI_1^4\) and \(r\sim I_1\). The direct exponent
\(kQ_{D}\) therefore grows as \(I_1^4\), whereas \(\eta r\) grows as
\(I_1\). Since \(I_1\) grows as \(\lambda^2\), the energy logarithms
grow as \(\lambda^8\) and \(\lambda^2\), respectively.

\subsubsection{Compatibility of the slower weight with
TSTS}\label{compatibility-of-the-slower-weight-with-tsts}

The derivative-weighted outer function contributes to the Cauchy-stress
tangent through its derivative ratio. Differentiating the integral in
Section 3.2.1 gives

\begin{equation}
\Phi'(Q)=e^{\eta\, \zeta_0^{-1}(Q)},\qquad \frac{\Phi''(Q)}{\Phi'(Q)}=\frac{\eta}{\zeta_0'(\zeta_0^{-1}(Q))}>0.
\label{eq:outer-derivative-ratio}
\end{equation}

The factor \(\frac{\Phi''(Q)}{\Phi'(Q)}\) in
\eqref{eq:outer-derivative-ratio} decreases as \(\zeta_0'(\zeta_0^{-1}(Q))\)
increases. The outer function is increasing and convex and satisfies the
reference-state conditions in \eqref{eq:outer-reference-moduli}.
Isotropy gives \(Q_{\delta}(F)=Q_{\delta}(V)\) for \(F=VR\), hence
\(r(F)=r(V)\). For differentiation with respect to \(X=\log V\), we use
\(\widehat r(X)=\zeta_0^{-1}(\widehat Q_{\delta}(X))=r(V)\), where
\(V=e^X\). Here, the hat denotes the representation as a function of
the logarithmic strain.

Substitute \eqref{eq:inside-hessian-lower-bound} and
\eqref{eq:outer-derivative-ratio} into \eqref{eq:outer-cauchy-tangent},
use $\frac{3+\delta}J+(1+\delta)J\ge2\sqrt{(3+\delta)(1+\delta)}$, use
\(\mathrm D_X\widehat Q_{\delta}=\zeta_0'(\widehat r)\mathrm D_X\widehat r\),
and complete the square to obtain

\begin{align}
&e^{\operatorname{tr}X-\eta\widehat r}\langle\mathrm D_X\widehat\sigma_{\eta,\delta}.H,H\rangle=\langle\mathrm D_X^2\widehat Q_{\delta}.H,H\rangle-(\operatorname{tr}H)\langle\mathrm D_X\widehat Q_{\delta},H\rangle+\frac{\eta}{\zeta_0'(\widehat r)}\langle\mathrm D_X\widehat Q_{\delta},H\rangle^2\label{eq:weighted-cauchy-tangent}\\
&\ge [A+4B(\widehat q_1+3)^3]\langle\mathrm D_X^2\widehat I_1.H,H\rangle+\eta \zeta_0'(\widehat r)\left(\langle\mathrm D_X\widehat r,H\rangle-\frac{\operatorname{tr}H}{2\eta}\right)^2+\left[2\sqrt{(3+\delta)(1+\delta)}\zeta_0'(\widehat q_1)-\frac{\zeta_0'(\widehat r)}{4\eta}\right](\operatorname{tr}H)^2.
\notag\end{align}

The first term is strictly positive and the square is nonnegative. To
control the remainder, \(I_1^2\ge3I_2\) implies \(q_2\le q_1\), hence
\(Q_{\delta}\le \zeta_0(q_1)\) and \(r\le q_1\). Since \(\zeta_0''\ge0\),

\begin{equation}
2\sqrt{(3+\delta)(1+\delta)}\zeta_0'(\widehat q_1)-\frac{\zeta_0'(\widehat r)}{4\eta}\ge\left[2\sqrt{(3+\delta)(1+\delta)}-\frac1{4\eta}\right]\zeta_0'(\widehat q_1).
\end{equation}

It is therefore sufficient that

\begin{equation}
\eta\ge\eta_{\mathrm{suff}}(\delta):=\frac1{8\sqrt{(3+\delta)(1+\delta)}},\qquad A>0,\quad B,C\ge0,\quad\delta\ge0.
\label{eq:weighted-bound}
\end{equation}

The first term in \eqref{eq:weighted-cauchy-tangent} preserves
strictness at equality, including noncoaxial increments. For \(B>0\) at
large deformation, \(\frac{\zeta_0'(r)}{4\eta}\) grows cubically in \(r\).
The completed fourth power supplies a positive coefficient growing
cubically in \(q_1\). The bound \(r\le q_1\) allows
\eqref{eq:weighted-bound} to control the former by the latter. Section
4.1 calibrates the parameters using the reference moduli.

\paragraph{Closed-form derivative-weighted hyper-Hooke energy}
Integrating the polynomial-exponential integral in \eqref{eq:weighted-energy} by parts gives the complete derivative-weighted energy in elementary closed form:
\begin{equation}
W_{\eta,\delta}(F)=e^{\eta\,r(F)}\,p_\eta(r(F))-p_\eta(0),
\label{eq:weighted-complete-closed}
\end{equation}
where $r(F)\ge0$ is the unique nonnegative root of $\bigl(A+\frac{C}{\sqrt{3}}\bigr)r+B[(r+3)^4-81]=Q_\delta(F)$ (equivalently $\zeta_0(r)=Q_\delta(F)$ in \eqref{eq:inverse-scalar-variable}) and
\begin{equation}
p_\eta(s)=\frac{1}{\eta}\left(A+\frac C{\sqrt3}\right)+4B\left[\frac{(s+3)^3}{\eta}-\frac{3(s+3)^2}{\eta^2}+\frac{6(s+3)}{\eta^3}-\frac{6}{\eta^4}\right].
\label{eq:weighted-antiderivative-poly}
\end{equation}
This energy defines a compressible hyper-Hooke model on $\mathrm{GL}^+(3)$ for $A>0$, $B,C\ge0$, $\delta\ge0$ and $\eta\ge\eta_{\mathrm{suff}}(\delta)$ in \eqref{eq:weighted-bound}; adding the optional volumetric potential $\psi(J;\kappa_{\mathrm{add}})$ in Section~\ref{additional-volumetric-contribution} yields $W_{\eta,\delta}^{\mathrm{compr}}$ in \eqref{eq:outside-volume-full-energies}.

\subsection{Coercive energy growth and global bijectivity of
Cauchy
stress}\label{coercive-energy-growth-and-global-bijectivity-of-cauchy-stress}

Both transformed energies have coercive growth. Let
\(g(F)=\lVert F\rVert^2+3/J+J-7\). The completed first-invariant term
and nonnegativity of the other terms in Sections 2.2 and 2.3 give
\(Q_{D}(F),Q_{\delta}(F)\ge A g(F)\). Direct exponentiation yields
\(W_{k,D}(F)\ge\frac{e^{k\,A g(F)}-1}{k}\). For derivative weighting,
Appendix B gives \(r(F)\ge c_0q_1(F)\ge c_0g(F)\) for some \(c_0>0\).
Since \(\zeta_0'(t)\ge A\), integration gives
\(W_{\eta,\delta}(F)\ge\frac{A}{\eta}(e^{\eta\, c_0g(F)}-1)\). With
\(A>0\) both energies therefore diverge as \(\lVert F\rVert\to\infty\),
\(J\to0^+\) or \(J\to\infty\).

The TSTS conditions above hold for all symmetric increments. Integration
along line segments in logarithmic-strain space therefore gives strict
two-point monotonicity and injectivity of the stress maps. Both models
also satisfy \(\lVert\widehat\sigma(X)\rVert\to\infty\) as
\(\lVert X\rVert\to\infty\). Together with tangent invertibility, this
gives surjectivity \citep{Katriel1994}. Appendix B provides the spectral
bounds, stress-growth estimates and full open-and-closed-image argument.

Under the respective conditions \eqref{eq:direct-bound} and
\eqref{eq:weighted-bound}, both models are finite, smooth, objective,
isotropic and polyconvex throughout \(\mathrm{GL}^+(3)\), and satisfy
strict LH-ellipticity, the strict Hill condition,
TSTS-\(\mathrm M^{++}\) and global stress bijectivity. They therefore
constitute the hyper-Hooke energies studied here. A prescribed Cauchy
stress uniquely determines the positive-definite left stretch \(V=e^X\).
Isotropy leaves the right rotation in \(F=VR\) undetermined. A termwise
combination of the two transformations, together with the corresponding
component proofs, is given in Appendix C.

The two models satisfy the same global constitutive requirements but
have different finite-strain stress multipliers. Section 4 compares
tensile, simple-shear, membrane and pure-volume responses with the
Carroll coefficients fixed and the reference moduli matched.

\subsection{An additional volumetric contribution}\label{additional-volumetric-contribution}

A separate volumetric energy changes the hydrostatic response while preserving the two transformations above. For fixed $a>0$, define $\psi(J;\kappa)=\frac{\kappa}{2a}[e^{a(\log J)^2}-1]$ for $J>0$ and $\kappa\ge0$. Retaining the algebraic completions in $Q_D$ and $Q_\delta$, we add $\psi(J;\kappa_{\mathrm{add}})$ after each transformation:
\begin{equation}
\begin{aligned}
W^{\mathrm{compr}}_{k,D}(F)&=\frac{e^{k\,Q_D(F)}-1}{k}+\frac{\kappa_{\mathrm{add}}}{2a}\left[e^{a(\log J)^2}-1\right],\\
W^{\mathrm{compr}}_{\eta,\delta}(F)&=\int_0^{r(F)}e^{\eta\, t}\left[A+4B(t+3)^3+\frac C{\sqrt3}\right]\,\mathrm dt+\frac{\kappa_{\mathrm{add}}}{2a}\left[e^{a(\log J)^2}-1\right],\qquad J=\det F>0.
\end{aligned}\label{eq:outside-volume-full-energies}
\end{equation}
Here $\kappa_{\mathrm{add}}\ge0$ has units of energy per reference volume, $a>0$ is dimensionless, and $r(F)$ is the unique nonnegative solution of $\zeta_0(r)=Q_\delta(F)$, and the integral in $W_{\eta,\delta}^{\mathrm{compr}}(F)$ evaluates to the closed form $e^{\eta\,r(F)}\,p_\eta(r(F))-p_\eta(0)$ in \eqref{eq:weighted-complete-closed}--\eqref{eq:weighted-antiderivative-poly}. The added term has zero value and slope at $J=1$. Thus both energies retain their stress-free natural state, and their energies and stresses at $J=1$ equal those of the respective transformations in Sections 3.1 and 3.2. The initial shear modulus is unchanged; the initial bulk modulus increases by $\kappa_{\mathrm{add}}$.

The additional Cauchy stress is spherical. Direct differentiation gives
\begin{equation}
\sigma^{\mathrm{compr}}_{k,D}(F)=e^{k\,Q_D(F)}\sigma_{Q_D}(F)+\partial_J\psi(J;\kappa_{\mathrm{add}})\mathds{1},\qquad \sigma^{\mathrm{compr}}_{\eta,\delta}(F)=e^{\eta\, r(F)}\sigma_{Q_\delta}(F)+\partial_J\psi(J;\kappa_{\mathrm{add}})\mathds{1}.
\label{eq:additional-volume-stresses}
\end{equation}
For $a\ge1/8$, the addition preserves polyconvexity, strict LH-ellipticity, strict Hill monotonicity, Cauchy TSTS-$\mathrm M^{++}$, and global Cauchy-stress bijectivity under the respective sufficient conditions of Sections 3.1 and 3.2. To verify this, differentiation with respect to $J$ gives
\begin{equation}
\partial_J^2\psi(J;\kappa_{\mathrm{add}})=\kappa_{\mathrm{add}}\frac{e^{a(\log J)^2}}{J^2}\left[1-\log J+2a(\log J)^2\right]\ge0.
\label{eq:additional-volume-convexity}
\end{equation}
The bracket has minimum $1-1/(8a)$. Convexity in the independent determinant variable preserves the convex representative. Since the determinant is affine along a rank-one line, the additional rank-one second variation is nonnegative, so the strict LH-condition of the transformed energy is preserved.

For a logarithmic-strain increment $H\in\operatorname{Sym}(3)$, the additional Cauchy tangent pairing is
\begin{equation}
\kappa_{\mathrm{add}}\frac{e^{a(\log J)^2}}{J}\left[1-\log J+2a(\log J)^2\right](\operatorname{tr}H)^2\ge0.
\label{eq:additional-volume-tsts}
\end{equation}
The strict Cauchy TSTS condition therefore persists, including at $a=1/8$. The logarithmic-strain Hessian of the added energy is $\kappa_{\mathrm{add}}e^{a(\log J)^2}[1+2a(\log J)^2](\operatorname{tr}H)^2$, which is nonnegative and preserves strict Hill monotonicity. The added stress also contributes the nonnegative quantity
\begin{equation}
\kappa_{\mathrm{add}}\frac{e^{a(\log J)^2}}J(\log J)^2
\label{eq:additional-volume-properness}
\end{equation}
to the pairing of Cauchy stress with $X=\log V$. The radial lower bounds in Appendix B consequently remain valid. Properness and the strictly positive tangent pairing give the same global bijectivity conclusion.

The reference moduli of the complete energies are
\begin{equation}
\begin{aligned}
\mu_0&=2A+216B+\frac C{\sqrt3},\\
\kappa^{\mathrm{compr}}_{k,D}&=\frac{16}3\left(A+\frac C{\sqrt3}\right)+360B+2D+\kappa_{\mathrm{add}},\qquad \kappa^{\mathrm{compr}}_{\eta,\delta}=\left(A+108B+\frac C{\sqrt3}\right)\left(\frac{16}3+2\delta\right)+\kappa_{\mathrm{add}}.
\end{aligned}\label{eq:additional-volume-moduli}
\end{equation}
For a prescribed common bulk modulus $\kappa_0$, the completion coefficients satisfy
\begin{equation}
D=\frac12\left[\kappa_0-\kappa_{\mathrm{add}}-\frac{16}3\left(A+\frac C{\sqrt3}\right)-360B\right],\qquad
\delta=\frac12\left[\frac{\kappa_0-\kappa_{\mathrm{add}}}{A+108B+C/\sqrt3}-\frac{16}3\right].
\label{eq:additional-volume-calibration}
\end{equation}
The chosen $\kappa_{\mathrm{add}}$ must leave $D$ and $\delta$ in their admissible ranges.

\section{Responses under multiple loading conditions with fixed material
parameters}\label{responses-under-multiple-loading-conditions-with-fixed-material-parameters}

All comparisons retain the original Carroll material coefficients
\(A,B,C\) listed in Table 2, giving the same reference shear modulus in
both models. Copeland's independent compression measurement supplies a
common reference bulk modulus. After specifying the added volumetric
stiffness, it determines \(D\) and \(\delta\) for the outside-power and
inside-power energies, respectively. The transformation parameters
\(k,\eta\) are then chosen at the sufficient TSTS bounds
\eqref{eq:direct-bound} and \eqref{eq:weighted-bound}. Equation
\eqref{eq:outer-reference-moduli} ensures that the transformation
preserves both reference moduli. All parameters are fixed before the
tensile comparison. The prescribed bulk modulus fixes the total initial
volumetric stiffness. We use \(\kappa_{\mathrm{add}}=\kappa_0/2\) and
\(a=1/6\) as a numerical example, allocating half of that stiffness to
the additional volumetric term. This allocation is specified before
comparison with the tensile data. Other admissible allocations follow
the same calibration formulas; the finite-volume response then follows
from the chosen energy.

\subsection{Common reference moduli and parameter
calibration}\label{common-reference-moduli-and-parameter-calibration}

Simple shear and uniform volume change determine the two reference
moduli. Under simple shear \(F=\mathds{1}+\gamma e_1\otimes e_2\), we
have \(I_1=I_2=3+\gamma^2\) and \(J=1\), giving
\(Q_D=(A+108B+\frac C{2\sqrt3})\gamma^2+O(\gamma^4)\). Under uniform
volumetric deformation,

\begin{equation}
Q_D(J^{1/3}\mathds{1})=\left(A+\frac C{\sqrt3}\right)\left(3J^{2/3}+\frac3J+J-7\right)+B(81J^{8/3}-216J+135)+D\phi(J).
\label{eq:outside-pure-volume}
\end{equation}

The second derivatives at \(J=1\) of the three bracketed expressions in
\eqref{eq:outside-pure-volume} are \(\frac{16}{3}\), \(360\) and \(2\),
respectively. Including the added volumetric energy, the reference shear and bulk moduli are therefore

\begin{equation}
\mu_0=2A+216B+\frac C{\sqrt3},\qquad \kappa_0=\frac{16}3\left(A+\frac C{\sqrt3}\right)+360B+2D+\kappa_{\mathrm{add}}.
\label{eq:reference-moduli}
\end{equation}

Copeland's specimen no.~I provides an external reference for the initial
bulk modulus \citep{Copeland1948}. Its isothermal compressibility \(\beta_T\) is
\(59\times10^{-12}\ \mathrm{cm^2/dyne}=5.9\times10^{-4}\ \mathrm{MPa}^{-1}\),
which determines \(\kappa_0=\frac1{\beta_T}\). We use this initial
compressibility to determine the volumetric parameter. The nominal
rubber-sulfur ratio and curing conditions are similar to those of
Treloar's specimen. The raw-rubber grade and batch differ. Copeland did
not specify the temperature of the compression tests
\citep{Treloar1944,Copeland1948}. Using its initial modulus as an
external reference assumes comparable bulk stiffness for the two
materials.

Solving \eqref{eq:reference-moduli} for the volumetric coefficient and
choosing the sufficient bound in \eqref{eq:direct-bound} gives

\begin{equation}
D=\frac12\left[\kappa_0-\kappa_{\mathrm{add}}-\frac{16}3\left(A+\frac C{\sqrt3}\right)-360B\right],\qquad k=k_{\mathrm{suff}}(D).
\label{eq:direct-calibration}
\end{equation}

Copeland's estimated compressibility error of about 5\%
\citep{Copeland1948} corresponds to \(\kappa_0\simeq1614\)-\(1784\) MPa.
Over this interval, the direct exponential model's Cauchy-stress
normalized root-mean-square error (NRMSE), defined in Section 4.2,
changes by at most 0.00116, 0.00323 and 0.00111 percentage points in
uniaxial, equibiaxial and planar tension, respectively.

For the derivative-weighted model, simple shear gives \(q_1=\gamma^2\)
and \(q_2=\frac{\gamma^2}{2}+O(\gamma^4)\), so the reference shear
modulus remains \(\mu_0\) in \eqref{eq:reference-moduli}. Under uniform
volumetric deformation, both completed quantities equal
\(q_v=3J^{2/3}+\frac{3}{J}+J-7+\delta\,\phi(J)\), with \(q_v'(1)=0\)
and \(q_v''(1)=\frac{16}{3}+2\delta\). Since
\(\zeta_0'(0)=A+108B+\frac C{\sqrt3}\), the bulk modulus is
\(\kappa_0=(A+108B+\frac C{\sqrt3})(\frac{16}{3}+2\delta)+\kappa_{\mathrm{add}}\). The
parameters are

\begin{equation}
\delta=\frac12\left[\frac{\kappa_0-\kappa_{\mathrm{add}}}{A+108B+\frac C{\sqrt3}}-\frac{16}3\right],\qquad \eta=\eta_{\mathrm{suff}}(\delta).
\label{eq:weighted-calibration}
\end{equation}

The Copeland reference satisfies the requirement
\(\kappa_0-\kappa_{\mathrm{add}}\ge(\frac{16}{3})(A+108B+\frac C{\sqrt3})\) for
\(\delta\ge0\). Thus \(\delta\) is determined by the reference bulk
modulus, and \(\eta\) is chosen at the sufficient bound for global TSTS.

The sufficient conditions also specify the freedom in choosing the
Carroll coefficients. For fixed \(D,k\), substituting
\(a_D=D+3(A+C/\sqrt3)\) and \(b_D=D+A+C/\sqrt3-216B\) in
\eqref{eq:direct-bound} gives the following sufficient restrictions on
the Carroll coefficients:
\begin{equation}
A>0,\qquad B,C\ge0,\qquad D\ge324B,\qquad [D+3(A+C/\sqrt3)](D+A+C/\sqrt3-216B)\ge\frac1{64k^2}.
\label{eq:direct-parameter-condition}
\end{equation}
For fixed \(\delta,\eta\) satisfying \eqref{eq:weighted-bound}, the
derivative-weighted model satisfies global TSTS for every \(A>0\) and \(B,C\ge0\).
Thus its sufficient TSTS threshold imposes no further relation among the
three Carroll coefficients when the volumetric parameter is fixed.

When the reference bulk modulus is prescribed, changing \(A,B,C\)
requires recalibration of \(D\) and \(\delta\) through \eqref{eq:direct-calibration} and
\eqref{eq:weighted-calibration}. The requirements \(D\ge324B\) and \(\delta\ge0\) then become, respectively,
\begin{equation}
\kappa_0-\kappa_{\mathrm{add}}\ge\frac{16}{3}(A+C/\sqrt3)+1008B,\qquad
\kappa_0-\kappa_{\mathrm{add}}\ge\frac{16}{3}(A+108B+C/\sqrt3).
\label{eq:bulk-conditions}
\end{equation}
For \(B\ge0\), the first bound implies the second. Every coefficient
triplet with \(A>0\) and \(B,C\ge0\) satisfying the first bound therefore
admits both models after \(k\) and \(\eta\) are chosen from
\eqref{eq:direct-bound} and \eqref{eq:weighted-bound}. At the coefficients
in Table 2, the first lower bound is approximately 1.093 MPa, compared
with \(\kappa_0-\kappa_{\mathrm{add}}=847.458\) MPa. The fitted
coefficients therefore satisfy the volumetric admissibility bounds.

The transformation parameters in Table 2 are chosen exactly at their sufficient
bounds. With \(\kappa_0\) fixed and all three Carroll coefficients
increased by 1\%, recalibrating \(D,\delta\) raises the sufficient
values of \(k\) and \(\eta\) by approximately 0.000323\% and
1.00033\%, respectively. Both models retain global TSTS when their
transformation parameters are increased accordingly. Decreasing all
three coefficients by 1\% lowers both sufficient thresholds, so the
original \(k,\eta\) remain admissible. The shear modulus changes by the
same percentage. With \(\eta\) fixed at its Table 2 value,
\eqref{eq:weighted-bound} holds after recalibration precisely when
\(A+108B+\frac C{\sqrt3}\) does not exceed its Table 2 value. These
variations remain within the sufficient parameter region. Strict TSTS
also holds at equality in \eqref{eq:direct-bound} and
\eqref{eq:weighted-bound}.

Table 2 collects the parameters and reference moduli used in the response
comparisons of Section 4. The compressible cores are defined in \eqref{eq:outside-core} and
\eqref{eq:inside-core}; the complete transformed energies used here are
given in \eqref{eq:outside-volume-full-energies}. Values in the table are rounded for display. Calculations use unrounded parameters.

\begin{table}[!htbp]\centering
\caption{Parameters and reference moduli used in the response comparisons of Section 4.}
\vspace{2pt}
\begin{minipage}{\linewidth}\label{report-table-2-start}
\footnotesize\setlength{\tabcolsep}{2.5pt}\setlength{\extrarowheight}{0.5pt}\renewcommand{\arraystretch}{1.10}
\begin{tabular}{@{}P{(\linewidth-6\tabcolsep)*\real{0.1}}P{(\linewidth-6\tabcolsep)*\real{0.21}}P{(\linewidth-6\tabcolsep)*\real{0.16}}P{(\linewidth-6\tabcolsep)*\real{0.53}}@{}}
\toprule
{\bfseries\boldmath quantity} & {\bfseries\boldmath value} & {\bfseries\boldmath unit} & {\bfseries\boldmath determination and applicable models}\\
\midrule
\cellmath{A} & \cellmath{0.15} & MPa & Carroll coefficient; all models\\
\addlinespace[1pt]
\cellmath{B} & \cellmath{3.1\times10^{-7}} & MPa & Carroll coefficient; all models\\
\addlinespace[1pt]
\cellmath{C} & \cellmath{0.095} & MPa & Carroll coefficient; all models\\
\addlinespace[1pt]
\cellmath{\kappa_0} & \cellmath{1694.915} & MPa & Copeland compressibility; both compressible models\\
\addlinespace[1pt]
\cellmath{\mu_0} & \cellmath{0.355} & MPa & from \cellmath{A,B,C} in \eqref{eq:reference-moduli}; all models\\
\addlinespace[1pt]
\cellmath{D} & \cellmath{423.182} & MPa & from \cellmath{\kappa_0} in \eqref{eq:direct-calibration}; direct exponential\\
\addlinespace[1pt]
\cellmath{k} & \cellmath{2.95095\times10^{-4}} & \cellmath{\mathrm{MPa}^{-1}} & \cellmath{k_{\mathrm{suff}}(D)} from \eqref{eq:direct-bound}; direct exponential\\
\addlinespace[1pt]
\cellmath{\delta} & \cellmath{2065.496} & dimensionless & from \cellmath{\kappa_0} in \eqref{eq:weighted-calibration}; derivative-weighted\\
\addlinespace[1pt]
\cellmath{\eta} & \cellmath{6.04596\times10^{-5}} & dimensionless & \cellmath{\eta_{\mathrm{suff}}(\delta)} from \eqref{eq:weighted-bound}; derivative-weighted\\
\addlinespace[1pt]
\bottomrule\end{tabular}
\label{report-table-2-end}
\end{minipage}\end{table}
\subsection{Tensile loading conditions and experimental
data}\label{tensile-loading-conditions-and-experimental-data}

We compare the complete direct exponential and derivative-weighted energies in
\eqref{eq:outside-volume-full-energies}, using the
parameters in Table 2. The original incompressible Carroll energy in
\eqref{eq:carroll-energy} provides the reference response. For either
compressible model, we use its principal-stretch representation
\(W(\lambda_1,\lambda_2,\lambda_3)\). The loading stretch \(\lambda\) is
prescribed. The free transverse stretch \(\lambda_3\) is determined by
zero traction and depends on the chosen energy \(W\), as explained
below. The three loading conditions give

\begin{equation}
\begin{aligned}
&\text{uniaxial: }\lambda_1=\lambda,\;\lambda_2=\lambda_3,\;J=\lambda\lambda_3^2,\qquad
\text{equibiaxial: }\lambda_1=\lambda_2=\lambda,\;J=\lambda^2\lambda_3,\\
&\text{planar: }\lambda_1=\lambda,\;\lambda_2=1,\;J=\lambda\lambda_3.
\end{aligned}
\label{eq:tensile-kinematics}
\end{equation}

For each compressible model, the common free-face condition is

\begin{equation}
\sigma_3(\lambda_1,\lambda_2,\lambda_3)=\frac{\lambda_3}{J}\,\mathrm D_{\lambda_3}W(\lambda_1,\lambda_2,\lambda_3)=0.
\label{eq:tensile-free-face}
\end{equation}

The partial derivative is taken with respect to the third of three
independent principal stretches before substituting the loading
conditions in \eqref{eq:tensile-kinematics}. In uniaxial tension,
isotropy and \(\lambda_2=\lambda_3\) also give \(\sigma_2=0\). In planar
tension, the second stretch is fixed at 1 and that direction carries a
reaction force.

The additional volumetric term contributes the same hydrostatic stress
\(\partial_J\psi(J;\kappa_{\mathrm{add}})\) to all principal components. The free-face equations are
therefore \(e^{k\,Q_D}\sigma_{Q_D,3}+\partial_J\psi(J;\kappa_{\mathrm{add}})=0\) and
\(e^{\eta\, r}\sigma_{Q_\delta,3}+\partial_J\psi(J;\kappa_{\mathrm{add}})=0\), respectively, where
\(\partial_J\psi(J;\kappa_{\mathrm{add}})=\kappa_{\mathrm{add}}(\log J)e^{a(\log J)^2}/J\).
The transformed energies generally have different free transverse stretches
from their core energies.

For the original incompressible model, \(J=1\) gives
\(\lambda_3=\lambda^{-1/2}\), \(\lambda^{-2}\) and \(\lambda^{-1}\) in
uniaxial, equibiaxial and planar tension, respectively. Its free-face
condition determines the incompressible pressure.

At each prescribed stretch \(\lambda\), we solve
\eqref{eq:tensile-free-face} with the fixed parameters in Table 2.
Numerically, the scalar equation is solved for \(\log J\), expressing
\(\lambda_3\) in terms of \(J\) and \(\lambda\) through
\eqref{eq:tensile-kinematics}. The resulting transverse stretch and
volume ratio determine the axial stress. This procedure is repeated at
every experimental stretch and every extrapolation point. Thus \(J\) is
a model output from the zero-traction condition, with no fitting of
individual volume ratios.

Under loading along the principal axes, the principal Biot stress
\(T_{\mathrm{Biot}}^i\) equals the corresponding principal nominal
stress \citep{Ghiba2026}. The Cauchy stress plotted below accounts for
the current area:

\begin{equation}
\sigma_i=\frac{\lambda_i}{J}T_{\mathrm{Biot}}^i.
\label{eq:principal-stress-conversion}
\end{equation}

The Treloar data transcription comprises 53 nonzero points: 24 in
uniaxial tension, 16 in equibiaxial tension and 13 in planar tension
\citep{Treloar1944,HyperSymTreloar}. The tensile data used here contain
no measured volume ratio at each loading stretch. Experimental Cauchy
stresses are therefore reconstructed using the incompressible
approximation \(J=1\). Both models are compared with these same
reconstructed data. Each compressible prediction uses its own \(J\)
obtained from \eqref{eq:tensile-free-face} and
\eqref{eq:tensile-kinematics}, and converts stress using
\eqref{eq:principal-stress-conversion}. The original equibiaxial reading
is the membrane tension divided by the reference thickness. Multiplying
this reading by \(\lambda\) gives the principal Biot stress, which is
then converted using \eqref{eq:principal-stress-conversion}
\citep{Treloar1944}. The unit conversion is
\(1\ \mathrm{kgf/cm^2}=0.0980665\) MPa. The experimental-range plots use
engineering strain \(\lambda-1\) on the horizontal axis, whereas the
extrapolation plots use stretch \(\lambda\).

\citet{Steinmann2012} discuss the limited reversibility of Treloar's
data at large stretches. We use Treloar's measured loading curves as a
benchmark for an idealised, highly nonlinear elastic response.
Calibration and validation for the actual rubber's elastic response
should be restricted to its reversible deformation range.

The two compressible energies can give different transverse solutions.
The final stress curves therefore reflect both volumetric correction and
outer transformation. The comparisons below examine the experimental
range and large stretches under the same loading conditions.

Table 3 reports the normalized root-mean-square error (NRMSE) of the
Cauchy-stress predictions. For each loading mode, let
\(\boldsymbol\sigma_{\mathrm{pred}},\boldsymbol\sigma_{\mathrm{data}}\in\mathbb R^n\)
contain the predicted and observed loading-direction Cauchy stresses at
the same \(n\) experimental stretches. The error is defined as

\begin{equation}
\mathrm{NRMSE}=\frac{\lVert\boldsymbol\sigma_{\mathrm{pred}}-\boldsymbol\sigma_{\mathrm{data}}\rVert_2}{\lVert\boldsymbol\sigma_{\mathrm{data}}\rVert_2}\times100\%.
\label{eq:response-error}
\end{equation}

Each loading mode is evaluated separately, with all model parameters
fixed.

\subsection{Response over the Treloar
range}\label{response-over-the-treloar-range}

\begin{figure}[htbp]
\centering
\includegraphics[width=\linewidth,height=.72\textheight,keepaspectratio]{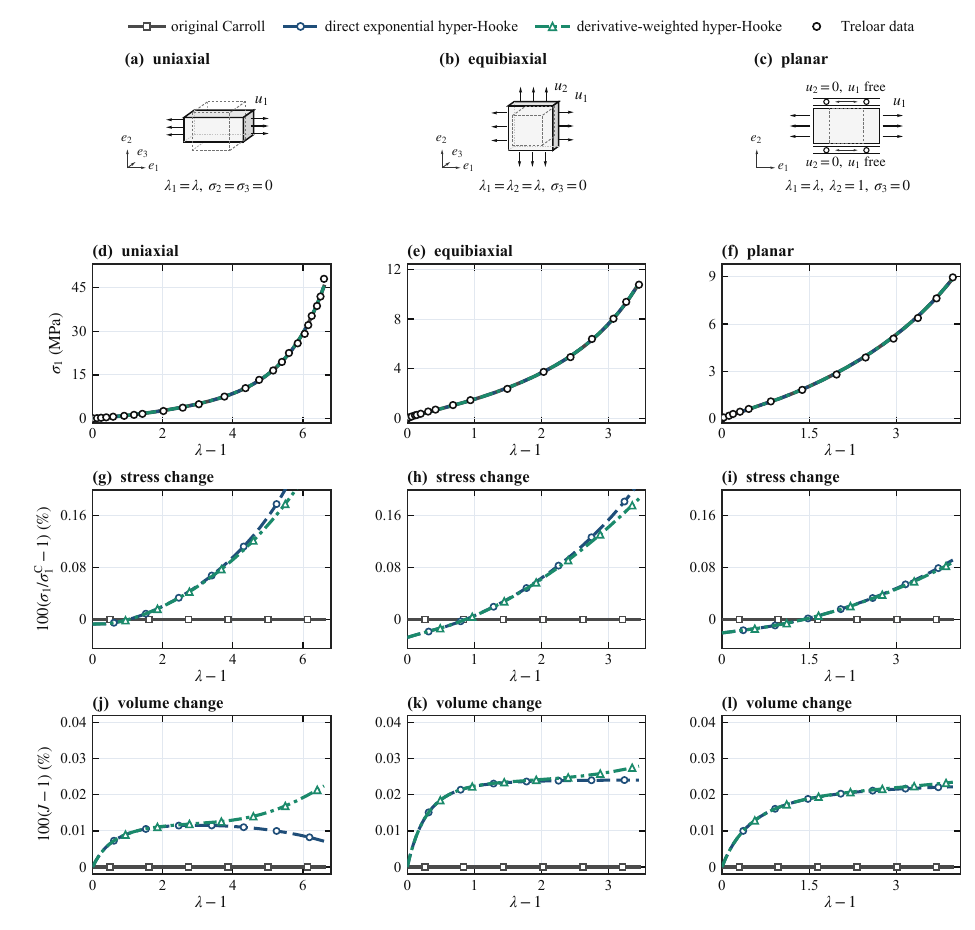}
\caption{Treloar tensile responses. Columns: uniaxial, equibiaxial
and planar tension. Rows: loading schematics, axial Cauchy stress, stress change relative to
the original Carroll model (\%), and volume change (\%). Black open
circles: Treloar data. Dark gray, navy and emerald curves: original Carroll,
direct exponential and derivative-weighted models.}
\label{fig:treloar}
\end{figure}

With fixed parameters, both models retain fitting errors close to the
original Carroll model (Figure~\ref{fig:treloar} and Table 3). Figure~\ref{fig:treloar} shows
loading-direction Cauchy stress, stress change relative to the original
model and volume change from the free-face solution. The stress change
measures differences between models, while the errors in Table 3 measure
deviations from experimental data.

\begin{table}[htbp]
\centering
\caption{Cauchy-stress NRMSE (\%) in the three loading modes.}
\vspace{2pt}
\footnotesize\setlength{\tabcolsep}{2.5pt}\setlength{\extrarowheight}{0.5pt}\renewcommand{\arraystretch}{1.10}
\begin{tabular}{@{}P{(\linewidth-6\tabcolsep)*\real{0.23}}P{(\linewidth-6\tabcolsep)*\real{0.26}}P{(\linewidth-6\tabcolsep)*\real{0.28}}P{(\linewidth-6\tabcolsep)*\real{0.23}}@{}}
\toprule
loading mode & original Carroll & direct exponential & derivative-weighted \\
\midrule
uniaxial & 2.9670\% & 2.9304\% & 2.9409\% \\
equibiaxial & 1.1480\% & 1.2003\% & 1.1931\% \\
planar tension & 1.6152\% & 1.6356\% & 1.6352\% \\
\bottomrule
\end{tabular}
\end{table}

The largest absolute NRMSE changes relative to the original Carroll
model are 0.0523 and 0.0451 percentage points for the direct exponential
and derivative-weighted models, respectively. In the order uniaxial,
equibiaxial and planar tension, the maximum \(100|J-1|\) over the
experimental range is 0.01157\%, 0.02795\% and 0.02223\% for the direct
exponential model, and 0.02248\%, 0.02795\% and 0.02351\% for the
derivative-weighted model. The maxima are evaluated over the sampled
stretches. At each prescribed stretch, we solve
\eqref{eq:tensile-free-face} for \(\lambda_3\) and then calculate \(J\)
from the corresponding product of principal stretches. For example, a
uniaxial prediction \(\lambda_3=\lambda^{-1/2}(1+\varepsilon)\) gives
\(J=(1+\varepsilon)^2\). Thus the volume-change curves report the
transverse response predicted by each compressible model. Treloar's data
supply the measured loading-direction force, without a simultaneous
volume measurement at each point.

\subsection{Large-stretch
extrapolation}\label{large-stretch-extrapolation}

\begin{figure}[htbp]
\centering
\includegraphics[width=\linewidth,height=.72\textheight,keepaspectratio]{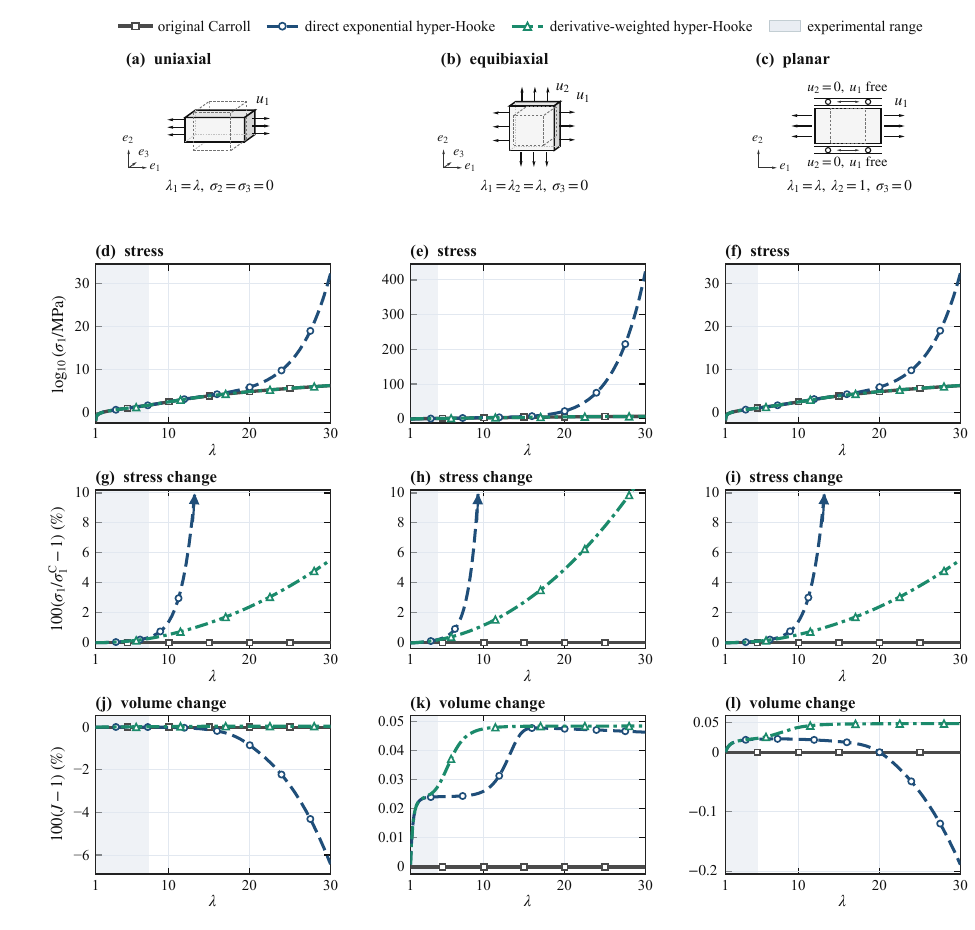}
\caption{Tensile extrapolation to \(\lambda=30\).
Columns and model colors follow Figure~\ref{fig:treloar}. Rows: loading schematics,
\(\log_{10}(\sigma_1/\mathrm{MPa})\), relative stress change (\%), and
volume change (\%). Gray shading marks the experimental ranges. Navy
arrows indicate stress changes above the 10\% axis limit.}
\label{fig:extrapolation}
\end{figure}

The direct exponential multiplier produces substantial additional stress
at large stretches. At a stretch of \(\lambda=30\), its Cauchy stresses
reach approximately \(10^{32}\), \(10^{424}\) and \(10^{32}\) MPa in the
three modes (Figure~\ref{fig:extrapolation} and Table 4). Equation \eqref{eq:direct-energy}
identifies the amplification factor \(e^{k\,Q_D}\).

The compressible extension changes the response relative to the original
Carroll model through the transverse stretches and volume ratio. The
exponential transformation then multiplies the stress by
\(e^{k\,Q_D}\). This factor remains close to 1 over the experimental
range. At large stretches, growth of the fourth-power invariant term
produces the additional amplification in Table 4 with the same \(k\).
The derivative-weighted model uses the second compressible energy and
the slower multiplier derived in Section 3.2.1. Its parameters follow
from the same reference moduli.

The steep growth can also be compared with strain-limiting models such
as Gent's energy \citep{Gent1996} and the generalised neo-Hookean model
of Anssari-Benam and Bucchi \citep{AnssariBenamBucchi2021}. Their stress
becomes singular at a finite limiting strain. The present transformed
energies remain finite at every \(F\in\mathrm{GL}^+(3)\), but their
different outer functions produce very different rates of stress growth.
The extrapolation curves compare these constitutive predictions beyond
the measured range.

Figure~\ref{fig:extrapolation} extends the free-face tensile paths to \(\lambda=30\) with the
same parameters. The base-10 logarithm of stress reveals the growth
scale of the direct exponential model. The relative stress change
compares both models with the original Carroll model.

\begin{table}[htbp]
\centering
\caption{Cauchy stress and volume ratio extrapolated to \(\lambda=30\) with the
fixed parameters in Table 2. Both quantities follow from the same
transverse zero-traction calculation used over the experimental range.}
\vspace{2pt}
\footnotesize\setlength{\tabcolsep}{2.5pt}\setlength{\extrarowheight}{0.5pt}\renewcommand{\arraystretch}{1.10}
\begin{tabular}{@{}P{(\linewidth-6\tabcolsep)*\real{0.23}}P{(\linewidth-6\tabcolsep)*\real{0.26}}P{(\linewidth-6\tabcolsep)*\real{0.28}}P{(\linewidth-6\tabcolsep)*\real{0.23}}@{}}
\toprule
loading mode & model & Cauchy stress / MPa & \(J\) \\
\midrule
uniaxial & original Carroll & \(1.628\times10^{6}\) & 1 \\
uniaxial & direct exponential & \(2.145\times10^{32}\) & 0.935690 \\
uniaxial & derivative-weighted & \(1.718\times10^{6}\) & 1.000467 \\
equibiaxial & original Carroll & \(1.302\times10^{7}\) & 1 \\
equibiaxial & direct exponential & \(1.658\times10^{424}\) & 1.000463 \\
equibiaxial & derivative-weighted & \(1.450\times10^{7}\) & 1.000484 \\
planar tension & original Carroll & \(1.633\times10^{6}\) & 1 \\
planar tension & direct exponential & \(2.593\times10^{32}\) & 0.998111 \\
planar tension & derivative-weighted & \(1.723\times10^{6}\) & 1.000484 \\
\bottomrule
\end{tabular}
\end{table}

At a stretch of \(\lambda=30\), the derivative-weighted stress exceeds
the original Carroll stress by approximately 5.5\%-11.4\%, far less than
the additional amplification of the direct exponential transformation.
The two transformed models differ in both the position of the volumetric
correction and the outer transformation. The first change provides the
Hessian contribution needed to support the slower weight, as shown in
Section 3.2.2. The resulting comparison measures their combined effect
on the free-face response. The original Carroll stresses also reach
\(10^6\)-\(10^7\) MPa in this extrapolation.

\subsection{Simple shear}\label{simple-shear}

Simple shear and equibiaxial dead loading compare stress components and
equilibrium stretches at the same parameters. The membrane example
concerns homogeneous antisymmetric Treloar-Kearsley (TK) bifurcation
under equal in-plane nominal tractions \citep{Kearsley1986}.

Superscripts distinguish the models. \(\sigma_{ij}\) denotes Cauchy
stress components, and \(N_1\) and \(N_2\) denote the first and second
normal-stress differences, respectively.

Prescribe \(F=\mathds{1}+\gamma e_1\otimes e_2\), where \(\gamma\) is
the amount of shear. Then \(J=1\) and \(I_1=I_2=3+\gamma^2\). The
original Carroll shear stress and normal-stress differences are

\begin{equation}
\sigma_{12}^{\mathrm C}=\left[2A+8B(3+\gamma^2)^3+\frac C{\sqrt{3+\gamma^2}}\right]\gamma,\qquad N_1^{\mathrm C}:=\sigma_{11}^{\mathrm C}-\sigma_{22}^{\mathrm C}=\gamma\sigma_{12}^{\mathrm C},\qquad N_2^{\mathrm C}:=\sigma_{22}^{\mathrm C}-\sigma_{33}^{\mathrm C}=-\frac{C\gamma^2}{\sqrt{3+\gamma^2}}.
\label{eq:carroll-shear}
\end{equation}

Write the original Carroll energy along simple shear as
\(W_{\mathrm C}^{\mathrm{sh}}(\gamma)=W_{\mathrm C}(F(\gamma))\). Along
this path, both compressible energies equal
\(W_{\mathrm C}^{\mathrm{sh}}(\gamma)=A\gamma^2+B[(3+\gamma^2)^4-81]+C[\sqrt{3+\gamma^2}-\sqrt3]\),
with \(q_1=\gamma^2\) and \(q_2=\sqrt3\sqrt{3+\gamma^2}-3\). The
derivative-weighted model's variable \(r\) satisfies
\(\zeta_0(r)=W_{\mathrm C}^{\mathrm{sh}}(\gamma)\). The spherical stress
from the volumetric derivatives cancels from the shear stress and
normal-stress differences, so the two models give

\begin{equation}
(\sigma_{12}^{k,D},N_1^{k,D},N_2^{k,D})=e^{k\,W_{\mathrm C}^{\mathrm{sh}}}(\sigma_{12}^{\mathrm C},N_1^{\mathrm C},N_2^{\mathrm C}),\qquad (\sigma_{12}^{\eta,\delta},N_1^{\eta,\delta},N_2^{\eta,\delta})=e^{\eta\, r}(\sigma_{12}^{\mathrm C},N_1^{\mathrm C},N_2^{\mathrm C}).
\label{eq:lifted-shear}
\end{equation}

\begin{figure}[htbp]
\centering
\includegraphics[width=\linewidth,height=.72\textheight,keepaspectratio]{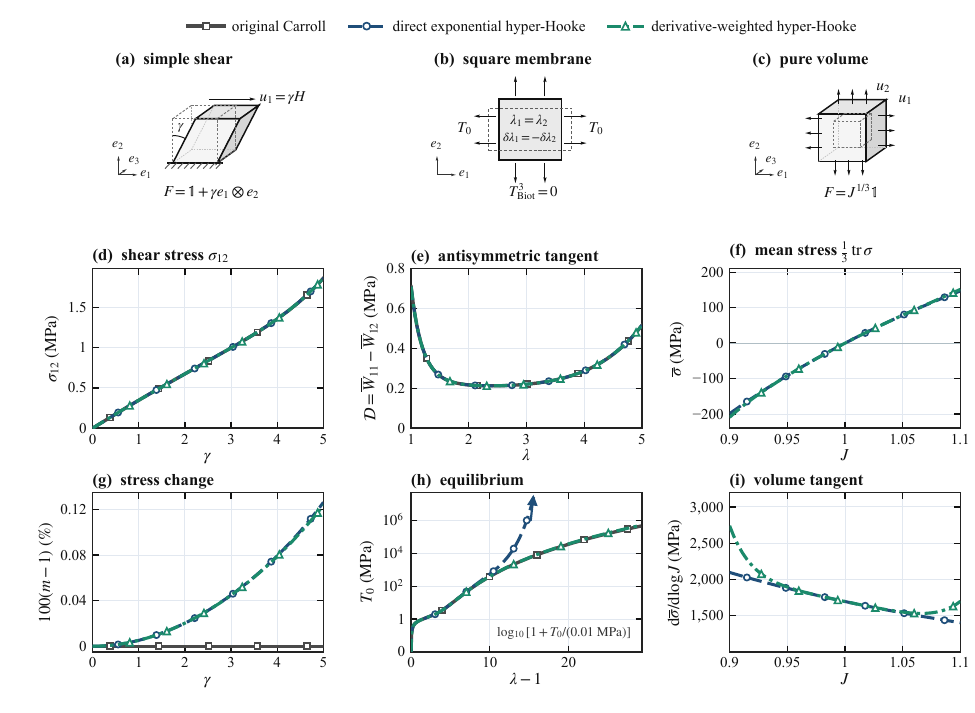}
\caption{Simple shear, equibiaxial membrane loading and pure volumetric
deformation (columns). (a)-(c) Loading schematics. \(H\) is the initial
height of the shear specimen. (d), (g) Shear stress and relative change
(\%). (e), (h) Membrane antisymmetric tangent and equilibrium stretch.
(f), (i) Mean Cauchy stress and logarithmic volumetric tangent. Model
colors follow Figure~\ref{fig:treloar}.}
\label{fig:shear-membrane-volume}
\end{figure}

All three models satisfy \(N_1=\gamma\sigma_{12}\). The shear stress and
both normal-stress differences share the multiplier
\(m=e^{k\,W_{\mathrm C}^{\mathrm{sh}}}\) for the direct exponential
transformation and \(m=e^{\eta\, r}\) for the derivative-weighted
transformation. Figure~\ref{fig:shear-membrane-volume}(g) plots their common relative change \(100(m-1)\%\), with
\(m=1\) at \(\gamma=0\). Since both compressible energies equal the same
Carroll energy along this isochoric path, the stress changes follow
directly from the two outer transformations.

Simple shear \(F(\gamma)=\mathds{1}+\gamma e_1\otimes e_2\) is a
rank-one path in deformation-gradient space. Rank-one convexity gives a
nondecreasing shear stress along this path. See Proposition 5.13 of
\citep{Wollner2026}. Here the fixed coefficient \(A>0\) gives a strictly
positive slope: the original model satisfies
\((W_{\mathrm C}^{\mathrm{sh}})'=\sigma_{12}^{\mathrm C}\) and
\((\sigma_{12}^{\mathrm C})'=2A+8B(3+\gamma^2)^3+48B\gamma^2(3+\gamma^2)^2+\frac{3C}{(3+\gamma^2)^{3/2}}>0\).
Using \(r'=\frac{\sigma_{12}^{\mathrm C}}{\zeta_0'(r)}\) gives

\begin{equation}
(\sigma_{12}^{k,D})'=e^{k\,W_{\mathrm C}^{\mathrm{sh}}}[(\sigma_{12}^{\mathrm C})'+k(\sigma_{12}^{\mathrm C})^2]>0,\qquad (\sigma_{12}^{\eta,\delta})'=e^{\eta\, r}\left[(\sigma_{12}^{\mathrm C})'+\frac{\eta(\sigma_{12}^{\mathrm C})^2}{\zeta_0'(r)}\right]>0.
\label{eq:positive-shear-tangent}
\end{equation}

Primes on stress denote derivatives with respect to \(\gamma\). At the
natural state, all three shear tangents equal \(\mu_0\).

At \(\gamma=5\), the original Carroll model gives
\(\sigma_{12}\simeq1.862\) MPa and \(N_2\simeq-0.449\) MPa. The direct
exponential and derivative-weighted models increase both shear stress
and \(|N_2|\) by 0.1263\% and 0.1236\%, respectively. Prescribed shear
fixes \(J=1\). Each compressible model determines its normal tractions
through its own stored energy.

\subsection{Square membrane under equibiaxial dead loading}\label{square-membrane-under-equibiaxial-dead-loading}
Following Kearsley's equal-load membrane setting \citep{Kearsley1986}
and the reduced-energy conditions discussed by \citet{Voss2026AvoidingTK},
consider an incompressible homogeneous membrane with principal stretches
\(\lambda_1,\lambda_2>0\) and \(\lambda_3=(\lambda_1\lambda_2)^{-1}\).
The reduced Carroll energy is
\(W_{\mathrm C,\mathrm{red}}^{\mathrm{inc}}(\lambda_1,\lambda_2)=W_{\mathrm C}(\lambda_1,\lambda_2,(\lambda_1\lambda_2)^{-1})\).
For \(A>0\), \(B,C\ge0\) and \(C<2A\),
\begin{equation}
\mathrm D^2W_{\mathrm C,\mathrm{red}}^{\mathrm{inc}}\succeq(2A-C)\mathds{1}\succ0.
\label{eq:reduced-carroll-hessian}
\end{equation}
Indeed, the reduced first invariant has Hessian bounded below by
\(2\mathds{1}\), its fourth power is convex, and the Hessian of the
reduced \(\sqrt{I_2}\) is bounded below by \(-\mathds{1}\). For the
coefficients in Table 2, \(2A-C=0.205\) MPa.

On \(J=1\), both completed energies coincide with the original Carroll
energy. Each lift therefore has reduced energy
\(\Phi\circ W_{\mathrm C,\mathrm{red}}^{\mathrm{inc}}\), and
\begin{equation}
\mathrm D^2(\Phi\circ W_{\mathrm C,\mathrm{red}}^{\mathrm{inc}})=\Phi'(W_{\mathrm C,\mathrm{red}}^{\mathrm{inc}})\,\mathrm D^2W_{\mathrm C,\mathrm{red}}^{\mathrm{inc}}+\Phi''(W_{\mathrm C,\mathrm{red}}^{\mathrm{inc}})\,\mathrm DW_{\mathrm C,\mathrm{red}}^{\mathrm{inc}}\otimes\mathrm DW_{\mathrm C,\mathrm{red}}^{\mathrm{inc}}\succ0.
\label{eq:reduced-lift-hessian}
\end{equation}
For direct exponentiation, \(\Phi'(q)=e^{k\,q}>0\) and
\(\Phi''(q)=ke^{k\,q}>0\). For derivative weighting,
\(\Phi'(q)=e^{\eta\, \zeta_0^{-1}(q)}>0\) and
\(\Phi''(q)=\eta e^{\eta\, \zeta_0^{-1}(q)}/\zeta_0'(\zeta_0^{-1}(q))>0\), as in
\eqref{eq:outer-derivative-ratio}.

Constant nominal tractions (dead loads) add a term linear in \(\lambda_1,\lambda_2\)
to the reduced potential and leave its Hessian unchanged. Thus the
incompressible Carroll model and both lifted incompressible reductions
admit at most one homogeneous equilibrium at each planar dead load and
exclude homogeneous bifurcations. Under equal in-plane loads, exchange
symmetry forces any equilibrium to satisfy \(\lambda_1=\lambda_2\),
excluding the Treloar-Kearsley bifurcation. Whether this is a desired feature remains open to discussion \citep{Voss2026AvoidingTK}.

Figure~\ref{fig:shear-membrane-volume}(e), (h) compares the membrane antisymmetric tangent and nominal
traction along the equibiaxial branches. The antisymmetric tangent is
\(\mathcal D=\overline W_{11}-\overline W_{12}\), where \(\overline W\)
is the in-plane energy with the thickness fixed by its respective
constraint. The original Carroll model uses \(\lambda_3=\lambda^{-2}\);
each compressible model uses its zero-thickness-traction solution. At
the nominal traction \(T_0\simeq4.339\times10^5\) MPa, the three models
predict equilibrium stretches of 30, 15.403 and 29.552, respectively.
The strong strain stiffening of the direct exponential limits stretch
under load control. This load corresponds to the large-stretch
extrapolation examined in Section 4.4.

\subsection{Pure volumetric
deformation}\label{pure-volumetric-deformation}

The pure-volume path compares the hydrostatic responses of the two
models at finite volume changes. Set \(F=J^{1/3}\mathds{1}\), \(J>0\),
and write \(\overline\sigma=\frac13\operatorname{tr}\sigma\) for the
mean Cauchy stress. Tension is positive, so hydrostatic pressure is
\(p=-\overline\sigma\). Equation \eqref{eq:outside-pure-volume} gives
the outside-power energy \(Q_D^v(J)\) on this path. Section 4.1
gives the inside-power variable
\(q_v(J)=3J^{2/3}+\frac{3}{J}+J-7+\delta(J+\frac1J-2)\). Here
\(Q_\delta=\zeta_0(q_v)\), and hence \(r=q_v\). The mean stresses and
logarithmic volumetric tangent are

\begin{equation}
\overline\sigma_{k,D}=e^{k\,Q_D^v}(Q_D^v)'+\partial_J\psi(J;\kappa_{\mathrm{add}}),\qquad
\overline\sigma_{\eta,\delta}=e^{\eta\, q_v}\zeta_0'(q_v)q_v'+\partial_J\psi(J;\kappa_{\mathrm{add}}),\qquad
K_\sigma=\frac{\mathrm d\overline\sigma}{\mathrm d\log J}=J\,\frac{\mathrm d\overline\sigma}{\mathrm dJ},
\label{eq:volumetric-responses}
\end{equation}

where primes on \(Q_D^v\) and \(q_v\) denote derivatives with
respect to \(J\), the prime on \(\zeta_0\) denotes its scalar derivative,
and \(\log\) is natural. At \(J=1\), both models give
\(\overline\sigma=0\) and \(K_\sigma=\kappa_0\), with the common
reference value listed in Table 2.

The two models have the same reference bulk modulus and predict
different hydrostatic responses at finite volume changes. At \(J=0.90\),
the direct exponential and derivative-weighted mean stresses are
\(-198.926\) and \(-209.473\) MPa, respectively. At \(J=1.10\), they are
\(147.162\) and \(151.767\) MPa. The derivative-weighted logarithmic
volumetric tangent is also larger at both endpoints. The stresses of the
compressible energies and outer multipliers explain these differences.

For the present parameters and these endpoints, the inside-power
volumetric correction is the main source of the hydrostatic stress
difference. The added volumetric stress is identical in the two models
at the same \(J\) and cancels from their difference. The outer multipliers
remain close to 1, and the difference between the core stresses accounts
for most of the difference between the final stresses.

The inside-power energy hydrostatic stress is
\(\zeta_0'(q_v)q_v'\), where \(\zeta_0'(q_v)=A+\frac C{\sqrt3}+4B(q_v+3)^3\).
Its derivative with respect to \(J\) also contains the positive term
\(\zeta_0''(q_v)(q_v')^2\). The inside-power extension introduces volume
change into the fourth-power term and thereby changes stress and tangent
at finite volume states. Derivative weighting gives smaller additional
strain stiffening in tension and larger mean-stress magnitudes and
volumetric tangents at these volume endpoints.

Global TSTS requires a positive volumetric tangent for both hydrostatic
responses. Along \(X=\frac13(\log J)\mathds{1}\), we have
\(\langle\mathrm D_X\widehat\sigma.\mathds{1},\mathds{1}\rangle=9K_\sigma>0\),
consistent with Figure~\ref{fig:shear-membrane-volume}(i). This condition constrains the sign of the
tangent. Its magnitude depends on the energy and parameters. Figure~\ref{fig:shear-membrane-volume}(f), (i) gives the corresponding hydrostatic predictions at the
prescribed reference bulk modulus.

\section{Fitting spherical-balloon inflation
data}\label{fitting-spherical-balloon-inflation-data}

Independent fits to four rubber-balloon datasets compare the three
models under equibiaxial inflation. We use all 76 points in Tables 3-6
of \citet{AnssariBenam2022Inflation}: Mallock (1891), Beatty (1987),
Rivlin and Saunders (1951), and Merritt and Weinhaus (1978). Each
dataset has its own fitted coefficients.

\subsection{Data, membrane equilibrium and
fitting}\label{data-membrane-equilibrium-and-fitting}

The reference radius and thickness are \(r_0\) and \(h_0\), and \(P\) is
the internal pressure minus the exterior pressure. This notation follows
the source, which treats the balloon as a thin spherical membrane and
uses the Laplace balance \citep{AnssariBenam2022Inflation}. The
thickness-to-radius ratios are 0.0125 for Mallock, 0.02 as assumed by
the source for Beatty, and the adopted average 0.026 for Merritt and
Weinhaus. The Rivlin-Saunders data give \(\frac{3Pr_0}{2h_0}\) in MPa.
Mallock reports the cavity-volume ratio \(v\), while the other datasets
report equibiaxial stretch \(\lambda\).

In spherical inflation, \(\lambda_1=\lambda_2=\lambda\) and the common
tangential Cauchy stress is \(\sigma_\theta=\sigma_1=\sigma_2\). The
current radius and thickness are \(\lambda r_0\) and \(h_0\lambda_3\),
respectively. Under the incompressibility constraint,
\(\lambda_3=\lambda^{-2}\) and \(v=\lambda^3\), while the material
volume ratio is \(J=1\). Imposing zero radial stress \(\sigma_3=0\) and
using the Laplace balance gives

\begin{equation}
P(\lambda)=\frac{2h_0}{r_0}\frac{\sigma_\theta(\lambda)}{\lambda^3},\qquad
\sigma_\theta^{\mathrm C}=2(\lambda^2-\lambda^{-4})\left(A+4BI_1^3+\frac{C\lambda^2}{2\sqrt{I_2}}\right),
\label{eq:balloon-pressure}
\end{equation}

where \(I_1=2\lambda^2+\lambda^{-4}\) and
\(I_2=\lambda^4+2\lambda^{-2}\). Eliminating the incompressible pressure
multiplier cancels the spherical stress contributed by volumetric
correction. The transformed tangential stresses are
\(e^{k\,W_{\mathrm C}}\sigma_\theta^{\mathrm C}\) and
\(e^{\eta\, r}\sigma_\theta^{\mathrm C}\), with the scalar \(r\) from
Section 3.2.1 satisfying \(\zeta_0(r)=W_{\mathrm C}\) on this path.

We fit \(A>0\) and \(B,C\ge0\), together with \(k\) or \(\eta\) for the
corresponding model. A nearly incompressible extension
is selected by prescribing \(\frac{\kappa_0}{\mu_0}=1000\), with
\(\mu_0\) given by \eqref{eq:reference-moduli}. This bulk modulus is a
model assumption. As in Section 4, we set \(\kappa_{\mathrm{add}}=\kappa_0/2\) and \(a=1/6\). The volumetric coefficients \(D\) and \(\delta\)
follow from \eqref{eq:direct-calibration} and
\eqref{eq:weighted-calibration}, respectively. The fitted transformation
parameters satisfy \eqref{eq:direct-bound} and
\eqref{eq:weighted-bound}.

Each fit minimizes the unweighted sum of squared residuals in the
published pressure ordinate. Two differential-evolution initializations
are followed by bounded least squares, and the smallest residual is
retained. At fixed coefficient and transformation ratios, the positive
shear modulus is eliminated analytically. The search intervals are
\(-28\le\log(\frac{216B}{2A})\le8\) and
\(-20\le\log[\frac{C}{2\sqrt3 A}]\le10\). For the direct and weighted
models, respectively, \(0\le\log(\frac{k}{k_{\mathrm{suff}}})\le25\) and
\(0\le\log(\frac{\eta}{\eta_{\mathrm{suff}}})\le25\). The small positive
lower bounds approximate zero coefficients. Table 6 lists the coefficients fitted
separately to each balloon dataset. NRMSE is evaluated by
\eqref{eq:response-error}, replacing the stress vectors with the
corresponding observed and predicted pressure ordinates.

We also evaluate both transformed models at finite compressibility using
the same fitted coefficients. The zero-radial-stress equation determines
\(\lambda_3=\frac{J}{\lambda^2}\), and equilibrium gives
\(P=\frac{2h_0}{r_0}\frac{J\sigma_\theta}{\lambda^3}\). Over the
tabulated states, \(|J-1|\le0.002734\) and the pressure changes by at
most 0.0743\% of the observed pressure range. The NRMSE change is below
0.0161 percentage points. Table 5 includes these errors in
parentheses.

\subsection{Pressure curves and fitting
errors}\label{pressure-curves-and-fitting-errors}

\begin{figure}[htbp]
\centering
\includegraphics[width=\linewidth,height=.72\textheight,keepaspectratio]{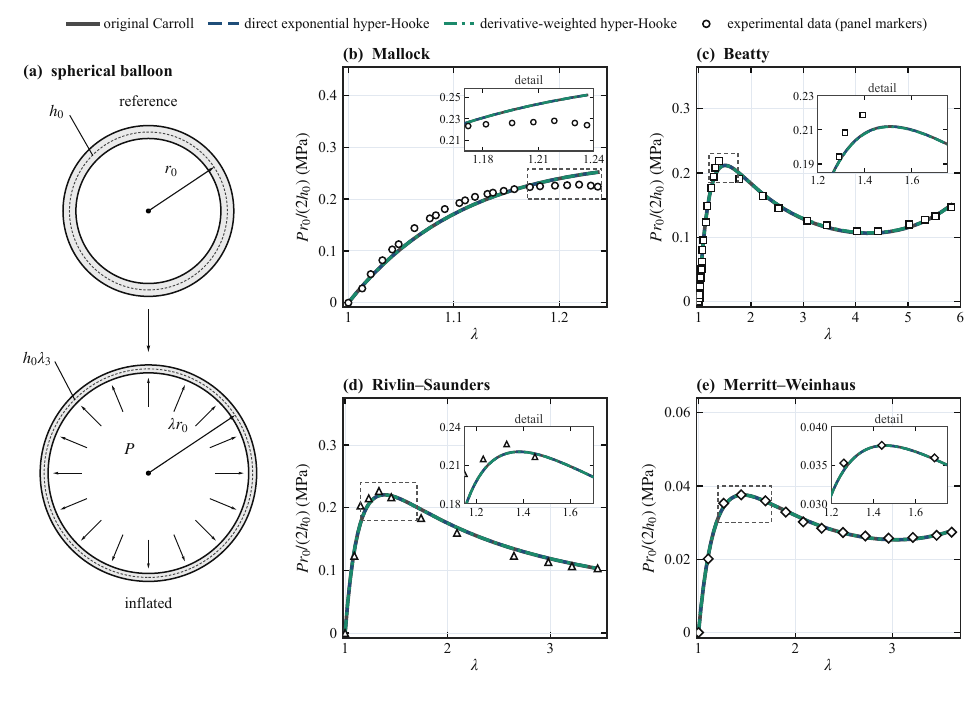}
\caption{Spherical-balloon inflation: (a) reference and inflated configurations,
with uniformly distributed internal pressure and thickness stretch
\(\lambda_3=\lambda^{-2}\) in the incompressible fits. (b)-(e) Mallock,
Beatty, Rivlin-Saunders and Merritt-Weinhaus data from Tables 3-6 of
\citet{AnssariBenam2022Inflation}. The solid dark gray, dashed navy and
dash-dotted emerald curves represent the original Carroll model, direct
exponential transformation and derivative-weighted transformation. Open
circles, squares, triangles and diamonds denote the four datasets,
respectively. All four curve panels use stretch \(\lambda\) and
\(\frac{Pr_0}{2h_0}\) in MPa. Mallock's volume ratio is converted by
\(\lambda=v^{1/3}\), and the Rivlin-Saunders ordinate is divided by 3.
Insets magnify the outlined regions. Curves cover the measured abscissa
ranges.}
\label{fig:balloon}
\end{figure}

The independently fitted models have similar pressure curves (Figure~\ref{fig:balloon}).
Their NRMSE values range from 1.657\% to 7.775\%, with a maximum
difference of 0.058 percentage points between models for the same
dataset (Table 5). These values measure calibration error at the
tabulated observations.

\begin{table}[htbp]
\centering
\caption{Pressure NRMSE (\%) for the four independently fitted spherical-balloon
datasets, using \eqref{eq:response-error}. Parentheses give the
finite-compressibility results at the same fitted coefficients and zero
radial stress.}
\vspace{2pt}
\footnotesize\setlength{\tabcolsep}{2.5pt}\setlength{\extrarowheight}{0.5pt}\renewcommand{\arraystretch}{1.10}
\begin{tabular}{@{}P{(\linewidth-8\tabcolsep)*\real{0.18}}P{(\linewidth-8\tabcolsep)*\real{0.14}}P{(\linewidth-8\tabcolsep)*\real{0.22}}P{(\linewidth-8\tabcolsep)*\real{0.26}}P{(\linewidth-8\tabcolsep)*\real{0.2}}@{}}
\toprule
dataset & points & original Carroll & direct exponential & derivative-weighted \\
\midrule
Mallock & 24 & 7.771 & 7.775 (7.791) & 7.775 (7.791) \\
Beatty & 26 & 5.528 & 5.532 (5.531) & 5.522 (5.522) \\
Rivlin and Saunders & 12 & 6.742 & 6.801 (6.816) & 6.801 (6.816) \\
Merritt and Weinhaus & 14 & 1.657 & 1.661 (1.662) & 1.658 (1.660) \\
\bottomrule
\end{tabular}
\end{table}

The Beatty fits reach their first pressure maximum near
\(\lambda=1.51\), compared with the largest tabulated pressure at
\(\lambda=1.39\). The Merritt-Weinhaus fits have a maximum near
\(\lambda=1.46\) and a minimum near \(\lambda=3.04\) for the lifted
models (3.03 for the original Carroll model). All three models
reproduce the descending Rivlin-Saunders branch. The Mallock fits
approach the neo-Hookean limit and increase throughout the measured
range, while the last three pressure measurements decrease from 5.70 to
5.60 kPa (Figure~\ref{fig:balloon}(b)).

Pressure includes the changing radius and thickness through the factor
\(\lambda^{-3}\) in \eqref{eq:balloon-pressure}. A decreasing pressure branch
is therefore compatible with monotonic Cauchy stress as a function of
logarithmic strain. The curves describe uniform spherical membrane
equilibria. Nonspherical perturbations and pressure-controlled jumps
require a structural stability analysis.

\begin{table}[htbp]
\centering
\caption{Fitted spherical-balloon parameters. Original, direct and weighted
denote the Carroll energy and the two models. The coefficients \(A,B,C\)
are in MPa, \(k\) is in MPa\(^{-1}\), and \(\eta\) is dimensionless.
The prescribed ratio \(\kappa_0/\mu_0=1000\) determines \(D\) and
\(\delta\) through \eqref{eq:direct-calibration} and
\eqref{eq:weighted-calibration}. Entries have three significant figures.
Values below \(10^{-10}\) MPa are shown as upper bounds.}
\vspace{2pt}
\footnotesize\setlength{\tabcolsep}{2.5pt}\setlength{\extrarowheight}{0.5pt}\renewcommand{\arraystretch}{1.10}
\begin{tabular}{@{}P{(\linewidth-12\tabcolsep)*\real{0.2}}P{(\linewidth-12\tabcolsep)*\real{0.1}}P{(\linewidth-12\tabcolsep)*\real{0.14}}P{(\linewidth-12\tabcolsep)*\real{0.14}}P{(\linewidth-12\tabcolsep)*\real{0.14}}P{(\linewidth-12\tabcolsep)*\real{0.14}}P{(\linewidth-12\tabcolsep)*\real{0.14}}@{}}
\toprule
dataset & model & \(A\) & \(B\) & \(C\) & \(k\) & \(\eta\) \\
\midrule
Mallock & original & 0.216 & \(<10^{-10}\) & \(1.55\times10^{-9}\) & -- & -- \\
 & direct & 0.216 & \(<10^{-10}\) & \(1.55\times10^{-9}\) & 0.00116 & -- \\
 & weighted & 0.216 & \(<10^{-10}\) & \(1.55\times10^{-9}\) & -- & 0.00025 \\
Beatty & original & \(4.95\times10^{-6}\) & \(1.99\times10^{-7}\) & 0.378 & -- & -- \\
 & direct & \(4.95\times10^{-6}\) & \(1.87\times10^{-7}\) & 0.377 & 0.0023 & -- \\
 & weighted & \(4.94\times10^{-6}\) & \(1.85\times10^{-7}\) & 0.377 & -- & 0.000697 \\
Rivlin-Saunders & original & 0.178 & \(<10^{-10}\) & \(1.27\times10^{-9}\) & -- & -- \\
 & direct & 0.178 & \(<10^{-10}\) & \(1.27\times10^{-9}\) & 0.00141 & -- \\
 & weighted & 0.178 & \(<10^{-10}\) & \(1.27\times10^{-9}\) & -- & 0.00025 \\
Merritt-Weinhaus & original & 0.0139 & \(2.54\times10^{-7}\) & 0.0364 & -- & -- \\
 & direct & 0.0141 & \(2.48\times10^{-7}\) & 0.036 & 0.0102 & -- \\
 & weighted & 0.0141 & \(2.49\times10^{-7}\) & 0.036 & -- & 0.000357 \\
\bottomrule
\end{tabular}
\end{table}

\FloatBarrier\providecommand{\femfigdir}{figure-assets}
\section{Three-dimensional finite element examples}\label{three-dimensional-finite-element-examples}

Sections~\ref{responses-under-multiple-loading-conditions-with-fixed-material-parameters} and~\ref{fitting-spherical-balloon-inflation-data} analyze homogeneous deformations and uniform spherical membranes. Practical elastomer components also experience strongly inhomogeneous three-dimensional deformation fields, where tension, shear, ligament bending and local volume change act together. To test the present hyper-Hooke models under such conditions, we run two three-dimensional finite element examples on a perforated five-hole plate with a straight slit. All seven models share the same small-strain shear and bulk moduli $(\mu_0,\kappa_0)$. The first example tests multi-mode calibration from limited low-stretch data and blind three-dimensional prediction against planar digital image correlation (DIC) measurements on unfilled silicone rubber. The second drives the same perforated plate to remote stretch $\Lambda=8.0$ under combined biaxial tension and shear at two bulk-modulus levels, separating large-stretch deformation kinematics, local volumetric swelling, pointwise true-stress-true-strain monotonicity (TSTS-M$^{++}$), positive definiteness of the assembled material tangent $K_{\mathrm{mat}}^{\mathrm{ZJ}}$ and nonlinear solver cost.

\subsection{Comparison energies, specimen geometry and finite element diagnostics}\label{comparison-energies-specimen-geometry-and-finite-element-diagnostics}

Seven compressible isotropic strain energies share the reference moduli $(\mu_0,\kappa_0)$, with first Lam\'e parameter $\lambda_{\mathrm L,0}=\kappa_0-\tfrac{2}{3}\mu_0$, and are solved on the same meshes with the same equilibrium tolerances. Let $I_1=\|F\|^2$, $I_2=\|\operatorname{Cof} F\|^2$, $J=\det F>0$ and $\phi(J)=J+J^{-1}-2$. For convenience, we recall the three Carroll-based energies from Sections~\ref{compressible-extensions-of-the-carroll-energy} and~\ref{exponential-and-derivative-weighted-transformations}. Using the outside-power core \eqref{eq:outside-core} and the inside-power core \eqref{eq:inside-core},
\begin{equation}
\begin{aligned}
Q_D(F)&=A\!\left(I_1+\frac{3}{J}+J-7\right)+B(I_1^4-216J+135)+C\!\left[\sqrt{I_2}+\frac{1}{\sqrt{3}}\left(\frac{3}{J}+J-7\right)\right]+D\phi(J),\\
Q_\delta(F)&=A[I_1+h(J)]+B[(I_1+h(J)+3)^4-81]+C\!\left[\sqrt{I_2}+\frac{h(J)}{\sqrt{3}}\right],
\end{aligned}
\label{eq:fem-carroll-cores}
\end{equation}
with $h(J)=\frac{3}{J}+J-7+\delta\,\phi(J)$ and the added volumetric term $\psi(J;\kappa_{\mathrm{add}})=\frac{\kappa_{\mathrm{add}}}{2a}[e^{a(\log J)^2}-1]$ of Section~\ref{additional-volumetric-contribution}, the direct exponential hyper-Hooke energy and the derivative-weighted hyper-Hooke energy in \eqref{eq:outside-volume-full-energies} read
\begin{equation}
W^{\mathrm{compr}}_{k,D}(F)=\frac{e^{k\,Q_D(F)}-1}{k}+\psi(J;\kappa_{\mathrm{add}}),\qquad
W^{\mathrm{compr}}_{\eta,\delta}(F)=\int_0^{r(F)}e^{\eta t}\!\left[A+4B(t+3)^3+\frac{C}{\sqrt{3}}\right]\mathrm dt+\psi(J;\kappa_{\mathrm{add}}),
\label{eq:fem-hyper-hooke-energies}
\end{equation}
where $r(F)\ge0$ is the unique root of $(A+\tfrac{C}{\sqrt{3}})r+B[(r+3)^4-81]=Q_\delta(F)$. The untransformed compressible Carroll energy (outside volume) is $Q_D(F)+\psi(J;\kappa_{\mathrm{add}})$. We also include four classical compressible models for comparison. The coupled three-term compressible Ogden energy, widely regarded as a standard reference in systematic comparisons of rubber-like hyperelastic models \citep{MarckmannVerron2006}, combines the incompressible principal-stretch terms of \citet{Ogden1972} with a Ciarlet-Geymonat volumetric term,
\begin{equation}
W_{\mathrm{Og}}(F)=\sum_{p=1}^{3}\frac{\mu_p}{\alpha_p}\bigl(\lambda_1^{\alpha_p}+\lambda_2^{\alpha_p}+\lambda_3^{\alpha_p}-3\bigr)-\beta\log J+\frac{\lambda_{\mathrm L,0}}{4}\bigl(J^2-1-2\log J\bigr),
\label{eq:fem-ogden}
\end{equation}
where $\sum_{p=1}^{3}\mu_p\alpha_p=2\mu_0$ with $\mu_p\alpha_p>0$ fixes the shear modulus and $\beta=\sum_{p=1}^{3}\mu_p$ ensures a stress-free reference state. To test whether a multiplicative volumetric-isochoric split alters the compressible response \citep[cf.][for neo-Hookean models]{KorobeynikovLarichkinNeff2026}, we also evaluate the volumetric-isochoric three-term compressible Ogden energy with the same distortional constants $(\mu_p,\alpha_p)$ and the exponential volumetric potential at $a=1/6$,
\begin{equation}
W_{\mathrm{Og}}^{\mathrm{vol\text{-}iso}}(F)=\sum_{p=1}^{3}\frac{\mu_p}{\alpha_p}\bigl(\bar{\lambda}_1^{\alpha_p}+\bar{\lambda}_2^{\alpha_p}+\bar{\lambda}_3^{\alpha_p}-3\bigr)+\frac{\kappa_0}{2a}\bigl(e^{a(\log J)^2}-1\bigr),\qquad \bar{\lambda}_i=J^{-1/3}\lambda_i,\quad a=\frac{1}{6}.
\label{eq:fem-ogden-vol-iso}
\end{equation}
The Ciarlet-Geymonat compressible Mooney-Rivlin energy \citep{CiarletGeymonat1982} reads
\begin{equation}
W_{\mathrm{MR}}(F)=C_{10}(I_1-3)+C_{01}(I_2-3)-(2C_{10}+4C_{01})\log J+\frac{c}{4}\bigl(J^2-1-2\log J\bigr),
\label{eq:fem-mooney-rivlin}
\end{equation}
with $C_{10},C_{01}\ge0$, $2(C_{10}+C_{01})=\mu_0$ and $c=\lambda_{\mathrm L,0}-4C_{01}$. The two-term full-norm exponentiated Hencky energy \citep{NeffGhibaLankeit2015ExpHencky} depends on the logarithmic strain $X=\log V$, where $V=\sqrt{FF^{\mathsf T}}$,
\begin{equation}
W_{\mathrm{eH}}(F)=\frac{\mu_0}{k_{\mathrm H}}\bigl(e^{k_{\mathrm H}\|\log V\|^2}-1\bigr)+\frac{\lambda_{\mathrm L,0}}{2\widehat{k}_{\mathrm H}}\bigl(e^{\widehat{k}_{\mathrm H}(\log J)^2}-1\bigr).
\label{eq:fem-exp-hencky}
\end{equation}
Its shape exponents $(k_{\mathrm H},\widehat{k}_{\mathrm H})=(1/2,1/4)$ are fixed inside the global TSTS-M$^{++}$ sufficient region ($k_{\mathrm H}>3/8,\,\widehat{k}_{\mathrm H}\ge1/8$ or $k_{\mathrm H}\ge3/8,\,\widehat{k}_{\mathrm H}>1/8$, \citealp[Cor.~4.4]{NeffGhibaLankeit2015ExpHencky}; \citealp{Neff2025Hypoelasticity}) without fitting to tensile data. Fitting $(k_{\mathrm H},\widehat{k}_{\mathrm H})$ does not remove the multi-mode mismatch on silicone rubber: at near-incompressible $\kappa_0=1695\ \mathrm{MPa}$, $(\log J)^2\ll 1$ renders $\widehat{k}_{\mathrm H}$ negligible in tension and compression, while a single scalar exponent $k_{\mathrm H}$ couples $\|\log V\|^2$ across all modes. On the 20-point blind set at fixed $\mu_0=0.312\ \mathrm{MPa}$, optimizing $k_{\mathrm H}$ gives $k_{\mathrm H}=0.576$, barely shifting calibration error ($24.6\%\to 24.2\%$) while worsening 94-point prediction ($60.2\%\to 78.0\%$); even fitting $(k_{\mathrm H},\mu_0)$ across all 114 points hits the TSTS-M$^{++}$ boundary $k_{\mathrm H}=3/8$ with $22.7\%$ error ($16.6\%$ unconstrained at $k_{\mathrm H}=0.101$, compared with $3.50\%$ for derivative-weighted hyper-Hooke). Table~\ref{tab:fem-models} summarizes the stored-energy forms, fitted parameter counts and global stability properties. Table~\ref{tab:fem-params} lists all calibrated constants used in both examples.

The models also differ in incompressible reduced plane-stress convexity and radial Treloar-Kearsley (TK) stability (Section~\ref{square-membrane-under-equibiaxial-dead-loading}). Whenever $2A>C$, all three Carroll-based energies keep $W_{\mathrm{red}}(\lambda_1,\lambda_2):=W(\lambda_1,\lambda_2,(\lambda_1\lambda_2)^{-1})$ globally strictly convex on $(0,\infty)^2$ and structurally exclude radial TK instability across every calibration used here ($2A-C\in[0.122,0.262]\ \mathrm{MPa}$). By contrast, the three-term compressible Ogden family does not prevent such loss of stability: while the \citet{Meunier2008} 98-point and Treloar calibrations remain globally convex in $W_{\mathrm{red}}$, the 20-point blind silicone-rubber fit loses convexity of $W_{\mathrm{red}}$ under asymmetric stretch and the 114-point bounded fit ($|\alpha_p|\le 12$) triggers radial TK instability at $\lambda_{\mathrm{TK}}=2.20$.

\begin{table}[htbp]
\centering
\caption{Seven compressible isotropic strain energies compared in the three-dimensional finite element examples at common reference moduli $(\mu_0,\kappa_0)$, with $\lambda_{\mathrm L,0}=\kappa_0-\tfrac{2}{3}\mu_0$, $\bar{\lambda}_i=J^{-1/3}\lambda_i$, and with $Q_D(F)$, $Q_\delta(F)$ and $r(F)$ defined above. Symbols: $\checkmark$ holds globally on $\mathrm{GL}^+(3)$, $\times$ known counterexample.}
\label{tab:fem-models}
\footnotesize
\setlength{\tabcolsep}{3.1pt}
\renewcommand{\arraystretch}{1.22}
\begin{tabular}{@{}P{3.85cm}P{6.90cm}ccccc@{}}
\toprule
{\bfseries compressible strain energy} & {\bfseries stored-energy form $W(F)$} & {\bfseries param.$^{\mathrm a}$} & {\bfseries poly.} & {\bfseries 3D LH} & {\bfseries Hill} & {\bfseries TSTS-M$^{++}$} \\
\midrule
direct exponential hyper-Hooke &
$\frac{1}{k}\bigl(e^{k\,Q_D(F)}-1\bigr)+\frac{\kappa_{\mathrm{add}}}{2a}\bigl(e^{a(\log J)^2}-1\bigr)$ &
3 (2) & $\checkmark$ & $\checkmark$ & $\checkmark$ & $\checkmark$ \\[4pt]
derivative-weighted hyper-Hooke &
$\int_0^{r(F)}e^{\eta t}\bigl[A+4B(t+3)^3+\tfrac{C}{\sqrt{3}}\bigr]\,\mathrm dt$\newline\hspace*{1em}$+\,\frac{\kappa_{\mathrm{add}}}{2a}\bigl(e^{a(\log J)^2}-1\bigr)$ &
3 (2) & $\checkmark$ & $\checkmark$ & $\checkmark$ & $\checkmark$ \\[4pt]
untransformed compressible Carroll (outside volume) &
$Q_D(F)+\frac{\kappa_{\mathrm{add}}}{2a}\bigl(e^{a(\log J)^2}-1\bigr)$ &
3 (2) & $\checkmark$ & $\checkmark$ & $\checkmark$ & $\times$ \\[4pt]
coupled three-term compressible Ogden &
$\sum_{p=1}^3\frac{\mu_p}{\alpha_p}(\lambda_1^{\alpha_p}+\lambda_2^{\alpha_p}+\lambda_3^{\alpha_p}-3)-\beta\log J$\newline\hspace*{1em}$+\,\frac{\lambda_{\mathrm L,0}}{4}(J^2-1-2\log J)$ &
6 (5) & $\times^{\mathrm b}$ & $\times^{\mathrm b}$ & $\checkmark$ & $\times$ \\[4pt]
volumetric-isochoric three-term compressible Ogden &
$\sum_{p=1}^3\frac{\mu_p}{\alpha_p}(\bar{\lambda}_1^{\alpha_p}+\bar{\lambda}_2^{\alpha_p}+\bar{\lambda}_3^{\alpha_p}-3)$\newline\hspace*{1em}$+\,\frac{\kappa_0}{2a}\bigl(e^{a(\log J)^2}-1\bigr)$ &
6 (5) & $\times^{\mathrm c}$ & $\times^{\mathrm c}$ & $\checkmark$ & $\times$ \\[4pt]
Ciarlet-Geymonat compressible Mooney-Rivlin &
$C_{10}(I_1-3)+C_{01}(I_2-3)-(2C_{10}+4C_{01})\log J$\newline\hspace*{1em}$+\,\frac{c}{4}(J^2-1-2\log J)$ &
2 (1) & $\checkmark$ & $\checkmark$ & $\checkmark$ & $\times$ \\[4pt]
two-term full-norm exponentiated Hencky &
$\frac{\mu_0}{k_{\mathrm H}}(e^{k_{\mathrm H}\|\log V\|^2}-1)+\frac{\lambda_{\mathrm L,0}}{2\widehat{k}_{\mathrm H}}(e^{\widehat{k}_{\mathrm H}(\log J)^2}-1)$ &
0$^{\mathrm d}$ & $\times$ & $\times^{\mathrm e}$ & $\checkmark$ & $\checkmark$ \\
\bottomrule
\end{tabular}

\vspace{2pt}
\begin{minipage}{\linewidth}
\scriptsize
$^{\mathrm a}$ Number of fitted distortional parameters (in parentheses: independent distortional degrees of freedom after fixing $\mu_0$). Bulk parameters are fixed by $\kappa_0$.
$^{\mathrm b}$ Fitted negative-exponent terms violate global polyconvexity and strict three-dimensional Legendre-Hadamard (LH) ellipticity.
$^{\mathrm c}$ For the 20-point silicone-rubber fit, 80-digit acoustic checks confirm loss of three-dimensional LH-ellipticity (hence polyconvexity); for Treloar ($\alpha_3=-2.45$) and \citet{Meunier2008} ($\alpha_1=1.40$), individual isochoric terms violate termwise polyconvexity sufficiency, and all parameter sets admit negative global TSTS-M$^{++}$ witnesses.
$^{\mathrm d}$ Fixed shape exponents $(k_{\mathrm H},\widehat{k}_{\mathrm H})=(1/2,1/4)$ lie inside the global TSTS-M$^{++}$ sufficient region ($k_{\mathrm H}>3/8,\,\widehat{k}_{\mathrm H}\ge 1/8$ or $k_{\mathrm H}\ge 3/8,\,\widehat{k}_{\mathrm H}>1/8$, \citealp[Cor.~4.4]{NeffGhibaLankeit2015ExpHencky}) without tensile fitting.
$^{\mathrm e}$ Loses three-dimensional LH-ellipticity under extreme Treloar isochoric pure shear near $\lambda_{\max}\approx 22$ ($22.6$ high-bulk, $21.9$ low-bulk).
\end{minipage}
\end{table}

\begin{table}[htbp]
\centering
\caption{Calibrated material parameters for both finite element examples. All three Carroll-based energies use $\kappa_{\mathrm{add}}=\kappa_0/2$ and $a=1/6$, with $(D,k)$ and $(\delta,\eta)$ determined by \eqref{eq:direct-calibration}--\eqref{eq:weighted-calibration} and the sufficient bounds \eqref{eq:direct-bound} and \eqref{eq:weighted-bound}. Coupled and volumetric-isochoric three-term compressible Ogden share the same distortional constants $(\mu_p,\alpha_p)$, with the volumetric-isochoric form using $a=1/6$ and $\kappa_0$. Displayed values are rounded to three significant figures (exact structural constants kept exact), while all computations use unrounded parameters.}
\label{tab:fem-params}
\footnotesize
\setlength{\tabcolsep}{3.5pt}
\renewcommand{\arraystretch}{1.18}
\begin{tabular}{@{}P{4.15cm}P{11.75cm}@{}}
\toprule
{\bfseries model family} & {\bfseries calibrated constants and bulk-tier parameters} \\
\midrule
\multicolumn{2}{@{}l@{}}{\itshape Example 1: silicone rubber Rhodia RTV 141 ($\mu_0=0.312\ \mathrm{MPa}$, $\kappa_0=1695\ \mathrm{MPa}$)} \\
\addlinespace[2pt]
Carroll-based (three models) &
$(A,B,C)=(0.115,\,9.06\times10^{-5},\,0.108)\ \mathrm{MPa}$; direct exponential and untransformed $D=423\ \mathrm{MPa}$, direct exponential $k=2.95\times10^{-4}\ \mathrm{MPa}^{-1}$; derivative-weighted $\delta=2260$, $\eta=5.52\times10^{-5}$ \\
three-term compressible Ogden (both forms) &
$\mu=(1.18\times10^{-6},\,0.0451,\,-2.23)\ \mathrm{MPa}$, $\alpha=(16.0,\,3.95,\,-0.200)$, coupled $\beta=-2.19\ \mathrm{MPa}$ \\
Ciarlet-Geymonat Mooney-Rivlin &
$C_{10}=0.156\ \mathrm{MPa}$, $C_{01}=0$ \\
two-term exponentiated Hencky &
$k_{\mathrm H}=1/2$, $\widehat{k}_{\mathrm H}=1/4$ (inside global TSTS-M$^{++}$ sufficient region) \\
\midrule
\multicolumn{2}{@{}l@{}}{\itshape Example 2: Treloar vulcanized rubber ($\mu_0=0.355\ \mathrm{MPa}$; high-bulk $\kappa_0=1695\ \mathrm{MPa}$, low-bulk $\kappa_0=50\mu_0=17.7\ \mathrm{MPa}$)} \\
\addlinespace[2pt]
Carroll-based (three models) &
$(A,B,C)=(0.15,\,3.1\times10^{-7},\,0.095)\ \mathrm{MPa}$; high-bulk as in Table~\ref{report-table-2-start} ($D=423\ \mathrm{MPa}$, $k=2.95\times10^{-4}\ \mathrm{MPa}^{-1}$, $\delta=2070$, $\eta=6.05\times10^{-5}$); low-bulk $D=3.89\ \mathrm{MPa}$, $k=2.91\times10^{-2}\ \mathrm{MPa}^{-1}$, $\delta=19.0$, $\eta=5.96\times10^{-3}$ \\
three-term compressible Ogden (both forms) &
$\mu=(1.63\times10^{-6},\,0.371,\,-2.77\times10^{-3})\ \mathrm{MPa}$, $\alpha=(8.23,\,1.90,\,-2.45)$, coupled $\beta=0.368\ \mathrm{MPa}$ \\
Ciarlet-Geymonat Mooney-Rivlin &
$C_{10}=0.171\ \mathrm{MPa}$, $C_{01}=6.57\times10^{-3}\ \mathrm{MPa}$ \\
two-term exponentiated Hencky &
$k_{\mathrm H}=1/2$, $\widehat{k}_{\mathrm H}=1/4$ (inside global TSTS-M$^{++}$ sufficient region) \\
\bottomrule
\end{tabular}
\end{table}

All simulations use the measured three-dimensional geometry of the perforated rubber plate studied by \citet{Meunier2008} with uniform thickness $t_0=1.75\ \mathrm{mm}$ ($z\in[-0.875,+0.875]\ \mathrm{mm}$), height $H=82.5\ \mathrm{mm}$ and five circular holes of diameter $20.0\ \mathrm{mm}$ ($R=10.0\ \mathrm{mm}$). To enable independent reproduction, we record the exact reference coordinates explicitly. In Example~1, matching the actual $180^\circ$-rotated mounting orientation of the deformed photograph and finite element mesh in \citet[Figures~12(a) and~13]{Meunier2008} relative to their printed Figure~3(f) coordinate table, the four outer corners are $C=(0.0,0.0)$, $D=(62.0,0.0)$, $O=(61.5,82.5)$ and $B=(0.0,82.5)\ \mathrm{mm}$, and the five hole centers are $\mathrm C_1=(14.30,58.22)$, $\mathrm C_2=(47.44,59.35)$, $\mathrm C_3=(31.41,40.80)$, $\mathrm C_4=(14.21,23.04)$ and $\mathrm C_5=(47.27,21.22)\ \mathrm{mm}$. A through-thickness razor cut of width $w_{\mathrm{cut}}=0.4\ \mathrm{mm}$ centered along the segment joining $\mathrm C_1$ and $\mathrm C_3$ (uncut ligament $4.42\ \mathrm{mm}$) reproduces the sharp slit opening observed experimentally; the resulting fine quadratic tetrahedral mesh M2 contains $19{,}974$ ten-node elements ($35{,}750$ displacement nodes, $118{,}704$ mixed degrees of freedom, $14$ vertices along each slit wall, analytical solid volume $6{,}163.17\ \mathrm{mm}^3$, mesh volume relative error $7.0\times10^{-8}$) extruded across two quadratic element layers ($5$ $P_2$ nodal $z$-planes). In Example~2, the extreme-stretch constitutive comparison uses the unrotated Figure~3(f) table orientation with corners $(0.0,0.0)$, $(61.5,0.0)$, $(62.0,82.5)$, $(0.0,82.5)\ \mathrm{mm}$, hole centers $(14.73,61.28)$, $(47.79,59.46)$, $(30.59,41.70)$, $(14.56,23.15)$, $(47.70,24.28)\ \mathrm{mm}$ and a $1.5\ \mathrm{mm}$-wide straight slot between $\mathrm C_1$ and $\mathrm C_3$ \citep{Wang2026PINN}, discretized on coarse mesh M1 ($4{,}878$ elements, $35{,}979$ degrees of freedom, $1$ quadratic layer / $3$ $P_2$ nodal planes) and fine mesh M2 ($19{,}044$ elements, $113{,}139$ degrees of freedom, $2$ quadratic layers / $5$ $P_2$ nodal planes). We discretize the solid with curved quadratic tetrahedra in a locking-free three-field mixed formulation ($P_2$ displacement $u$, continuous $P_1$ volume ratio $\theta$ and pressure $p$, 14-point degree-4 quadrature). Every converged load step satisfies three-field equilibrium and preserves positive orientation ($\det F>0$) across every curved element. All finite element simulations are implemented in FEniCSx (DOLFINx 0.10) with PETSc and executed on a workstation equipped with an Apple M4 Pro processor (12 CPU cores, 24 GB unified memory).

Guided by the corotational stability postulate \eqref{eq:csp} and its Zaremba-Jaumann rate form \eqref{eq:cauchy-csp} \citep{Neff2025Hypoelasticity,Neff2025PositiveRates,Neff2026RateFormEquilibrium}, we track both material-point and structural stability at each equilibrium state. At every quadrature point, we evaluate the physical TSTS-M$^{++}$ margin $\min\mathrm{TSTS}$ (MPa), which stays positive if and only if the symmetrized Zaremba-Jaumann tangent modulus $\mathbb H^{\mathrm{ZJ}}$ associated with $\mathrm D_{\mathbf B}\sigma(\mathbf B).[\mathbf B\mathbf D+\mathbf D\mathbf B]$ in \eqref{eq:cauchy-csp} is positive definite, that is, pointwise TSTS-M$^{++}$ holds. Integrating $\mathbb H^{\mathrm{ZJ}}$ over the current configuration $\Omega_t$ defines the assembled symmetric material tangent matrix $K_{\mathrm{mat}}^{\mathrm{ZJ}}$ on the free displacement degrees of freedom,
\begin{equation}
\langle K_{\mathrm{mat}}^{\mathrm{ZJ}}\Delta u,\delta u\rangle=\int_{\Omega_t}\langle\mathbb H^{\mathrm{ZJ}}.\operatorname{sym}(\nabla_x\Delta u),\operatorname{sym}(\nabla_x\delta u)\rangle\,\mathrm dx.
\label{eq:fem-kmat-zj}
\end{equation}
Whenever TSTS-M$^{++}$ holds at every quadrature point, $K_{\mathrm{mat}}^{\mathrm{ZJ}}$ is automatically strictly positive definite ($n_{\mathrm{neg}}(K_{\mathrm{mat}}^{\mathrm{ZJ}})=0$). Once local negative-margin regions develop and grow, $K_{\mathrm{mat}}^{\mathrm{ZJ}}$ can lose positive definiteness ($n_{\mathrm{neg}}(K_{\mathrm{mat}}^{\mathrm{ZJ}})>0$). Adding the spatial geometric stiffness yields the pure-displacement rate-form tangent $K_{\mathrm{full}}^{(u)}=K_{\mathrm{mat}}^{\mathrm{ZJ}}+K_{\mathrm{geom}}^{\mathrm{ZJ}}$ (distinct from the three-field mixed Newton tangent used to solve equilibrium). To gauge how strongly geometric stiffness competes with the material tangent, we compute the negative eigenvalue counts $n_{\mathrm{neg}}(K_{\mathrm{mat}}^{\mathrm{ZJ}})$ and $n_{\mathrm{neg}}(K_{\mathrm{full}}^{(u)})$ together with the generalized rate-form spectral radius
\begin{equation}
\rho_{\mathrm{rate}}=\rho\bigl((K_{\mathrm{mat}}^{\mathrm{ZJ}})^{-1}K_{\mathrm{geom}}^{\mathrm{ZJ}}\bigr)=\rho\bigl((K_{\mathrm{mat}}^{\mathrm{ZJ}})^{-1}(K_{\mathrm{full}}^{(u)}-K_{\mathrm{mat}}^{\mathrm{ZJ}})\bigr).
\label{eq:fem-rho-rate}
\end{equation}
Under large tension and shear, geometric stiffness commonly makes $K_{\mathrm{full}}^{(u)}$ indefinite, whereas $K_{\mathrm{mat}}^{\mathrm{ZJ}}$ isolates constitutive monotonicity and drives rapid growth in $\rho_{\mathrm{rate}}$ once it loses positive definiteness.

\subsection{Calibration on silicone rubber and full-field planar DIC validation}\label{calibration-on-silicone-rubber-and-full-field-3d-dic-validation}

The first example tests blind prediction against the experiments of \citet{Meunier2008} on unfilled silicone rubber (Rhodia RTV 141), an experimental dataset that is also used to validate recent physics-informed neural network hyperelastic models \citep{Wang2026PINN}. As \citet{Meunier2008} report explicitly, this unfilled silicone rubber exhibits no Mullins effect, no detectable hysteresis and no irreversible deformation over the tested range, making it a nearly ideal purely elastic test material. Each adjustable energy shares $\mu_0=0.312\ \mathrm{MPa}$ and $\kappa_0=1695\ \mathrm{MPa}$, and is calibrated using only 20 low-to-moderate stretch points: 14 uniaxial tension points up to $\lambda=2.09$ and 6 equibiaxial bulge points up to $\lambda_{\mathrm{split}}=1.53$. The remaining 94 points are used for blind prediction across high-stretch equibiaxial bulge ($\lambda>1.53$), plane-strain tension, axial and transverse plane-strain compression, and uniaxial compression down to $\lambda=0.40$. Accuracy on both subsets is measured by the combined nominal-stress relative $L^2$-error (normalized root-mean-square error, $L^2$-NRMSE, distinct from the per-mode Cauchy metric \eqref{eq:response-error}), with calibrated constants listed in Table~\ref{tab:fem-params}. Without refitting, all seven energies are solved in three dimensions on mesh M2. The bottom grip is clamped, the top grip is pulled vertically by $U_y$ until the axial force reaches $F_y=20\ \mathrm{N}$ (measured $U_y=57.3\ \mathrm{mm}$, deformed height $139.8\ \mathrm{mm}$), and all remaining surfaces are traction-free. We compare the simulations directly against the planar (single-camera) DIC measurements of \citet{Meunier2008} using the root-mean-square error (RMSE) and mean absolute error (MAE).

\begin{table}[htbp]
\centering
\caption{Silicone rubber validation (Rhodia RTV 141, $\mu_0=0.312\ \mathrm{MPa}$, $\kappa_0=1695\ \mathrm{MPa}$, mesh M2): fitted distortional parameters (independent count in parentheses, with $0$ for fixed exponents, Table~\ref{tab:fem-models}), combined nominal-stress relative $L^2$-error ($L^2$-NRMSE) on the 20 calibration and 94 prediction points, load-displacement response at $20\ \mathrm{N}$ (measured $U_y=57.3\ \mathrm{mm}$), planar DIC principal-stretch root-mean-square error (RMSE) and mean absolute error (MAE) along the 29-point path $\mathrm A\to\mathrm B$ ($\mathrm C_1\to\mathrm C_2$), 61-point normalized deformed outer outline RMSE and rate-form spectral radius $\rho_{\mathrm{rate}}$. Both three-term compressible Ogden forms use 5 independent distortional parameters and lose global polyconvexity, three-dimensional LH-ellipticity and TSTS-M$^{++}$ (Table~\ref{tab:fem-models}), whereas both hyper-Hooke energies use only 2 independent parameters and preserve all global stability properties. All seven models keep $\min\mathrm{TSTS}>0$ and $n_{\mathrm{neg}}(K_{\mathrm{mat}}^{\mathrm{ZJ}})=0$ at $20\ \mathrm{N}$ on the matched Figure~12(a)/13 fine mesh M2 ($118{,}704$ DOFs), while the $0.4\ \mathrm{mm}$ slit admits one mild load-induced out-of-plane thin-plate wrinkling mode in $K_{\mathrm{full}}^{(u)}$ ($n_{\mathrm{neg}}=1$).}
\label{tab:fem-rtv141}
\footnotesize
\setlength{\tabcolsep}{1.75pt}
\renewcommand{\arraystretch}{1.14}
\begin{tabular}{@{}P{5.05cm}crrrrrrr@{}}
\toprule
{\bfseries compressible strain energy} & {\bfseries param.} & {\bfseries calib.} & {\bfseries pred.} & {\bfseries $U_y(20\ \mathrm N)$} & {\bfseries $F_y(57.3)$} & {\bfseries DIC RMSE} & {\bfseries outline} & {\bfseries $\rho_{\mathrm{rate}}$} \\
 & {\bfseries (indep.)} & {\bfseries $L^2$-error} & {\bfseries $L^2$-error} & {\bfseries (mm)} & {\bfseries (N)} & {\bfseries (MAE)} & {\bfseries RMSE} & {\bfseries (20 N)} \\
\midrule
direct exponential hyper-Hooke & 3 (2) & 2.87\% & 9.96\% & 61.1 (+6.6\%) & 18.6 ($-7.0\%$) & 0.0935 (0.0762) & 0.0182 & 742 \\
derivative-weighted hyper-Hooke & 3 (2) & 2.87\% & 9.96\% & 61.1 (+6.6\%) & 18.6 ($-7.0\%$) & 0.0935 (0.0763) & 0.0182 & 727 \\
untransformed Carroll (outside volume) & 3 (2) & 2.87\% & 9.95\% & 61.1 (+6.6\%) & 18.6 ($-7.0\%$) & 0.0935 (0.0763) & 0.0182 & 742 \\
coupled three-term compressible Ogden & 6 (5) & 1.95\% & 7.73\% & 60.5 (+5.6\%) & 18.7 ($-6.7\%$) & 0.0598 (0.0440) & 0.0167 & 698 \\
volumetric-isochoric three-term Ogden & 6 (5) & 1.95\% & 7.73\% & 60.5 (+5.6\%) & 18.7 ($-6.7\%$) & 0.0598 (0.0440) & 0.0167 & 698 \\
Ciarlet-Geymonat Mooney-Rivlin & 2 (1) & 11.2\% & 20.3\% & 69.6 (+21.5\%) & 17.1 ($-14.7\%$) & 0.543 (0.372) & 0.0411 & 1196 \\
two-term full-norm exponentiated Hencky & 0 & 24.6\% & 60.2\% & 80.4 (+40.2\%) & 14.9 ($-25.4\%$) & 0.615 (0.472) & 0.0686 & 1420 \\
\bottomrule
\end{tabular}
\end{table}

\begin{figure}[p]
\centering
\includegraphics[width=0.88\linewidth]{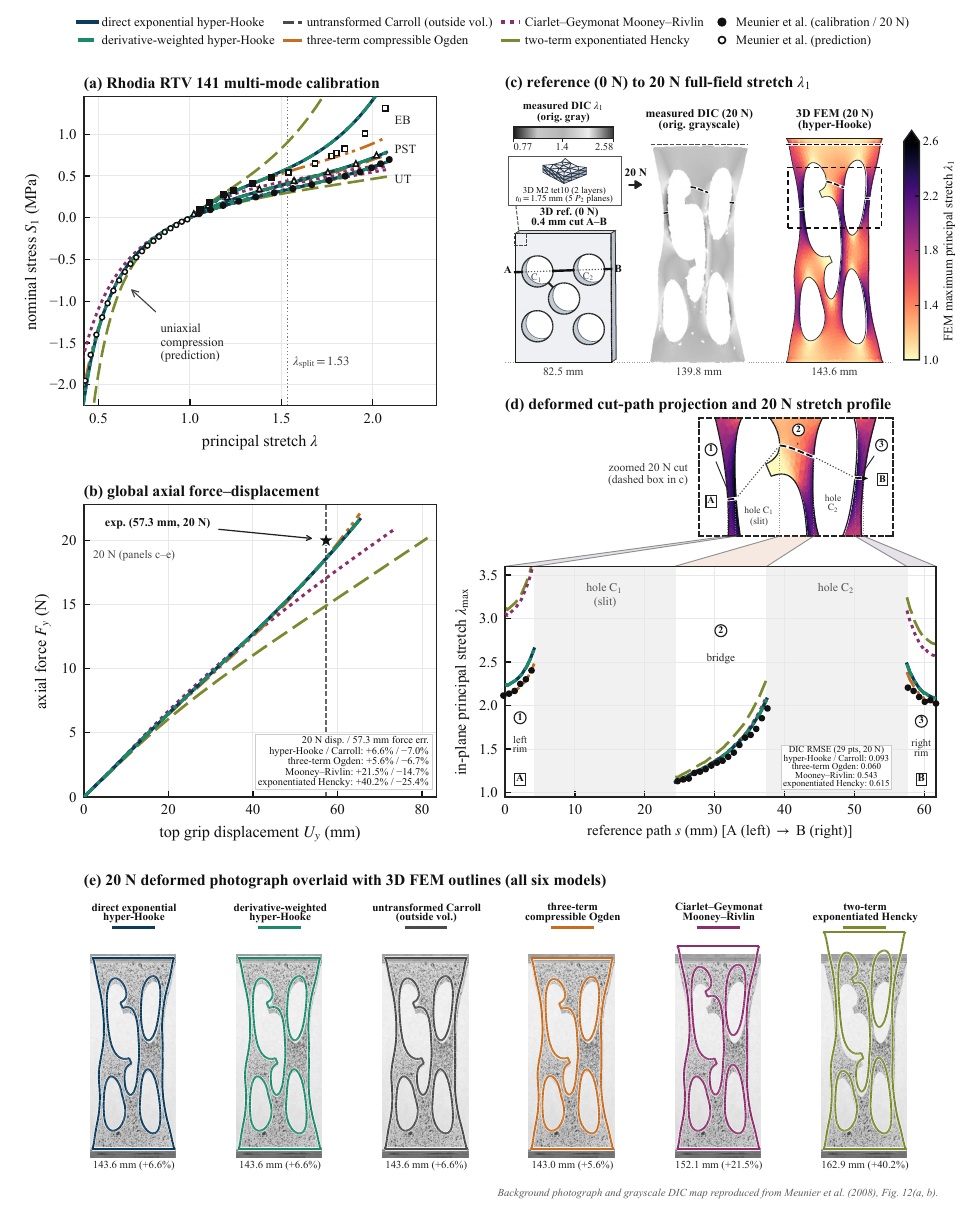}
\caption{Calibration on Rhodia RTV 141 silicone rubber and three-dimensional finite element comparison with planar DIC on the matched Figure~12(a)/13 geometry ($0.4\ \mathrm{mm}$ razor cut) on fine mesh M2 ($19{,}974$ elements, $118{,}704$ DOFs) at $20\ \mathrm{N}$ \citep{Meunier2008}. (a) Nominal stress $S_1(\lambda)$ across four homogeneous modes ($\mu_0=0.312\ \mathrm{MPa}$, $\kappa_0=1695\ \mathrm{MPa}$): 20 filled calibration points up to $\lambda_{\mathrm{split}}=1.53$ and 94 open prediction points in equibiaxial bulge (EB), plane-strain tension (PST) and uniaxial compression. (b) Axial force-displacement curves $F_y(U_y)$ against the measured anchor $(57.3\ \mathrm{mm},20\ \mathrm{N})$, with the dashed $20\ \mathrm{N}$ line linking to (c)--(e). (c) Three states aligned at the bottom grip ($y=0$) on a common physical scale: undeformed three-dimensional solid plate ($0\ \mathrm{N}$, $62.0\times82.5\times1.75\ \mathrm{mm}$, $0.4\ \mathrm{mm}$ cut $\mathrm C_1$--$\mathrm C_3$, cut line $\mathrm A$--$\mathrm B$ across slit hole $\mathrm C_1$ and hole $\mathrm C_2$, with an oblique corner inset of the real fine mesh M2 showing its two quadratic tetrahedral layers and five $P_2$ nodal planes across $t_0=1.75\ \mathrm{mm}$), grayscale planar DIC field $\lambda_1$ adapted from \citet[Figure~12(b)]{Meunier2008} (bar $0.77$--$2.58$, height $139.8\ \mathrm{mm}$, with cut line) and direct exponential hyper-Hooke 3D FEM ($1.0$--$2.6$, height $143.6\ \mathrm{mm}$, dashed zoom box). (d) Enlarged $20\ \mathrm{N}$ cut zone projected onto the left-to-right reference path $s\in[0,61.7]\ \mathrm{mm}$ ($\mathrm A\to\text{rim }1\to\mathrm C_1\to\text{bridge }2\to\mathrm C_2\to\text{rim }3\to\mathrm B$) against the 29-point DIC profile of \citet{Meunier2008}. (e) Deformed photograph at $20\ \mathrm{N}$ \citep[Figure~12(a)]{Meunier2008} overlaid with outer, hole and slit boundaries from all six 3D FEM models (complete error metrics in Table~\ref{tab:fem-rtv141}).}
\label{fig:fem-rtv141}
\end{figure}

Both hyper-Hooke energies match the silicone rubber experiments closely with only 2 independent distortional parameters (3 fitted constants before fixing $\mu_0$), while keeping every global stability property intact. At $\kappa_0=1695\ \mathrm{MPa}$, the outer transformation parameters $k$ and $\eta$ are small (Table~\ref{tab:fem-params}). Across the tested stretch range $\lambda_1\le3.0$, direct exponential hyper-Hooke and derivative-weighted hyper-Hooke therefore stay within $0.1\%$ of untransformed compressible Carroll. Both models predict the $20\ \mathrm{N}$ grip displacement within $+6.6\%$ and match the 29-point $\mathrm A\to\mathrm B$ planar DIC stretch profile with RMSE $0.0935$ (Table~\ref{tab:fem-rtv141}, Figure~\ref{fig:fem-rtv141}(a)--(e)). Both the full-field map in Figure~\ref{fig:fem-rtv141}(c) and the six photograph overlays in Figure~\ref{fig:fem-rtv141}(e) agree closely with experiment on outer-edge necking, hole ovalization, slit opening and peak rim stretches. This accuracy approaches three-term compressible Ogden (6 fitted parameters, 5 independent) while halving the distortional parameter count and preserving global polyconvexity, three-dimensional LH-ellipticity and TSTS-M$^{++}$.

By contrast, lower-order and uncalibrated energies show large structural errors on the same specimen (Table~\ref{tab:fem-rtv141}, Figure~\ref{fig:fem-rtv141}(b), (d) and~(e)). Ciarlet-Geymonat Mooney-Rivlin misses the moderate-strain upturn of silicone rubber, overestimating the $20\ \mathrm{N}$ displacement by $+21.5\%$ and raising the DIC RMSE by $5.8\times$ to $0.543$. Two-term full-norm exponentiated Hencky deviates furthest: its fixed exponents over-stiffen equibiaxial tension while under-stiffening uniaxial tension (Figure~\ref{fig:fem-rtv141}(a)). As a result, it overshoots the $20\ \mathrm{N}$ extension by $+40.2\%$, well past the photographed top grip, and gives a $6.6\times$ larger DIC RMSE ($0.615$).

\begin{figure}[htbp]
\centering
\includegraphics[width=0.98\linewidth]{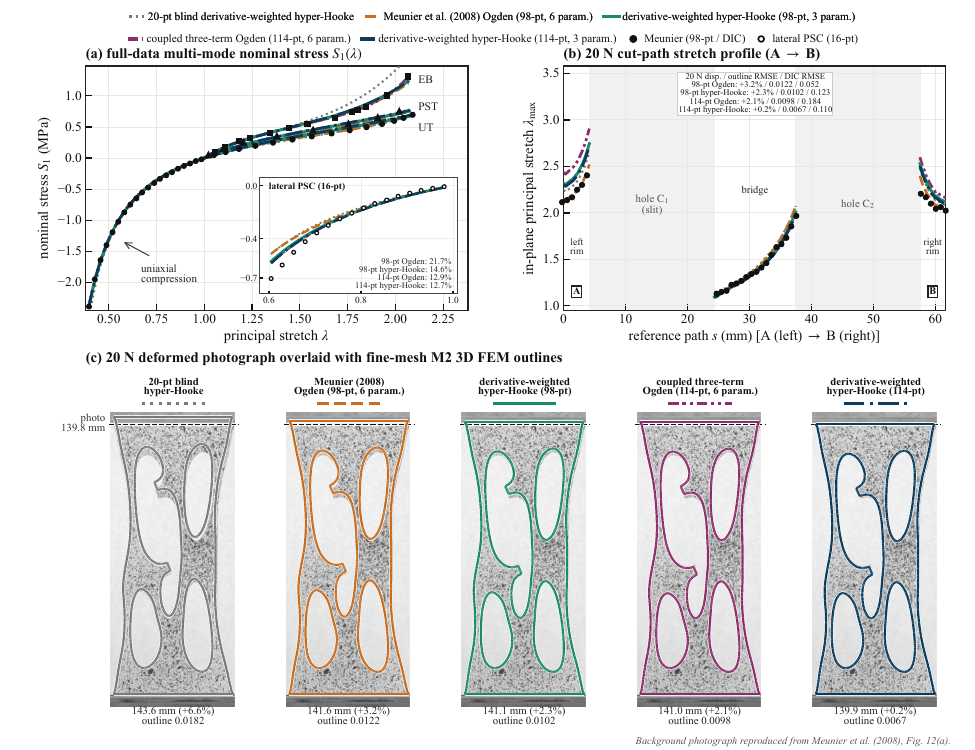}
\caption{Full-data Rhodia RTV 141 silicone rubber calibration and $20\ \mathrm{N}$ photograph matching on the matched Figure~12(a)/13 geometry ($0.4\ \mathrm{mm}$ razor cut, fine mesh M2, $19{,}974$ elements, $118{,}704$ DOFs, $\kappa_0=1695\ \mathrm{MPa}$), comparing the 20-point blind derivative-weighted hyper-Hooke baseline, the published 98-point six-parameter Ogden fit of \citet[Table~2]{Meunier2008}, the 98-point three-parameter derivative-weighted hyper-Hooke fit, the six-parameter coupled three-term Ogden fit on all 114 points ($|\alpha_p|\le 12$), and the 114-point three-parameter derivative-weighted hyper-Hooke fit. (a) Multi-mode nominal stress $S_1(\lambda)$ across uniaxial tension (UT), equibiaxial bulge (EB), plane-strain tension (PST) and uniaxial compression, with inset showing the 16 unfitted lateral plane-strain compression (PSC) points. (b) In-plane principal stretch along the left-to-right cut path $\mathrm A\to\mathrm B$ ($s\in[0,61.7]\ \mathrm{mm}$) against the 29-point planar DIC measurements of \citet{Meunier2008}. (c) Deformed photograph at $20\ \mathrm{N}$ \citep[Figure~12(a)]{Meunier2008} overlaid at common physical scale with fine-mesh M2 outlines, with the dashed horizontal line marking the measured deformed grip height ($139.8\ \mathrm{mm}$).}
\label{fig:fem-rtv141-fullfit}
\end{figure}

\paragraph{Full-data calibration and photograph comparison}
The $+6.6\%$ top-grip overshoot of the hyper-Hooke models in Figure~\ref{fig:fem-rtv141}(e) stems from restricting calibration to 20 low-stretch points. The closer fit reported by \citet[Table~2]{Meunier2008} calibrates their three-term Ogden energy across all five homogeneous test modes (98 points: uniaxial tension, equibiaxial bulge, uniaxial compression, plane-strain tension and axial plane-strain compression, leaving the 16 lateral plane-strain compression points outside the fit). Their published parameters are $\mu=(0.460,\,2.70\times10^{-4},\,-7.40\times10^{-3})\ \mathrm{MPa}$ and $\alpha=(1.40,\,10.0,\,-3.30)$, where the printed $\mu_1=-0.0074$ entry in Table~2 of \citet{Meunier2008} denotes the third coefficient paired with $\alpha_3=-3.30$ ($\beta=0.453\ \mathrm{MPa}$, $\mu_0=0.336\ \mathrm{MPa}$). Paired with the Ciarlet-Geymonat volumetric term at $\kappa_0=1695\ \mathrm{MPa}$, we compare this six-parameter Ogden energy on the fine mesh M2 against derivative-weighted hyper-Hooke with three free distortional parameters, using $\kappa_{\mathrm{add}}=\kappa_0/2$ and $a=1/6$. On the same 98-point five-mode set, the calibrated hyper-Hooke constants are $(A,B,C)=(0.146,\,5.04\times10^{-5},\,0.0560)\ \mathrm{MPa}$, giving $\mu_0=0.336\ \mathrm{MPa}$, $\delta=2300$ and $\eta=5.43\times10^{-5}$. On all 114 points including lateral plane-strain compression, the calibrated constants are $(A,B,C)=(0.152,\,5.09\times10^{-5},\,0.0419)\ \mathrm{MPa}$, giving $\mu_0=0.339\ \mathrm{MPa}$, $\delta=2330$ and $\eta=5.36\times10^{-5}$. Notably, comparing the three-parameter derivative-weighted hyper-Hooke calibrations from 20 to 98 to 114 points shows systematic convergence: expanding from 20 low-stretch points ($(A,B,C)=(0.115,\,9.06\times10^{-5},\,0.108)\ \mathrm{MPa}$, $\mu_0=0.312\ \mathrm{MPa}$) to 98 five-mode points shifts weight from $C$ and $B$ into $A$ ($\mu_0=0.336\ \mathrm{MPa}$), reducing the $20\ \mathrm{N}$ displacement error from $+6.6\%$ to $+2.29\%$ and outer outline RMSE from $0.0182$ to $0.0102$, after which expanding from 98 to 114 points keeps $(A,B,C)$ stable while tightening the $20\ \mathrm{N}$ displacement match to $+0.24\%$ and outer outline RMSE to $0.00671$ (Table~\ref{tab:fem-rtv141-fullfit}, Figure~\ref{fig:fem-rtv141-fullfit}). Direct exponential hyper-Hooke on the same 98-point core ($D=423\ \mathrm{MPa}$, $k=2.95\times10^{-4}\ \mathrm{MPa}^{-1}$) differs by less than $10^{-3}\ \mathrm{mm}$ in $20\ \mathrm{N}$ displacement and $0.008\%$ in nominal stress.

\begin{table}[htbp]
\centering
\caption{Full-data silicone rubber comparison on fine mesh M2 ($\kappa_0=1695\ \mathrm{MPa}$, measured $U_y=57.3\ \mathrm{mm}$ and deformed height $139.8\ \mathrm{mm}$ at $20\ \mathrm{N}$): fitted distortional parameters (independent count in parentheses, equal to the full count when $\mu_0$ is left free in full-data fits), resulting $\mu_0$, combined nominal-stress relative $L^2$-errors ($L^2$-NRMSE) on the 98 five-mode points, 16 unfitted lateral plane-strain compression (lat.~PSC) points and all 114 points, $20\ \mathrm{N}$ load-displacement response, 29-point planar DIC RMSE (MAE) and 61-point normalized outer outline RMSE. All seven runs maintain $\min\mathrm{TSTS}>0$, zero three-dimensional LH-negative quadrature points and $n_{\mathrm{neg}}(K_{\mathrm{mat}}^{\mathrm{ZJ}})=0$ at $20\ \mathrm{N}$ ($\rho_{\mathrm{rate}}=693$--$767$, with $n_{\mathrm{neg}}(K_{\mathrm{full}}^{(u)})=1$ from a mild out-of-plane thin-plate wrinkling mode at the $0.4\ \mathrm{mm}$ slit).}
\label{tab:fem-rtv141-fullfit}
\footnotesize
\setlength{\tabcolsep}{1.55pt}
\renewcommand{\arraystretch}{1.14}
\begin{tabular}{@{}P{4.45cm}crrrrrrrr@{}}
\toprule
{\bfseries model and calibration set} & {\bfseries param.} & {\bfseries $\mu_0$} & {\bfseries 5-mode} & {\bfseries lat.~PSC} & {\bfseries all} & {\bfseries $U_y(20\ \mathrm N)$} & {\bfseries $F_y(57.3)$} & {\bfseries DIC RMSE} & {\bfseries outline} \\
 & {\bfseries (indep.)} & {\bfseries (MPa)} & {\bfseries (98)} & {\bfseries (16)} & {\bfseries (114)} & {\bfseries (mm)} & {\bfseries (N)} & {\bfseries (MAE)} & {\bfseries RMSE} \\
\midrule
derivative-weighted hyper-Hooke (20-pt blind) & 3 (2) & 0.312 & 9.07\% & 22.4\% & 9.71\% & 61.1 (+6.6\%) & 18.6 ($-7.0\%$) & 0.0935 (0.0763) & 0.0182 \\
coupled three-term Ogden (20-pt blind) & 6 (5) & 0.312 & 6.33\% & 24.8\% & 7.53\% & 60.5 (+5.6\%) & 18.7 ($-6.7\%$) & 0.0598 (0.0440) & 0.0167 \\
\citet{Meunier2008} coupled Ogden (98-pt) & 6 (6) & 0.336 & 3.10\% & 21.7\% & 4.79\% & 59.1 (+3.21\%) & 19.3 ($-3.71\%$) & 0.0521 (0.0370) & 0.0122 \\
\citet{Meunier2008} volumetric-isochoric Ogden (98-pt) & 6 (6) & 0.336 & 3.10\% & 21.7\% & 4.79\% & 59.1 (+3.22\%) & 19.3 ($-3.73\%$) & 0.0523 (0.0371) & 0.0122 \\
derivative-weighted hyper-Hooke (98-pt) & 3 (3) & 0.336 & 2.67\% & 14.6\% & 3.62\% & 58.6 (+2.29\%) & 19.5 ($-2.33\%$) & 0.123 (0.0862) & 0.0102 \\
coupled three-term Ogden (114-pt) & 6 (6) & 0.339 & 2.47\% & 12.9\% & 3.27\% & 58.5 (+2.13\%) & 19.6 ($-2.01\%$) & 0.184 (0.122) & 0.00977 \\
derivative-weighted hyper-Hooke (114-pt) & 3 (3) & 0.339 & 2.80\% & 12.7\% & 3.50\% & 57.4 (+0.24\%) & 20.0 ($-0.25\%$) & 0.110 (0.0761) & 0.00671 \\
\bottomrule
\end{tabular}
\end{table}

Full-data calibration brings both models close to the deformed photograph (Table~\ref{tab:fem-rtv141-fullfit}, Figure~\ref{fig:fem-rtv141-fullfit}). On the 98-point five-mode dataset, the published Ogden fit raises $\mu_0$ from $0.312$ to $0.336\ \mathrm{MPa}$, reducing the $20\ \mathrm{N}$ displacement error from $+5.6\%$ to $+3.21\%$ and the outer outline RMSE to $0.0122$. On the same 98-point dataset with half as many distortional parameters, derivative-weighted hyper-Hooke achieves a lower five-mode $L^2$-error ($2.67\%$ against $3.10\%$) and tighter blind prediction on the 16 unfitted lateral plane-strain compression points ($14.6\%$ against $21.7\%$). In the three-dimensional specimen simulation on the matched Figure~12(a)/13 geometry with the $0.4\ \mathrm{mm}$ razor cut, it reduces the $20\ \mathrm{N}$ displacement error to $+2.29\%$ (deformed height $141.1\ \mathrm{mm}$), matches the $57.3\ \mathrm{mm}$ axial force within $-2.33\%$ and lowers the outer outline RMSE to $0.0102$. Fitting all 114 points lowers the overall nominal-stress error to $3.50\%$ and matches the photographed specimen most closely across every hole, outer edge and both razor-cut cusps (deformed height $139.9\ \mathrm{mm}$, $+0.24\%$ displacement error, $F_y(57.3\ \mathrm{mm})=19.95\ \mathrm{N}$ or $-0.25\%$, outer outline RMSE $0.00671$; Figure~\ref{fig:fem-rtv141-fullfit}(c)). The six-parameter Ogden fit retains a lower local 29-point cut-line DIC RMSE ($0.0521$ against $0.123$ for 98-point and $0.110$ for 114-point hyper-Hooke), reflecting its tighter uniaxial-tension fit. Refitting the six-parameter three-term compressible Ogden model directly to all 114 silicone-rubber points under physical exponent bounds ($|\alpha_p|\le 12$, $\mu=(0.111,\,3.91,\,-3.37\times10^{-5})\ \mathrm{MPa}$, $\alpha=(3.10,\,0.0854,\,-7.05)$, $\mu_0=0.339\ \mathrm{MPa}$) lowers the all-114 $L^2$-error only marginally ($3.27\%$ versus $3.50\%$ for three-parameter derivative-weighted hyper-Hooke) while still trailing hyper-Hooke on the 16 lateral plane-strain compression points ($12.88\%$ versus $12.68\%$). On the fine mesh M2 at $20\ \mathrm{N}$, three-parameter 114-point derivative-weighted hyper-Hooke outperforms six-parameter 114-point coupled Ogden across every three-dimensional structural metric in Table~\ref{tab:fem-rtv141-fullfit} and Figure~\ref{fig:fem-rtv141-fullfit} (with volumetric-isochoric 114-point Ogden agreeing within $0.02\%$ on grip displacement and axial force). Moreover, this 114-point Ogden fit introduces radial TK instability at $\lambda_{\mathrm{TK}}=2.20$, non-convexity of $W_{\mathrm{red}}$, equibiaxial three-dimensional LH-ellipticity loss at $\lambda=4.007$, and failure of global TSTS-M$^{++}$; enforcing polyconvex exponents ($\alpha_p\ge 1$) removes the negative-exponent ellipticity loss but more than doubles the all-114 $L^2$-error to $7.52\%$ while still violating TSTS-M$^{++}$. At $20\ \mathrm{N}$ in the near-incompressible tier, coupled and volumetric-isochoric three-term compressible Ogden are virtually indistinguishable (Tables~\ref{tab:fem-rtv141} and~\ref{tab:fem-rtv141-fullfit}); increasing $\kappa_0$ tenfold to $16{,}950\ \mathrm{MPa}$ shifts the $20\ \mathrm{N}$ displacement by only $-0.011\ \mathrm{mm}$ ($-0.018\%$), the outer outline RMSE by $-2.6\times10^{-5}$ and the DIC RMSE by $-1.4\times10^{-4}$, and a controlled two-dimensional incompressible plane-stress versus three-dimensional solid check on the same mesh shifts the $20\ \mathrm{N}$ displacement by only $0.15\ \mathrm{mm}$. The remaining $\sim 3.7\%$ global load offset of the published Ogden model on the matched geometry lies within the two-significant-digit rounding of Table~2 in \citet{Meunier2008} (where a $0.04$ rounding increment in $\alpha_1=1.4$ shifts the $20\ \mathrm{N}$ force by $3$--$4\%$) and the reported specimen thickness and hole-radius tolerances. Its negative-exponent term ($\alpha_3=-3.30$, $\mu_3=-7.40\times10^{-3}\ \mathrm{MPa}$), however, violates global polyconvexity and strict three-dimensional LH-ellipticity (admitting a negative rank-one second derivative under severe biaxial compression), whereas both full-data hyper-Hooke energies preserve global polyconvexity, three-dimensional LH-ellipticity, Hill monotonicity and TSTS-M$^{++}$ with three distortional parameters. Because all tested models maintain strictly positive material tangents at $20\ \mathrm{N}$ ($n_{\mathrm{neg}}(K_{\mathrm{mat}}^{\mathrm{ZJ}})=0$, while the sharper $0.4\ \mathrm{mm}$ cut in the $1.75\ \mathrm{mm}$ thin sheet admits a single mild load-induced out-of-plane geometric wrinkling mode in $K_{\mathrm{full}}^{(u)}$ with $\lambda_{\min}\approx -2.0\times10^{-5}$ and $97\%$ $u_z$ bending near the upper rim of hole $\mathrm C_4$), separating their global constitutive stability requires pushing the same plate into extreme multiaxial tension and shear.

\subsection{Extreme biaxial stretch and shear across two bulk-modulus tiers}\label{extreme-biaxial-stretch-and-shear-across-two-bulk-modulus-tiers}

The second example uses the Treloar vulcanized-rubber calibration of Section~\ref{responses-under-multiple-loading-conditions-with-fixed-material-parameters} \citep{Treloar1944,Carroll2011} with $\mu_0=0.355\ \mathrm{MPa}$ at two bulk-modulus levels: the near-incompressible Copeland tier ($\kappa_0=1695\ \mathrm{MPa}$, \citealp{Copeland1948}, matching Table~\ref{report-table-2-start}) and a moderately compressible tier ($\kappa_0=50\mu_0=17.7\ \mathrm{MPa}$). All parameters are listed in Table~\ref{report-table-2-start} and Table~\ref{tab:fem-params}. On the three Treloar tensile modes at $\kappa_0=1695\ \mathrm{MPa}$, the three Carroll-based energies achieve $2.06\%$ Cauchy $L^2$-NRMSE, both three-term compressible Ogden forms achieve $2.21\%$ and Ciarlet-Geymonat Mooney-Rivlin reaches $29.2\%$. Two-term full-norm exponentiated Hencky retains its uncalibrated exponents and incurs severe Treloar misfit. On all four outer boundary faces of the plate, we prescribe combined biaxial tension and in-plane simple shear,
\begin{equation}
u_x=(\Lambda-1)X+\gamma Y,\qquad u_y=(\Lambda-1)Y,\qquad \gamma=0.5(\Lambda-1),
\label{eq:fem-biaxial-shear-bc}
\end{equation}
up to target remote stretch $\Lambda=8.0$ ($\gamma=3.5$). Mid-plane symmetry $u_z(X,Y,0)=0$ is enforced exactly, while the front/back surfaces and all hole and slit walls stay traction-free so the plate can thin in three dimensions. Whenever a quadrature point first violates TSTS-M$^{++}$, adaptive bisection determines the onset stretch $\Lambda_{\mathrm{TSTS}}$ to tolerance $\Delta\Lambda\le10^{-3}$. At every load milestone and final state, we also check the definiteness of the assembled material tangent $K_{\mathrm{mat}}^{\mathrm{ZJ}}$.

\begin{figure}[htbp]
\centering
\includegraphics[width=\linewidth]{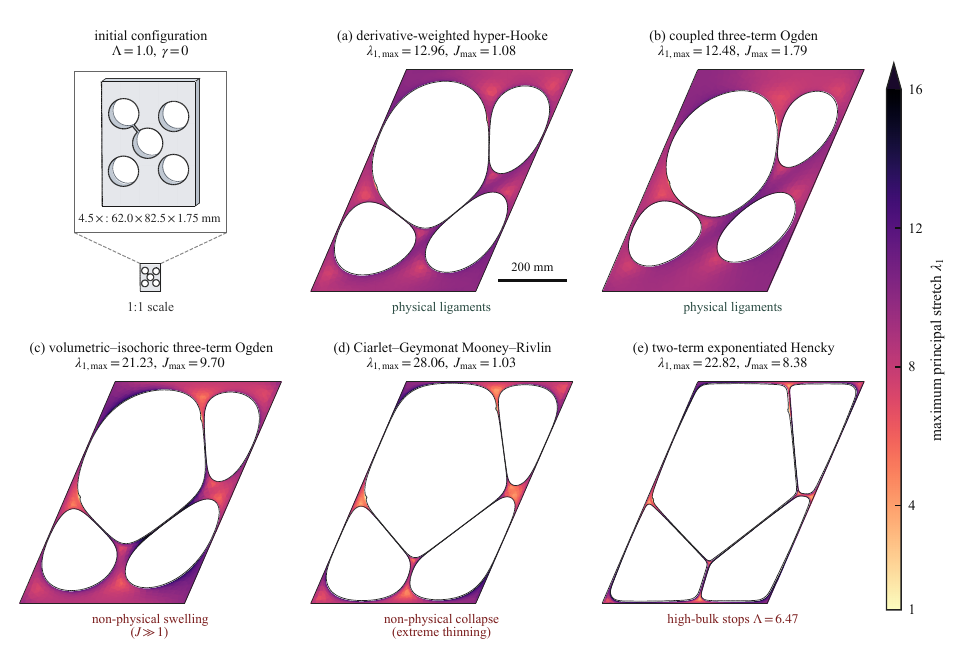}
\caption{Initial configuration ($\Lambda=1.0$, $\gamma=0$) and deformed top-surface maximum principal stretch $\lambda_1$ at extreme biaxial tension and shear ($\Lambda=8.0$, $\gamma=3.5$) on fine mesh M2 in the moderately compressible tier ($\kappa_0=50\mu_0=17.7\ \mathrm{MPa}$). All six panels share a common 1:1 physical scale (scale bar $200\ \mathrm{mm}$) and unified stretch range $\lambda_1\in[1,16]$ with over-range clipping; the top-left panel displays the undeformed plate ($62.0\times82.5\ \mathrm{mm}$) on the shared baseline together with a $4.5\times$ magnified three-dimensional extruded solid view ($62.0\times82.5\times1.75\ \mathrm{mm}$), while panel headers report three-dimensional quadrature-point peaks $\lambda_{1,\max}$ and $J_{\max}$ (full values in Table~\ref{tab:fem-stretch8}). (a) Derivative-weighted hyper-Hooke and (b) coupled three-term compressible Ogden preserve smooth, finite-thickness curved ligaments around all five holes and the slit (physical ligaments). (c) Volumetric-isochoric three-term compressible Ogden avoids large-stretch stiffening through severe non-physical volumetric swelling ($J_{\max}=9.70$, mean $2.40$), causing pronounced ligament necking ($\lambda_{1,\max}=21.23$). (d) Ciarlet-Geymonat Mooney-Rivlin lacks large-stretch stiffening and collapses the interior web into severely thinned, nearly one-dimensional straight ligaments. (e) Two-term full-norm exponentiated Hencky suffers severe ligament thinning and swelling ($J_{\max}=8.38$) at $\kappa_0=17.7\ \mathrm{MPa}$ and stops early at $\Lambda=6.47$ in the near-incompressible tier when the zero-barrier Newton solver fails.}
\label{fig:fem-deformation}
\end{figure}

\begin{table}[htbp]
\centering
\caption{Extreme biaxial stretch-shear test (Treloar parameters, $\mu_0=0.355\ \mathrm{MPa}$, fine mesh M2, 113,139 DOFs): final remote stretch $\Lambda_{\mathrm{end}}$, peak local stretch $\lambda_{1,\max}$, peak quadrature-point volume ratio $J_{\max}$, onset stretch $\Lambda_{\mathrm{TSTS}}$ where a quadrature point first violates TSTS-M$^{++}$ (bisected to $\Delta\Lambda\le10^{-3}$, coinciding pointwise with loss of Zaremba-Jaumann modulus positivity), final minimum physical margin $\min\mathrm{TSTS}$ (MPa), final negative eigenvalue count $n_{\mathrm{neg}}$ of $K_{\mathrm{mat}}^{\mathrm{ZJ}}$, spectral radius $\rho_{\mathrm{rate}}$, cumulative Newton iterations / backtracks and cumulative wall-clock time (summed over completed segments before checkpoint resume, nearest second).}
\label{tab:fem-stretch8}
\vspace{2pt}
\footnotesize
\setlength{\tabcolsep}{1.65pt}
\renewcommand{\arraystretch}{1.13}
\begin{tabular}{@{}P{1.90cm}P{4.45cm}r@{\hspace{5pt}}rrrrrrrr@{}}
\toprule
{\bfseries tier} & {\bfseries compressible strain energy} & {\bfseries $\Lambda_{\mathrm{end}}$} & {\bfseries $\lambda_{1,\max}$} & {\bfseries $J_{\max}$} & {\bfseries $\Lambda_{\mathrm{TSTS}}$} & {\bfseries $\min\mathrm{TSTS}$} & {\bfseries $n_{\mathrm{neg}}$} & {\bfseries $\rho_{\mathrm{rate}}$} & {\bfseries it / bt} & {\bfseries wall (s)} \\
\midrule
high & direct exponential hyper-Hooke & 8.00 & 13.3 & 1.002 & none & $+0.414$ & 0 & 38.3 & 428 / 255 & 2437 \\
($\kappa_0=1695$ & derivative-weighted hyper-Hooke & 8.00 & 13.4 & 1.001 & none & $+0.421$ & 0 & 17.4 & 514 / 254 & 2497 \\
\quad MPa) & untransformed Carroll (outside volume) & 8.00 & 13.4 & 1.002 & none & $+0.414$ & 0 & 39.2 & 683 / 630 & 2873 \\
 & coupled three-term Ogden & 8.00 & 12.7 & 1.039 & none & $+0.179$ & 0 & 18.7 & 581 / 450 & 4753 \\
 & volumetric-isochoric three-term Ogden & 8.00 & 13.4 & 1.323 & none & $+0.177$ & 0 & 21.6 & 1176 / 1207 & 4967 \\
 & Ciarlet-Geymonat Mooney-Rivlin & 8.00 & 28.1 & 1.000 & none & $+0.268$ & 0 & 12.7 & 422 / 123 & 1359 \\
 & two-term exponentiated Hencky & 6.47\rlap{$^{\mathrm a}$} & 15.8 & 1.139 & none & $+0.679$ & 0 & 30.8 & 469 / 120 & 1935 \\
\midrule
low & direct exponential hyper-Hooke & 6.84\rlap{$^{\mathrm b}$} & 10.7 & 1.374 & none & $+0.434$ & 0 & 65.9 & 1176 / 2270 & 4700 \\
($\kappa_0=17.7$ & derivative-weighted hyper-Hooke & 8.00 & 13.0 & 1.076 & none & $+0.434$ & 0 & 70.1 & 828 / 603 & 2949 \\
\quad MPa) & untransformed Carroll (outside volume) & 7.95\rlap{$^{\mathrm b}$} & 13.3 & 1.164 & 6.42 & $-151$ & 99 & 2280 & 1609 / 2540 & 5558 \\
 & coupled three-term Ogden & 8.00 & 12.5 & 1.792 & 6.74 & $-80.0$ & 23 & 886 & 1212 / 976 & 5208 \\
 & volumetric-isochoric three-term Ogden & 8.00 & 21.2 & 9.699 & none & $+0.020$ & 0 & 306 & 313 / 77 & 1289 \\
 & Ciarlet-Geymonat Mooney-Rivlin & 8.00 & 28.1 & 1.026 & 6.03 & $-45.6$ & 2 & 195 & 322 / 81 & 1107 \\
 & two-term exponentiated Hencky & 8.00 & 22.8 & 8.383 & none & $+0.674$ & 0 & 250 & 132 / 19 & 619 \\
\bottomrule
\end{tabular}

\vspace{2pt}
\begin{minipage}{\linewidth}
\scriptsize
$^{\mathrm a}$ The zero-barrier Newton solver fails to converge at $\Lambda=6.47$ as severely thinned ligaments approach element inversion (minimum Jacobian determinant ratio $6.84\times10^{-5}$, with no contact model active).
$^{\mathrm b}$ Adaptive line search exhausts its step size: direct exponential hyper-Hooke maintains $n_{\mathrm{neg}}(K_{\mathrm{mat}}^{\mathrm{ZJ}})=0$ throughout, whereas untransformed compressible Carroll fails after developing $99$ negative eigenvalues in $K_{\mathrm{mat}}^{\mathrm{ZJ}}$.
\end{minipage}
\end{table}

Large-stretch stiffening and volumetric-isochoric coupling together separate smooth curved ligaments from extreme necking and non-physical swelling at $\Lambda=8.0$ (Figure~\ref{fig:fem-deformation}, Table~\ref{tab:fem-stretch8}). The four non-swelling stiffening energies that reach $\Lambda=8.0$ keep local peak stretches within $\lambda_{1,\max}\in[12.5,13.4]$ across both bulk tiers, preserving smooth finite-thickness ligaments around all five holes and the slit (Figure~\ref{fig:fem-deformation}(a)--(b)). Low-bulk direct exponential hyper-Hooke stops earlier at $\Lambda=6.84$ ($\lambda_{1,\max}=10.7$). Refining from M1 to M2 shifts $\lambda_{1,\max}$ at $\Lambda=8.0$ by less than $0.1\%$. By contrast, volumetric-isochoric three-term compressible Ogden escapes large-stretch stiffening through severe non-physical volumetric swelling: in the low-bulk tier it expands to $J_{\max}=9.70$ (specimen mean $J=2.40$), causing pronounced ligament necking ($\lambda_{1,\max}=21.2$, Figure~\ref{fig:fem-deformation}(c)), and even in the near-incompressible tier ($\kappa_0=1695\ \mathrm{MPa}$) it still swells locally to $J_{\max}=1.323$ (mean $1.054$) compared with $J_{\max}=1.001$ for derivative-weighted hyper-Hooke. Ciarlet-Geymonat Mooney-Rivlin lacks large-stretch stiffening and collapses the perforated web into severely thinned, nearly one-dimensional straight ligaments ($\lambda_{1,\max}=28.1$ in both tiers, $J_{\max}=1.026$, Figure~\ref{fig:fem-deformation}(d)). Two-term full-norm exponentiated Hencky also suffers severe ligament thinning and non-physical swelling ($\lambda_{1,\max}=22.8$, $J_{\max}=8.38$ in the low-bulk tier, Figure~\ref{fig:fem-deformation}(e)). In the near-incompressible tier, its zero-barrier Newton solver fails at $\Lambda=6.47$ ($5.50$ on M1) as thinned ligaments approach element inversion.

\begin{figure}[htbp]
\centering
\includegraphics[width=0.94\linewidth]{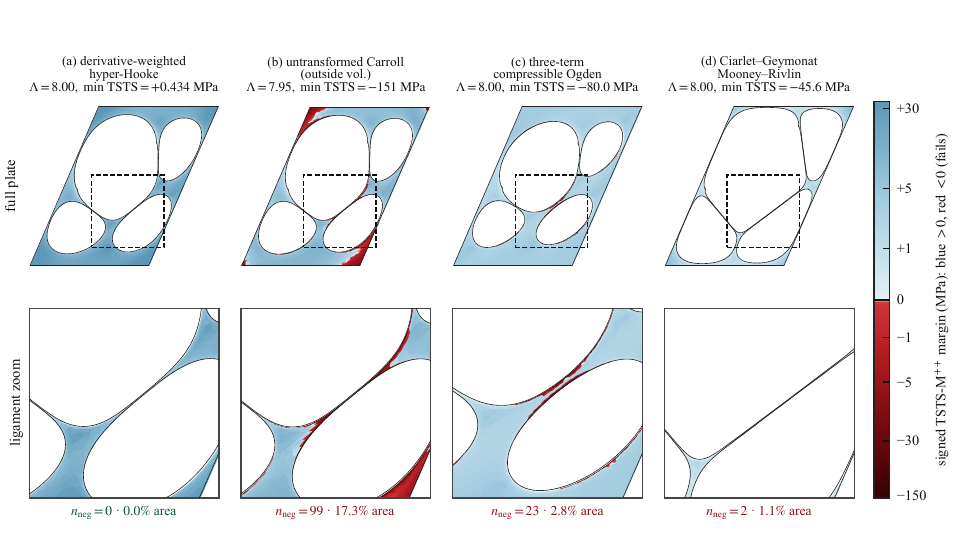}
\caption{Signed TSTS-M$^{++}$ margin (MPa) on the deformed top surface (top row) and inside the dashed ligament zoom window (bottom row) at the final low-bulk state ($\kappa_0=17.7\ \mathrm{MPa}$, mesh M2). Blue indicates positive margin where TSTS-M$^{++}$ holds, and red marks negative margin where TSTS-M$^{++}$ fails. (a) Derivative-weighted hyper-Hooke shows no red regions at $\Lambda=8.00$ ($n_{\mathrm{neg}}(K_{\mathrm{mat}}^{\mathrm{ZJ}})=0$), whereas (b) untransformed compressible Carroll, (c) coupled three-term compressible Ogden and (d) Ciarlet-Geymonat Mooney-Rivlin develop red instability zones along the stretched ligaments (extrema and area fractions on panels and in Table~\ref{tab:fem-stretch8}).}
\label{fig:fem-tsts}
\end{figure}

In the moderately compressible tier ($\kappa_0=50\mu_0=17.7\ \mathrm{MPa}$), hydrostatic tension combines with large shear and separates models that satisfy TSTS-M$^{++}$ from those that do not (Figure~\ref{fig:fem-tsts} and Figure~\ref{fig:fem-solver} in \ref{appendix-f-fem-solver-continuation}). In the near-incompressible tier ($\kappa_0=1695\ \mathrm{MPa}$), near-isochoric deformation keeps $\min\mathrm{TSTS}>0$ and $n_{\mathrm{neg}}(K_{\mathrm{mat}}^{\mathrm{ZJ}})=0$ for all seven models. At $\kappa_0=17.7\ \mathrm{MPa}$, the three coupled energies without global monotonicity cross zero at local quadrature points: Ciarlet-Geymonat Mooney-Rivlin at $\Lambda_{\mathrm{TSTS}}=6.03$ (M1: $6.07$), untransformed compressible Carroll at $6.42$ (M1: $6.40$) and coupled three-term compressible Ogden at $6.74$ (M1: $6.73$). As these negative zones expand along the stretched ligaments, the assembled material tangent $K_{\mathrm{mat}}^{\mathrm{ZJ}}$ loses positive definiteness (Table~\ref{tab:fem-stretch8}, Figure~\ref{fig:fem-tsts}(b)--(d)). By the final state, untransformed compressible Carroll reaches $n_{\mathrm{neg}}=99$ with $\min\mathrm{TSTS}=-151\ \mathrm{MPa}$ before line search fails at $\Lambda=7.95$; its negative region covers $17.3\%$ of the top-surface reference area and $27.0\%$ of the three-dimensional elements. Coupled three-term compressible Ogden reaches $n_{\mathrm{neg}}=23$ with $\min\mathrm{TSTS}=-80.0\ \mathrm{MPa}$, covering $2.8\%$ of the top-surface area and $7.0\%$ of the elements. Ciarlet-Geymonat Mooney-Rivlin reaches $n_{\mathrm{neg}}=2$ with $\min\mathrm{TSTS}=-45.6\ \mathrm{MPa}$, covering $1.1\%$ of the top-surface area and $2.6\%$ of the elements. The rate-form spectral radius \eqref{eq:fem-rho-rate} then increases rapidly to $2{,}280$ ($32.5\times$ derivative-weighted hyper-Hooke) for untransformed Carroll and $886$ ($12.6\times$) for coupled Ogden (Figure~\ref{fig:fem-solver}(b)). Volumetric-isochoric three-term compressible Ogden avoids a pointwise TSTS crossing along this path ($n_{\mathrm{neg}}=0$ on M1 and M2), but only by swelling to $J_{\max}=9.70$ (mean $2.40$), which drives $\min\mathrm{TSTS}$ down to $+0.0198\ \mathrm{MPa}$ and raises $\rho_{\mathrm{rate}}$ to $306$ ($4.4\times$ derivative-weighted hyper-Hooke) while still failing global TSTS-M$^{++}$ on $\mathrm{GL}^+(3)$ (Table~\ref{tab:fem-models}). Derivative-weighted hyper-Hooke keeps a $+0.434\ \mathrm{MPa}$ minimum margin, $J_{\max}=1.076$ and $n_{\mathrm{neg}}=0$ all the way to $\Lambda=8.00$, while $\rho_{\mathrm{rate}}$ peaks mildly at $79.3$ near $\Lambda=5.0$ and levels off near $70.1$. Two-term full-norm exponentiated Hencky also holds global TSTS-M$^{++}$ on this path ($+0.674\ \mathrm{MPa}$, $n_{\mathrm{neg}}=0$, $619\ \mathrm{s}$). Yet it carries higher conditioning ($\rho_{\mathrm{rate}}=250$, $3.6\times$ derivative-weighted hyper-Hooke), severe ligament thinning and swelling ($\lambda_{1,\max}=22.8$, $J_{\max}=8.38$), early high-bulk Newton failure at $\Lambda=6.47$ and $6.6\times$ larger silicone rubber DIC error.

Loss of TSTS-M$^{++}$ in Figure~\ref{fig:fem-tsts} has direct physical and numerical consequences for this boundary-value problem (Table~\ref{tab:fem-stretch8}, Figure~\ref{fig:fem-solver}). Because TSTS-M$^{++}$ is equivalent to strict positive definiteness of the symmetrized Zaremba-Jaumann rate modulus $\mathbb H^{\mathrm{ZJ}}$ (Section~\ref{exponential-and-derivative-weighted-transformations}), pointwise TSTS-M$^{++}$ failure drives the assembled structural material tangent $K_{\mathrm{mat}}^{\mathrm{ZJ}}$ indefinite, producing $23$ negative eigenvalues for coupled three-term compressible Ogden, $99$ for untransformed compressible Carroll, and $2$ for Ciarlet-Geymonat Mooney-Rivlin, even while every quadrature point remains strictly three-dimensional LH-elliptic. In the red zones of Figure~\ref{fig:fem-tsts}(b)--(d), the Zaremba-Jaumann objective Cauchy stress rate and the rate-of-deformation tensor $\mathbf D$ can satisfy $\bigl\langle\frac{\mathrm D^{\mathrm{ZJ}}}{\mathrm Dt}[\sigma],\mathbf D\bigr\rangle<0$, destroying rate-form causality on the stretched ligaments. Numerically, loss of $K_{\mathrm{mat}}^{\mathrm{ZJ}}$ definiteness inflates the rate-form spectral radius ratio $\rho_{\mathrm{rate}}$ by $12.6\times$ to $32.5\times$ relative to derivative-weighted hyper-Hooke ($886$ and $2{,}280$ against $70.1$), triggers extensive Newton line-search backtracking ($976$ and $2{,}540$ backtracks against $603$), and causes untransformed compressible Carroll to terminate prematurely at $\Lambda=7.95$ before reaching $\Lambda=8.0$. By contrast, both hyper-Hooke energies preserve a strictly positive definite $K_{\mathrm{mat}}^{\mathrm{ZJ}}$ ($n_{\mathrm{neg}}=0$) at every converged state, and derivative-weighted hyper-Hooke completes the full path cleanly in $2{,}949\ \mathrm{s}$.

\begin{figure}[htbp]
\centering
\includegraphics[width=\linewidth]{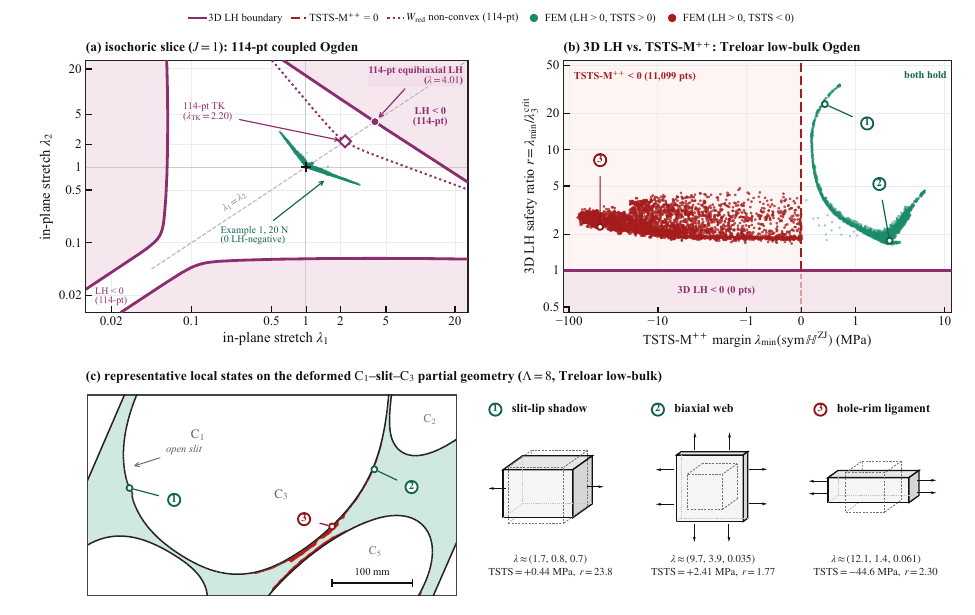}
\caption{Three-dimensional Legendre-Hadamard (LH) strong-ellipticity loss maps for the coupled three-term compressible Ogden calibrations against all fine-mesh M2 quadrature points from Examples~1 and~2. (a) Isochoric slice ($J=1$, $\lambda_3=(\lambda_1\lambda_2)^{-1}$) for the 114-point silicone-rubber calibration: the shaded region marks 3D LH failure (equibiaxial onset at $\lambda=4.007$), whereas the unshaded region is strictly 3D LH-elliptic; the dotted curve marks $W_{\mathrm{red}}$ non-convexity ($\lambda_{\mathrm{TK}}=2.20$), and all $279{,}636$ Example~1 points ($20\ \mathrm{N}$, green) lie inside this strictly elliptic region. (b) Example~2 (Treloar low-bulk, $\Lambda=8.0$, $266{,}616$ points): pointwise 3D LH safety ratio $r=\lambda_{\min}/\lambda_3^{\mathrm{crit}}$ (relative to the local 3D LH threshold) versus TSTS-M$^{++}$ margin $\lambda_{\min}(\operatorname{sym}\mathbb H^{\mathrm{ZJ}})$. All points remain 3D LH-elliptic ($r\ge 1.67>1$; zero LH-negative), whereas $11{,}099$ red points violate TSTS-M$^{++}$ (down to $-80.0\ \mathrm{MPa}$). (c) Representative local states on the deformed $\mathrm C_1$--slit--$\mathrm C_3$ partial plate geometry ($\Lambda=8.0$, Treloar low-bulk) paired with three monochrome 3D micro-elements matching badges~(1)--(3) in~(b): (1)~stress-shielded slit-lip shadow ($\lambda\approx(1.7,0.8,0.7)$, $\mathrm{TSTS}=+0.44\ \mathrm{MPa}$, $r=23.8$), (2)~biaxially stretched web ($\lambda\approx(9.7,3.9,0.035)$, $\mathrm{TSTS}=+2.41\ \mathrm{MPa}$, $r=1.77$) and (3)~stretched hole-rim ligament ($\lambda\approx(12.1,1.4,0.061)$, $\mathrm{TSTS}=-44.6\ \mathrm{MPa}$, $r=2.30$). At state~(3), a further elongation would produce a decreasing Cauchy stress, which is physically inadmissible for a perfectly elastic material. Both hyper-Hooke energies remain globally polyconvex, strictly 3D LH-elliptic and TSTS-M$^{++}$ ($\ge +0.43\ \mathrm{MPa}$ in Example~2) on $\mathrm{GL}^+(3)$. TSTS-M$^{++}$ excludes the non-physical response in~(3) alluded to before.}
\label{fig:fem-ogden-lh}
\end{figure}

Figure~\ref{fig:fem-ogden-lh} maps where the coupled three-term compressible Ogden calibrations lose three-dimensional LH strong ellipticity relative to all fine-mesh M2 quadrature points in Examples~1 and~2. Whenever an Ogden calibration contains a negative exponent ($\alpha_p<0$, $\mu_p<0$), single-axis compression $\lambda_3\to 0^+$ at fixed transverse stretches necessarily violates strong ellipticity regardless of how large the bulk modulus $\kappa_0$ is; independent high-precision checks confirm strictly negative rank-one curvatures for every coupled Ogden set tested here (under uniaxial or planar compression at $\lambda_3=0.0049$--$0.072$, under planar tension at $\lambda=13.94$ for the 20-point blind fit, and in equibiaxial tension at $\lambda=4.007$ for the 114-point fit shown in Figure~\ref{fig:fem-ogden-lh}). Because the stretched ligaments of the perforated plate are tension-dominated, all $279{,}636$ Example~1 and $266{,}616$ Example~2 quadrature points stay strictly inside the three-dimensional elliptic domain (with exact pointwise thickness safety ratio $\min r=1.67$ in Example~2) even while coupled Ogden violates TSTS-M$^{++}$ deeply in the upper-left quadrant of Figure~\ref{fig:fem-ogden-lh}(b) ($11{,}099$ red points down to $-80.0\ \mathrm{MPa}$, $\min r=1.70$; representative local states in Figure~\ref{fig:fem-ogden-lh}(c) and full-plate zones in Figure~\ref{fig:fem-tsts}(c)). Both hyper-Hooke energies avoid both failure modes, remaining globally polyconvex, strictly three-dimensional LH-elliptic, and TSTS-M$^{++}$ on all of $\mathrm{GL}^+(3)$.

Across the two bulk-modulus tiers, the two hyper-Hooke transformations show complementary solver behavior that matches the asymptotic growth analysis of Section~\ref{responses-under-multiple-loading-conditions-with-fixed-material-parameters} (Table~\ref{tab:fem-stretch8}, Figure~\ref{fig:fem-solver}(c)--(d)). In the near-incompressible tier ($\kappa_0=1695\ \mathrm{MPa}$), the outer exponent $k$ remains mild. Direct exponential hyper-Hooke is the fastest stiffening model, finishing in $2{,}437\ \mathrm{s}$ (428 iterations, 255 backtracks), $1.18\times$ faster than untransformed compressible Carroll, $1.95\times$ faster than coupled three-term compressible Ogden and $2.04\times$ faster than volumetric-isochoric three-term compressible Ogden ($4{,}967\ \mathrm{s}$, $1{,}176$ iterations, $1{,}207$ backtracks, the slowest model overall). Derivative-weighted hyper-Hooke finishes right behind ($2{,}497\ \mathrm{s}$) with the lowest spectral radius ($\rho_{\mathrm{rate}}=17.4$) among the stiffening energies. In the moderately compressible tier ($\kappa_0=17.7\ \mathrm{MPa}$), the sufficient bound \eqref{eq:direct-bound} increases $k$ by two orders of magnitude (Table~\ref{tab:fem-params}). The resulting steep residual curvature exhausts line search for direct exponential hyper-Hooke at $\Lambda=6.84$ ($4{,}700\ \mathrm{s}$), even though $n_{\mathrm{neg}}(K_{\mathrm{mat}}^{\mathrm{ZJ}})=0$ and $\min\mathrm{TSTS}=+0.434\ \mathrm{MPa}$ hold throughout. Derivative-weighted hyper-Hooke avoids this outer curvature penalty through mild scalar weighting: it reaches $\Lambda=8.0$ in $2{,}949\ \mathrm{s}$ ($603$ backtracks), reducing wall-clock time by $47.0\%$ and backtracks by $76.3\%$ relative to untransformed compressible Carroll, and reducing runtime by $43.4\%$ relative to coupled three-term compressible Ogden. Volumetric-isochoric three-term compressible Ogden finishes the low-bulk path faster ($1{,}289\ \mathrm{s}$) only because non-physical volumetric swelling ($J_{\max}=9.70$) relaxes the isochoric stiffening. Across all 14 fine-mesh final states, the three-field mixed formulation yields locally stable equilibria. By contrast, geometric stiffness makes the full rate-form displacement tangent $K_{\mathrm{full}}^{(u)}$ strongly indefinite for the four non-swelling stiffening models ($10{,}728$--$21{,}363$ negative eigenvalues), Mooney-Rivlin ($7{,}249$ high-bulk and $11{,}794$ low-bulk) and low-bulk exponentiated Hencky ($1{,}970$), while leaving $n_{\mathrm{neg}}(K_{\mathrm{full}}^{(u)})=0$ for high-bulk exponentiated Hencky and volumetric-isochoric three-term Ogden. The assembled material tangent $K_{\mathrm{mat}}^{\mathrm{ZJ}}$ separates constitutive monotonicity from this geometric indefiniteness. Among all seven models tested, derivative-weighted hyper-Hooke is the only energy that reaches $\Lambda=8.0$ in both bulk tiers while preserving near-incompressible volume ($J_{\max}=1.001$ and $1.076$), smooth curved ligaments, global polyconvexity, three-dimensional LH-ellipticity and $n_{\mathrm{neg}}(K_{\mathrm{mat}}^{\mathrm{ZJ}})=0$ throughout.

Continuing the sole globally stable model, the derivative-weighted hyper-Hooke, beyond $\Lambda=8.0$ along the same combined biaxial-shear path \eqref{eq:fem-biaxial-shear-bc} on the fine mesh M2 confirms that both bulk-modulus tiers extend well past $\Lambda=12$ without losing constitutive stability (Figure~\ref{fig:fem-continuation} in \ref{appendix-f-fem-solver-continuation}). In the moderately compressible tier ($\kappa_0=17.7\ \mathrm{MPa}$), continuation reaches $\Lambda_{\max}=14.10$ ($\gamma=6.55$, $\lambda_{1,\max}=22.04$) while keeping $\min\mathrm{TSTS}=+0.405\ \mathrm{MPa}$, $n_{\mathrm{neg}}(K_{\mathrm{mat}}^{\mathrm{ZJ}})=0$ and $\rho_{\mathrm{rate}}=68.7$. In the near-incompressible tier ($\kappa_0=1695\ \mathrm{MPa}$), it reaches $\Lambda_{\max}=25.24$ ($\gamma=12.12$, $\lambda_{1,\max}=42.13$) while keeping $\min\mathrm{TSTS}=+0.423\ \mathrm{MPa}$, $n_{\mathrm{neg}}(K_{\mathrm{mat}}^{\mathrm{ZJ}})=0$ and $\rho_{\mathrm{rate}}=12.8$, preserving smooth curved ligaments at a terminal plate height of $2082\ \mathrm{mm}$ against $1163\ \mathrm{mm}$ in the moderately compressible tier. Across both tiers, every converged step maintains $\min\mathrm{TSTS}>+0.40\ \mathrm{MPa}$ and $n_{\mathrm{neg}}(K_{\mathrm{mat}}^{\mathrm{ZJ}})=0$ (Figure~\ref{fig:fem-continuation}(c), top). Termination in both runs occurs solely because the fixed quadratic tetrahedral mesh without remeshing approaches the discrete orientation boundary $J_{\min}^{\mathrm{el}}\to 0^+$ (dropping to $0.068$ at $\Lambda_{\max}=14.10$ and $0.102$ at $\Lambda_{\max}=25.24$, Figure~\ref{fig:fem-continuation}(c), bottom), rather than from any constitutive instability.

\FloatBarrier\section{Conclusions}\label{conclusions}

Accurate fits to Treloar's data have already been obtained with
classical strain-energy functions and neural models
\citep{AnssariBenamBucchi2021,Linden2023,Holthusen2026Treloar,WollnerKlein2026Concurrent}.
A more demanding task is to obtain a meaningful physical response at
large stretches beyond that experimental range. Carroll's explicit
three-parameter energy provides a strong starting point, with its
accurate simultaneous fit of all three loading modes
\citep{Carroll2011,Steinmann2012}. We therefore adopt the novel
hyper-Hooke framework in order to obtain physically meaningful
extrapolation results. It combines two complementary requirements:
polyconvexity from the calculus of variations and global Cauchy
true-stress-true-strain monotonicity.

We constructed two such compressible hyper-Hooke models from the Carroll
energy. Both are obtained from compressible energies that preserve the
original stored energy under isochoric deformation. Under explicit
sufficient conditions, the transformed energies are polyconvex, have a
stress-free natural state, and satisfy strict LH-ellipticity, strict
Hill monotonicity and Cauchy TSTS-M\(^{++}\) on \(\mathrm{GL}^+(3)\).
Their Cauchy stress maps are globally bijective. Adding the volumetric
correction inside the fourth power supplies a logarithmic-strain
curvature contribution that grows with distortion and permits the slower
derivative-weighted transformation. Appendix D illustrates the
additional Cauchy TSTS requirement with a polyconvex two-invariant
energy based on \citet{HartmannNeff2003} and its
exponential transformation. Both have injective Cauchy stress-stretch
relations but admit negative TSTS and CSP pairings.

With Carroll's original three coefficients and a common
reference bulk modulus obtained from compression measurements, both
lifted models retain fitting errors close to the original model in the three classical
Treloar modes. At a stretch of \(\lambda=30\), the direct exponential
model predicts Cauchy stresses of approximately \(10^{32}\)-\(10^{424}\)
MPa. The derivative-weighted model adds only approximately 5.5\%-11.4\%
to the original Carroll stresses. This difference arises from the
combined choice of volumetric correction and outer function. The two
models also predict different finite-volume hydrostatic responses
despite having the same reference bulk modulus.

Both new models, like the original Carroll model, are able to fit the
four spherical-balloon datasets. The Beatty and Merritt-Weinhaus fits
retain pressure maxima and descending branches. These load limit points
under pressure control show that geometrical instability can occur
within the hyper-Hooke framework. For the parameters used in the Treloar
comparison, all three models have positive shear-stress slopes in simple
shear and positive antisymmetric tangents along the homogeneous
equibiaxial branch under equal dead loads. The latter exclude the
homogeneous antisymmetric Treloar-Kearsley bifurcation for these models
under the stated equal-load protocol.

The fits show that the global constitutive requirements of the
hyper-Hooke class are compatible with the measured loading curves. Section 6 provides a three-dimensional finite element verification on a perforated five-hole cut plate. Both hyper-Hooke energies agree closely with silicone-rubber planar DIC and deformed-photograph measurements in 20-point blind prediction and full-data calibration. Under extreme biaxial stretch-shear to \(\Lambda=8.0\) across two bulk-modulus tiers, direct exponential and derivative-weighted hyper-Hooke reduce nonlinear solver cost relative to the untransformed compressible Carroll model and both coupled and volumetric-isochoric three-term compressible Ogden models in their respective bulk-modulus tiers, while avoiding the severe non-physical volumetric swelling of volumetric-isochoric three-term compressible Ogden (\(J_{\max}=9.70\) low-bulk, \(1.32\) high-bulk). Among all seven energies tested, the derivative-weighted hyper-Hooke is the only model maintaining near-incompressible volume, smooth curved ligaments, global polyconvexity, three-dimensional LH-ellipticity and \(n_{\mathrm{neg}}(K_{\mathrm{mat}}^{\mathrm{ZJ}})=0\) throughout both tiers, and uncapped continuation further confirms that it reaches the extreme stretches \(\Lambda=14.10\) and \(25.24\) while preserving \(n_{\mathrm{neg}}(K_{\mathrm{mat}}^{\mathrm{ZJ}})=0\) throughout.

We therefore recommend the hyper-Hooke family for modelling compressible
isotropic solids whose elastic response does not exhibit material
instabilities over the deformation range of interest, and for which the absence of material instabilities is then enforced a priori throughout. These requirements
should also guide the choice of elastic energies in multiphysics
simulations, including magnetoelasticity, and in multiplicative
plasticity. A hyper-Hooke elastic component retains polyconvexity and
Cauchy-stress monotonicity throughout the elastic deformation range. Its
incremental response therefore provides a reference for assessing the
additional effects of coupling and inelastic evolution. The
large-stretch comparison also shows a need to examine stress growth
beyond the fitted range when choosing an energy within this class. Additional demanding boundary-value problems, such as the tube eversion studied by \citet{Nedjar2018Eversion} and the mode I crack-tip calculations of \citet{HanLi2025CrackTip}, remain open for future study.

Ultimately, in accordance with Occam's razor, the derivative-weighted hyper-Hooke model renders more complex, instability-prone formulations like the Ogden energy unnecessary, offering a simpler and broadly stable constitutive framework with few parameters that captures the realistic mechanical response of diverse rubber specimens up to extreme stretches with near-exact fidelity. Thus, the hyper-Hooke family provides a paradigm shift in mathematical elegance, efficiency and computational reliability for the modelling of perfectly elastic materials; as such, it may qualify as a partial answer to Truesdell's Hauptproblem for the aforementioned class of materials.

\section*{Acknowledgments}
Kai Zhang acknowledges support from the National Natural Science Foundation of China (Grant No.~12372173) and the Natural Science Foundation of Shanghai (Grant No.~23ZR1468600).

\FloatBarrier\appendix
\footnotesize
\numberwithin{equation}{section}\renewcommand{\theequation}{\Alph{section}.\arabic{equation}}

\section{Volumetric correction, weighting and
ellipticity}\label{appendix-a.-volumetric-correction-weighting-and-ellipticity}

\subsection{Volumetric correction
calculations}\label{a.1-volumetric-correction-calculations}

Under \(F=J^{1/3}\mathds{1}\), the first two terms of
\eqref{eq:completion-functions} give

\begin{equation}
A[I_1-3-2(J-1)]=A[3J^{2/3}-3-2(J-1)]<0,\qquad A>0,\quad J\ne1.
\label{eq:tangent-completion-negative}
\end{equation}

Strict concavity of \(3J^{2/3}\) places it below the reference tangent
\(3+2(J-1)\). The C term equals \((\frac C{\sqrt3})[3J^{2/3}-3-2(J-1)]\)
and is also negative for \(C>0\). This explains the nonlinear
correction. Expanding \eqref{eq:completion-functions} gives

\begin{equation}
h_i(J)=\frac{\gamma_i}{J}+[h_i'(1)+\gamma_i]J+h_i(1)-h_i'(1)-2\gamma_i,\qquad\gamma_i=3[h_i'(1)+\gamma_i].
\label{eq:completion-algebra}
\end{equation}

The coefficient relation gives \(\gamma_i=-\frac32 h_i'(1)\), hence
\(h_i(J)=-\frac{h_i'(1)}2\left(\frac{3}{J}+J\right)+h_i(1)+2h_i'(1)\).
The four completed terms of \eqref{eq:outside-core}, with $J=\lambda_1\lambda_2\lambda_3$, are

\begin{gather}
A\bigl[\lambda_1^2+\lambda_2^2+\lambda_3^2+\frac3J+J-7\bigr]\ge0,\qquad B\bigl[(\lambda_1^2+\lambda_2^2+\lambda_3^2)^4+\frac{324}J+108J-513\bigr]\ge0,\label{eq:first-invariant-nonnegative}\\
C\Bigl[\sqrt{\lambda_1^2\lambda_2^2+\lambda_2^2\lambda_3^2+\lambda_3^2\lambda_1^2}+\frac1{\sqrt3}\bigl(\frac3J+J-7\bigr)\Bigr]\ge0,\qquad (D-324B)\bigl[J+\frac1J-2\bigr]\ge0.\label{eq:second-invariant-nonnegative}
\end{gather}

For each positive coefficient, equality in the first three inequalities of \eqref{eq:first-invariant-nonnegative}--\eqref{eq:second-invariant-nonnegative} holds exactly at $\lambda_1=\lambda_2=\lambda_3=1$, as shown by \eqref{eq:invariant-lower-bounds}--\eqref{eq:fourth-power-lower-bound}. A term with zero coefficient vanishes identically. For $D>324B$, the last term vanishes exactly when $J=1$. The assumption $A>0$ therefore fixes the common zero set of the compressible energy to the rotations.

\subsection{Scalar weighting and convex
representatives}\label{a.2-scalar-weighting-and-convex-representatives}

The weighted integral in Section 3.2.1 bounds the finite-strain energy
amplification. For \(0\le t\le s\), we have
\(1\le e^{\eta\, t}\le e^{\eta\, s}\). Since \(\zeta_0(0)=0\) and \(\zeta_0'>0\),

\begin{equation}
\zeta_0(s)\le \zeta_{\mathrm w}(s;\eta)\le e^{\eta\, s}\,\zeta_0(s),\qquad \zeta_{\mathrm{exp}}(0)=\zeta_{\mathrm w}(0;\eta)=0,\qquad \zeta_{\mathrm{exp}}'(0)=\zeta_{\mathrm w}'(0;\eta)=\zeta_0'(0).
\label{eq:scalar-weighting-bounds}
\end{equation}

For \(s>0\) and \(\eta s\ll1\), the ratio of these bounds is close to 1,
so \(\frac{\zeta_{\mathrm w}(s;\eta)}{\zeta_0(s)}\) is close to 1. The
derivative ratio is exactly \(e^{\eta\, s}\). At \(s=r(F)\), the
derivative ratio equals the common stress multiplier in Section 3.2.1.
The energy ratio lies between 1 and this multiplier.

The two completed quantities bound the growth of the common variable
\(r\). The inequality \(I_1^2\ge3I_2\) gives \(q_2\le q_1\). Since
\(\zeta_0(s)-(\frac C{\sqrt3})s\) is increasing,
\(\zeta_0(q_2)\le Q_{\delta}\le \zeta_0(q_1)\), and hence \(q_2\le r\le q_1\).
Along the three isochoric tensile paths, \(q_1\) grows as \(\lambda^2\).
For fixed \(B,\eta>0\) as \(q_1\to\infty\), \(Q_{\delta}\sim Bq_1^4\)
and \(\zeta_0(r)\sim Br^4\), so \(\frac r{q_1}\to1\). The weighted integral
in Section 3.2.1 further gives
\(W_{\eta,\delta}\sim\frac{4B}{\eta}r^3e^{\eta\, r}\). The logarithm of
the derivative-weighted energy therefore grows as \(\lambda^2\), whereas
that of the direct exponential energy grows as \(\lambda^8\).

Polyconvexity requires a convex representative on independent minors.
Let \(Y,G\in\mathbb R^{3\times3}\) and \(J>0\) be independent, and set
\(\mathcal q_1(Y,G,J)=\lVert Y\rVert^2+h(J)\) and
\(\mathcal q_2(Y,G,J)=\sqrt3\lVert G\rVert+h(J)\). Both are jointly convex because $h''(J)=\frac{2(3+\delta)}{J^3}>0$. They can take negative values on independent variables. Extend the scalar A-B energy convexly as follows. The outer
function is extended by the identity on the negative half-axis:

\begin{equation}
\bar \zeta_{0,1}(s)=\begin{cases}As+B[(s+3)^4-81],&s\ge0,\\ (A+108B)s,&s<0,\end{cases}\qquad \bar\Phi(Q)=\begin{cases}\Phi(Q),&Q\ge0,\\Q,&Q<0.\end{cases}
\label{eq:scalar-extensions}
\end{equation}

The values and slopes match at zero, and the derivatives on the
nonnegative half-axis are nondecreasing. Both extensions are therefore
convex and increasing. The inner sum
\(\bar \zeta_{0,1}(\mathcal q_1)+\frac C{\sqrt3}\mathcal q_2\) is a jointly
convex representative of \(Q_{\delta}\). Its composition with
\(\bar\Phi\) is jointly convex and equals \(W_{\eta,\delta}\) after
substitution of the physical minors. Physical arguments remain
nonnegative, so the auxiliary extensions leave the model and its
smoothness unchanged.

The composition properties in Section 3.1 give the natural state and
reference moduli. The energy \eqref{eq:weighted-energy} is finite,
smooth, objective and isotropic throughout \(\mathrm{GL}^+(3)\).

\subsection{Strict LH-ellipticity and its Cauchy-stress
form}\label{a.3-strict-lh-ellipticity-and-its-cauchy-stress-form}

Let \(\delta F=\xi\otimes\eta\ne0\). Along \(F+t\delta F\),
every minor and the determinant are affine in \(t\). For \(Q_{D}\),
convexity of the remaining norm and volumetric terms leaves the strict
contribution \(2A\lVert \delta F\rVert^2\). For \(Q_{\delta}\), both
\(q_i\) are convex along this line,
\(q_1''\ge2\lVert \delta F\rVert^2\), and the increasing convex
polynomial \(Aq_1+B[(q_1+3)^4-81]\) has derivative at least \(A\). Thus,
for either compressible energy and its increasing convex outer function,

\begin{equation}
\langle\mathrm D_F^2Q(F).\delta F,\delta F\rangle\ge2A\lVert \delta F\rVert^2,\qquad \langle\mathrm D_F^2W(F).\delta F,\delta F\rangle=\Phi'(Q)\langle\mathrm D_F^2Q(F).\delta F,\delta F\rangle+\Phi''(Q)\langle\mathrm D_FQ(F),\delta F\rangle^2>0.
\label{eq:strict-lh-lower-bound}
\end{equation}

To express this in Cauchy stress, put \(L=\eta\otimes\xi\) and
\(\delta F=LF\). Along \(F(t)=F+t\,\delta F\), the directional increment
is
\(\delta\mathbf B=\frac{\mathrm d}{\mathrm dt}[F(t)F(t)^{\mathsf T}]_{t=0}=L\mathbf B+\mathbf BL^{\mathsf T}\).
The first Piola-Kirchhoff stress is
\(S_1=\mathrm D_FW(F)=J\sigma F^{-\mathsf T}\). Differentiation gives
\(J^{-1}\langle\mathrm D_FS_1(F).\delta F,\delta F\rangle=\langle\mathrm D_{\mathbf B}\sigma(\mathbf B).\delta\mathbf B,L\rangle+(\operatorname{tr}L)\langle\sigma,L\rangle-\langle\sigma,L^2\rangle\).
Since \(L^2=(\operatorname{tr}L)L\), the last two terms cancel. The
stress increment \(\mathrm D_{\mathbf B}\sigma.\delta\mathbf B\) is
symmetric. Therefore

\begin{equation}
\frac1J\langle\mathrm D_F^2W(F).\delta F,\delta F\rangle=\left\langle\mathrm D_{\mathbf B}\sigma(\mathbf B).[\mathbf B(\xi\otimes\eta)+(\eta\otimes\xi)\mathbf B],\xi\otimes\eta\right\rangle,\qquad \delta F=(\eta\otimes\xi)F.
\label{eq:cauchy-lh-identity}
\end{equation}

Here \(\delta F=\eta\otimes(F^{\mathsf T}\xi)\) is a nonzero rank-one
increment. The strict lower bound proves \eqref{eq:cauchy-lh} at every
\(F\in\mathrm{GL}^+(3)\) for both models. Their TSTS proofs are separate
and use \eqref{eq:direct-bound} and \eqref{eq:weighted-bound}.

\section{Global Cauchy-stress
bijectivity}\label{appendix-b.-global-cauchy-stress-bijectivity}

Both transformed models satisfy the strictly positive TSTS tangent condition. Let
\(\widehat\sigma\) denote the Cauchy-stress map of either of them. For
\(H=X_1-X_2\ne0\), integration along the line segment gives

\begin{equation}
\langle\widehat\sigma(X_1)-\widehat\sigma(X_2),H\rangle=\int_0^1\langle\mathrm D_X\widehat\sigma(X_2+tH).H,H\rangle\,\mathrm dt>0.
\label{eq:stress-monotonicity}
\end{equation}

Strict two-point monotonicity gives injectivity. Surjectivity
additionally requires stress growth at unbounded strain. The direct
exponential stress contains
\(e^{k\,\widehat Q_{D}-\operatorname{tr}X}\), so the energy must control
both the principal logarithmic stretches and the volume factor.
In \eqref{eq:outside-core-logarithmic}, $\widehat Q_D+c_D$ is the sum of three nonnegative invariant terms and $a_De^{-\operatorname{tr}X}+b_De^{\operatorname{tr}X}$. For every eigenvalue $x_i$ of $X$, we have $\widehat Q_D+c_D\ge Ae^{2x_i}$, $\widehat Q_D+c_D\ge a_De^{-\operatorname{tr}X}$ and $\widehat Q_D+c_D\ge b_De^{\operatorname{tr}X}$. Hence
\begin{equation}
x_i\le\frac12\log\frac{\widehat Q_D+c_D}A,\qquad\operatorname{tr}X\ge-\log\frac{\widehat Q_D+c_D}{a_D},\qquad x_i=\operatorname{tr}X-x_j-x_k\ge\log\frac{a_DA}{(\widehat Q_D+c_D)^2}.
\label{eq:spectral-bounds}
\end{equation}
Bounded $\widehat Q_D$ therefore implies bounded $X$. For sufficiently large energy, a deformation-independent constant $C_*>0$ gives $\lVert X\rVert\le C_*[1+\log((\widehat Q_D+c_D)/a_D)]$. The coefficient $a_D$ makes the logarithm dimensionless. Convexity and $\widehat Q_D(0)=0$ imply $\langle\mathrm D_X\widehat Q_D,X\rangle\ge\widehat Q_D$. Together with $e^{-\operatorname{tr}X}\ge b_D/(\widehat Q_D+c_D)$, this yields
\begin{equation}
\lVert\widehat\sigma_{k,D}(X)\rVert\ge\frac{\langle\widehat\sigma_{k,D}(X),X\rangle}{\lVert X\rVert}\ge\frac{b_De^{k\,\widehat Q_D}\widehat Q_D}{C_*(\widehat Q_D+c_D)[1+\log((\widehat Q_D+c_D)/a_D)]}\longrightarrow\infty\qquad(\lVert X\rVert\to\infty).
\label{eq:direct-coercivity}
\end{equation}

For the derivative-weighted model, \(r\) is bounded below by a positive
multiple of \(q_1\). The inequalities \(\zeta_0'\ge A+108B+\frac C{\sqrt3}\)
and
\(\zeta_0(q_1)-\zeta_0(r)=(\frac C{\sqrt3})(q_1-q_2)\le(\frac C{\sqrt3})q_1\)
give \((A+108B+\frac C{\sqrt3})(q_1-r)\le(\frac C{\sqrt3})q_1\), hence
\(r\ge\frac{A+108B}{A+108B+\frac C{\sqrt3}}q_1\). Applying the spectral
estimates used in \eqref{eq:spectral-bounds} to \(\widehat q_1+7+2\delta\) gives
\(\lVert X\rVert\le C_*[1+\log(\widehat q_1+7+2\delta)]\) and
\(\widehat q_1\to\infty\) as \(\lVert X\rVert\to\infty\). Combining
\(e^{-\operatorname{tr}X}\ge\frac{1+\delta}{\widehat q_1+7+2\delta}\) with
\(\langle\mathrm D_X\widehat Q_{\delta},X\rangle\ge\widehat Q_{\delta}\ge(A+108B)\widehat q_1\)
yields, as \(\lVert X\rVert\to\infty\),

\begin{equation}
\lVert\widehat\sigma_{\eta,\delta}(X)\rVert \ge\frac{\langle\widehat\sigma_{\eta,\delta}(X),X\rangle}{\lVert X\rVert} \ge\frac{(1+\delta)(A+108B)\widehat q_1} {C_*(\widehat q_1+7+2\delta)[1+\log(\widehat q_1+7+2\delta)]} \exp\!\left(\eta\frac{A+108B}{A+108B+\frac C{\sqrt3}}\widehat q_1\right) \longrightarrow\infty.
\label{eq:weighted-coercivity}
\end{equation}

The two bounds give \(\lVert\widehat\sigma(X)\rVert\to\infty\), so each
stress map is proper and has closed image. The strictly positive tangent
pairing makes its derivative invertible. The inverse function theorem
therefore gives an open image. Since the target space
\(\operatorname{Sym}(3)\) is connected, the nonempty open and closed
image is the entire space. Together with injectivity from strict
two-point monotonicity, this proves global bijectivity of both Cauchy
stress maps. Stress determines the positive-definite left stretch
\(V=e^X\) uniquely, while isotropy leaves the right rotation in \(F=VR\)
undetermined. Combined with the regularity, polyconvexity and global TSTS in Sections 3.1-3.2, the
direct exponential satisfies the hyper-Hooke conditions under
\eqref{eq:direct-bound}, and the weighted model does so under
\eqref{eq:weighted-bound}.

\section{A termwise combination of the two transformation
methods}\label{appendix-c.-a-termwise-combination-of-the-two-transformation-methods}

\subsection{Construction and
properties}\label{c.1-construction-and-properties}

The two transformations can also be assigned to different energy terms to adjust their stress
multipliers separately. For \(C>0\), apply derivative weighting to the
A-B group depending on \(q_1\), and direct exponential transformation
with parameter \(\frac{\sqrt3\eta}{C}\) to the linear C term
\(\frac C{\sqrt3}s\). This gives

\begin{equation}
W_{\mathrm{sep}}(F)=\zeta_{\mathrm w,1}(q_1(F))+\zeta_{\mathrm{exp},2}(q_2(F)),\qquad \zeta_{\mathrm w,1}(s)=\int_0^s e^{\eta\, t}[A+4B(t+3)^3]\,\mathrm dt,\quad \zeta_{\mathrm{exp},2}(s)=\frac C{\sqrt3\eta}(e^{\eta\, s}-1).
\label{eq:termwise-energy}
\end{equation}

The derivative-weighted model evaluates the complete energy at one
argument \(r\), whereas this example evaluates the two groups at
\(q_1,q_2\), with stress multipliers \(e^{\eta\, q_1}\) and
\(e^{\eta\, q_2}\). For example, the second normal-stress difference in
simple shear contains only the C term and therefore receives a different
amplification from the A-B group.

For \(C>0\), both component outer-function derivative ratios are at
least \(\eta\), so the same sufficient condition
\eqref{eq:weighted-bound} applies. The component derivatives, convex
representative and TSTS calculation follow below. The parameters and
response comparisons are given in Appendices C.2-C.3.

For \(C>0\), the direct exponential transformation of the linear base
energy \(\frac C{\sqrt3}s\) satisfies

\begin{equation}
\frac{e^{(\frac{\sqrt3\eta}{C})\frac C{\sqrt3}s}-1}{\frac{\sqrt3\eta}{C}}=\frac{C}{\sqrt3\eta}(e^{\eta\, s}-1)=\int_0^s e^{\eta\, t}\frac C{\sqrt3}\,\mathrm dt.
\label{eq:linear-term-lifts}
\end{equation}

The two transformations thus coincide for this linear term, and
\(\zeta_{\mathrm w}(s;\eta)=\zeta_{\mathrm w,1}(s)+\zeta_{\mathrm{exp},2}(s)\). For
\(C=0\), the energy consists of the first term alone.

Both completed quantities are nonnegative and have zero reference
gradients. Both scalar energies are nondecreasing and convex, with zero
value at zero, so their sum has the same stress-free natural state. For a polyconvex representative, extend \(\zeta_{\mathrm w,1}\) by \((A+108B)s\)
for \(s<0\) and retain its definition for \(s\ge0\). Values and slopes
match at zero. The function \(\zeta_{\mathrm{exp},2}\) is already convex and
nondecreasing on the whole real line. Composing the two functions with
\(\mathcal q_1\) and \(\mathcal q_2\) from Appendix A and adding them
gives a jointly convex representative. The logarithmic-strain convexity
above, with a positive-definite Hessian for the first completed quantity
and a strictly positive outer derivative, gives strict Hill
monotonicity. The energy is finite, smooth, objective, and isotropic on
the physical domain.

To check TSTS for the sum of the termwise stresses, first calculate the
derivative ratios of the two outer functions. For \(C>0\),

\begin{equation}
\frac{\zeta_{\mathrm w,1}''(s)}{\zeta_{\mathrm w,1}'(s)}=\eta+\frac{12B(s+3)^2}{A+4B(s+3)^3}\ge\eta,\qquad\quad \frac{\zeta_{\mathrm{exp},2}''(s)}{\zeta_{\mathrm{exp},2}'(s)}=\eta\qquad(s\ge0).
\label{eq:termwise-derivative-ratios}
\end{equation}

For each component, divide the Cauchy tangent pairing by its positive
factor \(e^{-\operatorname{tr}X}\zeta_{\mathrm w,1}'(\widehat q_1)\) or
\(e^{-\operatorname{tr}X}\zeta_{\mathrm{exp},2}'(\widehat q_2)\). Equation
\eqref{eq:termwise-derivative-ratios} bounds the coefficient of the
square term below by \(\eta\). Completing the square in this lower bound
gives

\begin{equation}
\begin{aligned}
\langle\mathrm D_X^2\widehat q_i.H&{,}\,H\rangle
 -(\operatorname{tr}H)\langle\mathrm D_X\widehat q_i,H\rangle
 +\eta\langle\mathrm D_X\widehat q_i,H\rangle^2\\
&{=}\;\left\langle\mathrm D_X^2[\widehat q_i-h(J)].H,H\right\rangle
 +\eta\left(\langle\mathrm D_X\widehat q_i,H\rangle-\frac{\operatorname{tr}H}{2\eta}\right)^2 +\left[\frac{3+\delta}J+(1+\delta)J-\frac1{4\eta}\right](\operatorname{tr}H)^2.
\end{aligned}
\label{eq:termwise-square-completion}
\end{equation}

Here \(i=1,2\) and \(H\in\operatorname{Sym}(3)\). The functions
\(\widehat q_i-h(J)\) in the first term are \(\widehat I_1\)
and \(\sqrt3\sqrt{\widehat I_2}\). Their Hessians with respect to
\(X=\log V\) are positive definite and positive semidefinite,
respectively, on $\operatorname{Sym}(3)$. The bound $\frac{3+\delta}J+(1+\delta)J\ge2\sqrt{(3+\delta)(1+\delta)}$ and \eqref{eq:weighted-bound} make the final coefficient nonnegative. The total stress therefore satisfies
TSTS-\(\mathrm M^{++}\), including noncoaxial increments. For \(C=0\),
only the first component remains and the same argument applies.

The stress growth of the termwise model is also controlled by
\(\widehat q_1\). The spectral bounds of Appendix B,
\(\langle\mathrm D_X\widehat q_i,X\rangle\ge\widehat q_i\ge0\),
\(e^{-\operatorname{tr}X}\ge\frac{1+\delta}{\widehat q_1+7+2\delta}\) and
\(\zeta_{\mathrm w,1}'(\widehat q_1)\ge Ae^{\eta\,\widehat q_1}\) yield

\begin{equation}
\lVert\widehat\sigma_{\mathrm{sep}}(X)\rVert\ge
\frac{(1+\delta)Ae^{\eta\,\widehat q_1}\widehat q_1}{C_*(\widehat q_1+7+2\delta)[1+\log(\widehat q_1+7+2\delta)]}
\longrightarrow\infty\qquad(\lVert X\rVert\to\infty).
\label{eq:termwise-coercivity}
\end{equation}

This bound makes the stress map proper. The strict TSTS condition
established above gives injectivity and an invertible derivative. The
open-and-closed-image argument of Appendix B therefore gives global
bijectivity, so the mixed model also has the stated hyper-Hooke properties under
\eqref{eq:weighted-bound}.

\subsection{Reference moduli and tensile
response}\label{c.2-reference-moduli-and-tensile-response}

The slopes of the component energies at zero are
\(\zeta_{\mathrm w,1}'(0)=A+108B\) and
\(\zeta_{\mathrm{exp},2}'(0)=\frac C{\sqrt3}\). Since the reference
gradients of \(q_1\) and \(q_2\) vanish, the termwise and
derivative-weighted models have the same reference Hessian. For the numerical comparison, the same added energy $\psi(J;\kappa_{\mathrm{add}})$ is included in the termwise model. The final energies therefore share the shear and bulk moduli and use the same $A,B,C,\delta,\eta$ listed in Table 2, with $\delta,\eta$ determined by \eqref{eq:weighted-calibration}. The termwise free-face conditions use its complete stress, including $\partial_J\psi(J;\kappa_{\mathrm{add}})$ and the separate multipliers $e^{\eta\, q_1}$ and $e^{\eta\, q_2}$. As $\eta\to0$, both final energies recover $Q_\delta+\psi(J;\kappa_{\mathrm{add}})$.

Under pure volumetric deformation, \(q_1=q_2=q_v\). The equation
\(\zeta_0(r)=Q_{\delta}=\zeta_0(q_v)\) gives \(r=q_v\), and hence
\(W_{\mathrm{sep}}=\zeta_{\mathrm w,1}(q_v)+\zeta_{\mathrm{exp},2}(q_v)=\zeta_{\mathrm w}(q_v;\eta)=W_{\eta,\delta}\),
where \(\zeta_{\mathrm w}\) is defined in Section 3.2.1. Thus the two models
have identical pure-volume energies and hydrostatic stress responses at
the same \(\delta\) and \(\eta\). When \(q_1\) and \(q_2\) differ, the
group multipliers change the stress components and free-face solution.

Table C.1 gives the termwise tensile results with the parameters of
Section 4. The Cauchy-stress NRMSE differs from derivative weighting by
less than 0.0055 percentage points. At a stretch of \(\lambda=30\), the
relative differences between their stresses are below 0.0004\%, giving
identical values at the displayed precision.

\setcounter{table}{0}\renewcommand{\thetable}{C.\arabic{table}}
\begin{table}[htbp]
\centering
\caption{Termwise tensile response with the same original Carroll parameters and reference moduli. The NRMSE is evaluated in Cauchy stress.}
\vspace{2pt}
\footnotesize\setlength{\tabcolsep}{2.5pt}\setlength{\extrarowheight}{0.5pt}\renewcommand{\arraystretch}{1.10}
\begin{tabular}{@{}P{(\linewidth-8\tabcolsep)*\real{0.18}}P{(\linewidth-8\tabcolsep)*\real{0.14}}P{(\linewidth-8\tabcolsep)*\real{0.22}}P{(\linewidth-8\tabcolsep)*\real{0.26}}P{(\linewidth-8\tabcolsep)*\real{0.2}}@{}}
\toprule
loading mode & NRMSE (\%) & maximum $100|J-1|$ / \% in the data range & Cauchy stress / MPa at $\lambda=30$ & $J$ at $\lambda=30$ \\
\midrule
uniaxial & 2.9411\% & 0.02249\% & $1.7176\times10^6$ & 1.000467 \\
equibiaxial & 1.1933\% & 0.02795\% & $14.5043\times10^6$ & 1.000484 \\
planar tension & 1.6407\% & 0.02351\% & $1.7231\times10^6$ & 1.000483 \\
\bottomrule
\end{tabular}
\end{table}

\subsection{Simple shear and membrane
response}\label{c.3-simple-shear-and-membrane-response}

For the prescribed shear in Section 4.5, \(q_1=\gamma^2\) and
\(q_2=\sqrt3\sqrt{3+\gamma^2}-3\). The two component multipliers give

\begin{equation}
\sigma_{12}^{\mathrm{sep}}=\left[e^{\eta\, q_1}\{2A+8B(3+\gamma^2)^3\}+e^{\eta\, q_2}\frac C{\sqrt{3+\gamma^2}}\right]\gamma,\qquad N_1^{\mathrm{sep}}=\gamma\sigma_{12}^{\mathrm{sep}},\qquad N_2^{\mathrm{sep}}=e^{\eta\, q_2}N_2^{\mathrm C}.
\label{eq:termwise-shear}
\end{equation}

Thus \(N_2\) depends only on the C-term weight. Since \(q_2\le r\), its
magnitude does not exceed the derivative-weighted model's value.
Differentiation with respect to \(\gamma\) yields

\begin{equation}
(\sigma_{12}^{\mathrm{sep}})'=2\zeta_{\mathrm w,1}'(q_1)+4\gamma^2\zeta_{\mathrm w,1}''(q_1)+q_2''\zeta_{\mathrm{exp},2}'(q_2)+(q_2')^2\zeta_{\mathrm{exp},2}''(q_2)>0.
\label{eq:termwise-shear-tangent}
\end{equation}

Here \(q_2'=\frac{\sqrt3\gamma}{\sqrt{3+\gamma^2}}\) and
\(q_2''=\frac{3\sqrt3}{(3+\gamma^2)^{3/2}}>0\). The component energies
satisfy \(\zeta_{\mathrm w,1}'>0\), \(\zeta_{\mathrm{exp},2}'\ge0\) and
nonnegative second derivatives. The reference shear tangent is
\(\mu_0\). At \(\gamma=5\), the termwise model increases the original
Carroll shear stress by 0.1458\% and \(|N_2|\) by 0.0373\%, compared
with 0.1236\% for both components under derivative weighting. The
different component multipliers account for this difference.

At an equibiaxial free-thickness state, the invariant derivatives give
\begin{equation}
\mathcal D=2W_{I_1}\left(1+\frac{\lambda_3^2}{\lambda^2}\right)+2W_{I_2}(3\lambda_3^2-\lambda^2).
\label{eq:termwise-invariant-tk-tangent}
\end{equation}
For the square membrane, the complete termwise thickness equation gives a unique positive free thickness. Applying \eqref{eq:termwise-invariant-tk-tangent} at that thickness, with $\chi=\lambda_3^2/\lambda^2$, gives

\begin{equation}
\mathcal D_{\mathrm{sep}}=e^{\eta\, q_1}\left[2\{A+4B(q_1+3)^3\}(1+\chi)+Ce^{\eta\,(q_2-q_1)}\frac{3\chi-1}{\sqrt{1+2\chi}}\right],\qquad e^{-\eta q_1}\mathcal D_{\mathrm{sep}}\ge2A-C>0.
\label{eq:termwise-tk-tangent}
\end{equation}

Indeed, \(0<e^{\eta\,(q_2-q_1)}\le1\). The C contribution is nonnegative
for \(\chi\ge\frac13\). For \(\chi<\frac13\), it is bounded below by
\(-C\). Since \(q_1\ge0\), the actual tangent satisfies the same lower
bound, excluding the homogeneous antisymmetric TK bifurcation. At the
natural state, it equals \(2\mu_0\). At a stretch of \(\lambda=30\), the
tangent is approximately \(1.612\times10^4\) MPa. At the nominal
traction \(T_0\simeq4.339\times10^5\) MPa used in Section 4.6, the
equilibrium stretch is 29.552. These values nearly coincide with
derivative weighting, although the complete stress multipliers differ.

\section{A polyconvex two-invariant energy without global Cauchy
TSTS}\label{a-polyconvex-two-invariant-energy-without-global-cauchy-tsts}

Polyconvexity, a convex volumetric penalty and exponential stiffening
need not ensure global Cauchy TSTS. A two-invariant energy illustrates
the additional control of the Cauchy-stress tangent required by the
hyper-Hooke construction. Retaining $I_1=\lVert F\rVert^2$ and
$I_2=\lVert\operatorname{Cof}F\rVert^2$, consider
\begin{equation}
\reportmath{eq:hn-core}{Q(F)=C_{10}(\bar I_1-3)+C_{01}(\bar I_2^{3/2}-3\sqrt3),\qquad C_{10},C_{01}>0.
\label{eq:hn-core}}
\end{equation}
Here $C_{10},C_{01}>0$ have units of stress. The isochoric invariants
are $\bar I_1=J^{-2/3}I_1$ and $\bar I_2=J^{-4/3}I_2$, where
$J=\det F>0$. Define $W(F)=Q(F)+\psi(J;\kappa_0)$, with
\begin{equation}
\reportmath{eq:hn-volume}{\psi(J;\kappa_0)=\frac{\kappa_0}{2a}\left[e^{a(\log J)^2}-1\right],\qquad \kappa_0>0,\qquad a\ge\frac18.
\label{eq:hn-volume}}
\end{equation}
Here $a$ is a dimensionless volumetric stiffening parameter.
Under pure volume change, $Q(J^{1/3}\mathds1)=0$. The energy is
nonnegative and stress free at rotations, with reference shear and bulk
moduli $2C_{10}+3\sqrt3C_{01}$ and $\kappa_0$.

For polyconvexity, the terms $\lVert F\rVert^2/J^{2/3}-3$ and
$\lVert\operatorname{Cof}F\rVert^3/J^2-3\sqrt3$ are polyconvex by
Lemma 2.2 of \citet{HartmannNeff2003}. These are its
first and second terms with exponents equal to one. Also,
\begin{equation}
\reportmath{eq:hn-volume-convexity}{\partial_J^2\psi(J;\kappa_0)=\frac{\kappa_0\,e^{a(\log J)^2}}{J^2}\left[1-\log J+2a(\log J)^2\right]\ge0.
\label{eq:hn-volume-convexity}}
\end{equation}
Thus $W$ is polyconvex.

The division by $J$ in $\sigma=\tau/J$ contributes an additional
term to the Cauchy-stress tangent, as derived in Section 3. To isolate
its competition with volumetric stiffness, write $F=VR$, $X=\log V$
and $Y=\operatorname{dev}X$. The isochoric part is
\begin{equation}
\reportmath{eq:hn-log-isochoric}{g(Y)=C_{10}(\operatorname{tr}e^{2Y}-3)+C_{01}\left[(\operatorname{tr}e^{-2Y})^{3/2}-3\sqrt3\right],
\label{eq:hn-log-isochoric}}
\end{equation}
and the Cauchy stress is $\widehat\sigma_W(X)=J^{-1}\mathrm D_Yg(Y)+\partial_J\psi(J;\kappa_0)\mathds1$.
Here $J=e^{\operatorname{tr}X}$ and the gradient is taken within the
trace-free symmetric tensors. At $J=1$, take a symmetric increment
$H$ and write $H_{\mathrm{dev}}=\operatorname{dev}H$. Since
$\partial_J\psi(1;\kappa_0)=0$ and $\partial_J^2\psi(1;\kappa_0)=\kappa_0$,
\begin{equation}
\reportmath{eq:hn-tangent}{\langle\mathrm D_X\widehat\sigma_W(X).H,H\rangle=\langle\mathrm D_Y^2g(Y).H_{\mathrm{dev}},H_{\mathrm{dev}}\rangle-(\operatorname{tr}H)\langle\mathrm D_Yg(Y),H_{\mathrm{dev}}\rangle+\kappa_0(\operatorname{tr}H)^2.
\label{eq:hn-tangent}}
\end{equation}
The mixed term can make the pairing negative despite the positive
isochoric and volumetric terms. At $J=1$, a purely volumetric
increment gives a positive pairing, while a trace-free increment
eliminates the mixed term. We therefore test an increment that changes
both volume and shape. For an explicit example, take
\begin{equation}
\reportmath{eq:hn-counterexample-state}{V_0=\operatorname{diag}(2,2,1/4),\qquad X_0=\log V_0,\qquad H=\frac{\operatorname{diag}(5,5,2)}{\sqrt{54}}.
\label{eq:hn-counterexample-state}}
\end{equation}
The base state has $J=1$ and $\lVert H\rVert=1$. For
$C_{10}=C_{01}=1\,\mathrm{MPa}$, $\kappa_0=10\,\mathrm{MPa}$ and
$a=1/8$, the pairing for $W$ equals
$-18.84265\,\mathrm{MPa}$. In this combined volumetric and
distortional increment, the volumetric stiffness does not compensate the
mixed term.

An increasing convex exponential preserves the convex representative of
$Q$, so
\begin{equation}
\reportmath{eq:hn-exponential}{W_k(F)=\frac{e^{k\,Q(F)}-1}{k}+\psi(J;\kappa_0),\qquad k>0,
\label{eq:hn-exponential}}
\end{equation}
is also polyconvex. Here $k$ has units of inverse stress. Both
reference moduli are preserved. Exponentiation multiplies the first two
terms of \eqref{eq:hn-tangent} by $e^{k\,g(Y)}$ and adds the nonnegative
term $k e^{k\,g(Y)}\langle\mathrm D_Yg(Y),H_{\mathrm{dev}}\rangle^2$.
For the same state, direction and material coefficients, with
$k=0.01\,\mathrm{MPa}^{-1}$, the pairing for $W_k$ equals
$-4.44429\,\mathrm{MPa}$. For these parameters, the nonnegative square
contributed by exponentiation to the tangent does not compensate its
negative term.

These negative pairings also violate the corotational stability
postulate (CSP). At $V_0$, take a nonzero deformation rate in the
direction $H$ of \eqref{eq:hn-counterexample-state}, with
$\mathbf D/\lVert\mathbf D\rVert=H$ and zero spin. Since $H$
commutes with $V_0$, the logarithmic strain rate is
$\dot X=\mathbf D$. The Zaremba-Jaumann rate equals $\dot\sigma$.
For either energy the CSP pairing is therefore
\begin{equation}
\reportmath{eq:hn-csp}{\langle\tfrac{\mathrm D^\circ}{\mathrm Dt}[\sigma],\mathbf D\rangle=\lVert\mathbf D\rVert^2\langle\mathrm D_X\widehat\sigma(X_0).H,H\rangle<0.
\label{eq:hn-csp}}
\end{equation}

To check injectivity, first take the mean Cauchy stress. For both
energies, the isochoric stress is trace free, so $\frac{1}{3}\operatorname{tr}\sigma=\partial_J\psi(J;\kappa_0)$.
By \eqref{eq:hn-volume-convexity}, $\partial_J\psi(\cdot;\kappa_0)$ is strictly increasing on
$J>0$. At $a=1/8$ its derivative vanishes only at
$J=e^2$. The mean stress thus determines $J$ uniquely. At this
volume ratio the deviatoric stresses satisfy
\begin{equation}\reportmath{}{ J\,\operatorname{dev}\widehat\sigma_W(X)=\mathrm D_Yg(Y),\qquad J\,\operatorname{dev}\widehat\sigma_{W_k}(X)=e^{k\,g(Y)}\mathrm D_Yg(Y).}\end{equation}
The trace exponential is strictly convex on the trace-free symmetric
tensors, and taking its positive $3/2$ power preserves convexity.
Hence $g$ in \eqref{eq:hn-log-isochoric} and $(e^{k\,g}-1)/k$ are
strictly convex on this space. Their gradients are injective, so the
deviatoric stress determines $Y$ uniquely in either case. The
recovered $J$ and $Y$ give the stretch through
\begin{equation}\reportmath{}{ X=Y+\frac13(\log J)\mathds1,\qquad V=e^X.}\end{equation}
Thus both Cauchy stress maps are injective in the positive-definite
stretch $V$.

By contrast, a hyper-Hooke construction must ensure positivity of the
full Cauchy-stress tangent at every admissible state and in every
nonzero symmetric direction. Section 3 obtains the required global
estimates by suitably choosing the volumetric correction and the outer
function together.

\section{A family of volumetric functions and reference conditions}\label{appendix-e-volumetric-family}
The functions $\phi_{\alpha,\gamma}(J)=\frac\alpha J+J-\gamma$ ($\alpha>0$, $\gamma\in\mathbb R$) include $J+J^{-1}-2$ and $3J^{-1}+J-7$. Their reference values and derivatives are
\begin{equation}
\phi_{\alpha,\gamma}(1)=\alpha+1-\gamma,\qquad\phi_{\alpha,\gamma}'(1)=1-\alpha,\qquad\phi_{\alpha,\gamma}''(J)=\frac{2\alpha}{J^3}.
\label{eq:volumetric-family-derivatives}
\end{equation}
Moreover, $\frac{\mathrm d^2}{\mathrm dt^2}\phi_{\alpha,\gamma}(e^t)=\alpha e^{-t}+e^t\ge2\sqrt\alpha$, so these functions are convex in $J$ and strictly convex in $\log J$.

For an independent correction to preserve the energy at $J=1$ and the stress at $F=\mathds{1}$, its value and first derivative at $J=1$ must vanish. Within this family these conditions give $\alpha=1$, $\gamma=2$. Consequently, the $(D-324B)\phi(J)$ and $\delta\phi(J)$ corrections in Section 2 use $\phi(J)=J+\frac1J-2$.
The term $3/J+J-7$ appears in the invariant-matched completions, whose reference values and slopes are balanced by the invariant terms. Both cores then recover $W_{\mathrm C}$ at every $J=1$ deformation. The separately added volumetric energy in Section 3.4 also has zero value and slope at $J=1$, so it preserves the reference energy and stress of the two transformed models.

\clearpage
\section{Additional finite element solver and continuation figures}\label{appendix-f-fem-solver-continuation}
\noindent\begin{minipage}{\linewidth}
\centering
\setlength{\abovecaptionskip}{3pt}
\setlength{\belowcaptionskip}{0pt}
\includegraphics[width=0.96\linewidth,height=0.40\textheight,keepaspectratio]{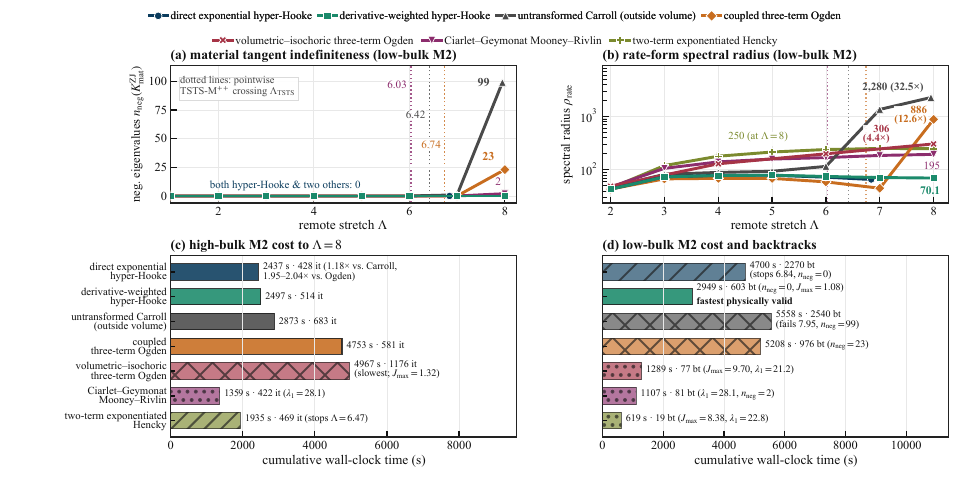}\par
\captionof{figure}{Material tangent definiteness, rate-form spectral radius and nonlinear solver cost for all seven compressible energies on fine mesh M2 (113,139 DOFs). (a) Negative eigenvalue count $n_{\mathrm{neg}}(K_{\mathrm{mat}}^{\mathrm{ZJ}})$ versus remote stretch $\Lambda$ in the low-bulk tier ($\kappa_0=17.7\ \mathrm{MPa}$); dotted vertical lines mark the first quadrature-point TSTS-M$^{++}$ crossings ($\Lambda_{\mathrm{TSTS}}=6.03$, $6.42$ and $6.74$), while both hyper-Hooke models, volumetric-isochoric three-term Ogden and two-term exponentiated Hencky remain at zero along this path. (b) Low-bulk rate-form spectral radius $\rho_{\mathrm{rate}}$ from \eqref{eq:fem-rho-rate} on a logarithmic scale: after crossing zero, $\rho_{\mathrm{rate}}$ increases rapidly to $2{,}280$ for untransformed Carroll and $886$ for coupled Ogden, volumetric-isochoric three-term Ogden climbs to $306$ ($4.4\times$ derivative-weighted hyper-Hooke), and derivative-weighted hyper-Hooke levels off near $70.1$. (c) Cumulative wall-clock time and Newton iterations in the high-bulk tier ($\kappa_0=1695\ \mathrm{MPa}$) up to $\Lambda=8.0$; volumetric-isochoric three-term Ogden is the slowest model ($4{,}967\ \mathrm{s}$, $J_{\max}=1.32$), while two-term exponentiated Hencky stops at $\Lambda=6.47$. (d) Cumulative wall-clock time and line-search backtracks in the low-bulk tier (complete totals including $J_{\max}$ in Table~\ref{tab:fem-stretch8}).}\label{fig:fem-solver}
\medskip
\includegraphics[width=0.88\linewidth,height=0.32\textheight,keepaspectratio]{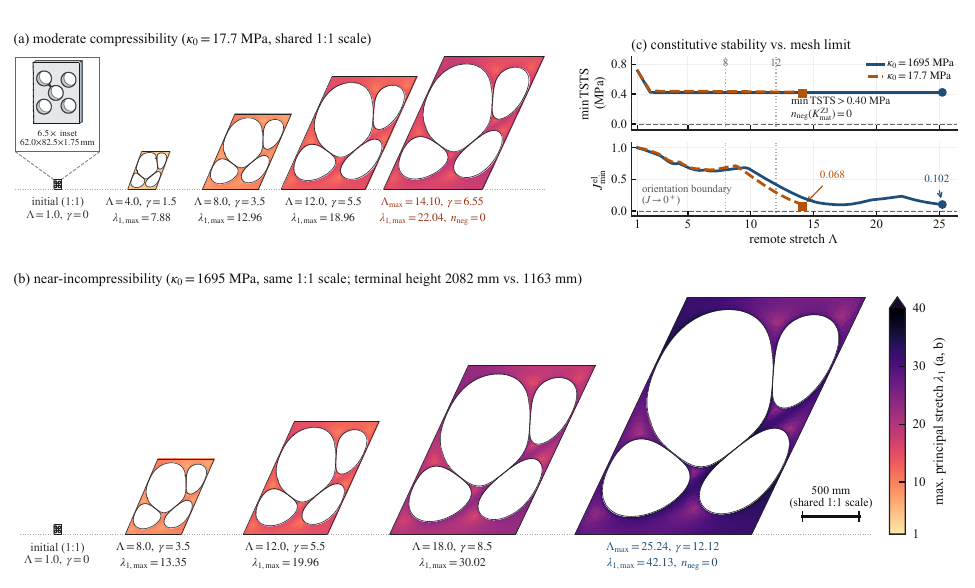}\par
\captionof{figure}{Uncapped continuation of derivative-weighted hyper-Hooke along the combined biaxial stretch-shear path \eqref{eq:fem-biaxial-shear-bc} on fine mesh M2 (113,139 DOFs) to the fixed-mesh solver limit across both bulk-modulus tiers. Panels (a) and (b) share a single 1:1 physical scale (scale bar $500\ \mathrm{mm}$) and common color range $\lambda_1\in[1,40]$ with over-range clipping, while frame labels report quadrature-point peaks $\lambda_{1,\max}$ and final $n_{\mathrm{neg}}(K_{\mathrm{mat}}^{\mathrm{ZJ}})=0$. (a) Moderately compressible tier ($\kappa_0=17.7\ \mathrm{MPa}$) from the undeformed configuration ($62.0\times82.5\times1.75\ \mathrm{mm}$, $6.5\times$ three-dimensional extruded inset) to $\Lambda_{\max}=14.10$ ($\gamma=6.55$, terminal height $1163\ \mathrm{mm}$). (b) Near-incompressible tier ($\kappa_0=1695\ \mathrm{MPa}$) from the same 1:1 initial plate to $\Lambda_{\max}=25.24$ ($\gamma=12.12$, terminal height $2082\ \mathrm{mm}$). (c) Full-history trajectories of minimum physical TSTS-M$^{++}$ margin (top) and certified element Jacobian lower bound $J_{\min}^{\mathrm{el}}$ (bottom) across $\Lambda\in[1,25.24]$; dotted vertical lines mark $\Lambda=8$ and $\Lambda=12$. Both tiers remain constitutively stable ($\min\mathrm{TSTS}>0.40\ \mathrm{MPa}$, $n_{\mathrm{neg}}(K_{\mathrm{mat}}^{\mathrm{ZJ}})=0$) until the fixed mesh approaches the discrete orientation boundary ($J_{\min}^{\mathrm{el}}\to 0^+$).}\label{fig:fem-continuation}
\end{minipage}\par
\clearpage

\FloatBarrier
{\small\setlength{\bibsep}{1.2pt plus 0.3pt}\bibliographystyle{elsarticle-harv}\bibliography{references}}
\end{document}